%% file: main_new.tex
\documentclass[10pt,letterpaper]{article}
\usepackage[margin=1in]{geometry}
\usepackage[T1]{fontenc}
\usepackage{lmodern}
\usepackage{tikz-cd}
\usepackage{microtype}
\usepackage{amsmath,amssymb,amsthm}
\usepackage{enumitem}
\usepackage{tikz}
\usepackage{todonotes}

\usetikzlibrary{arrows.meta}
\definecolor{linkblue}{RGB}{0,63,110}
\usepackage[nottoc,notlof,notlot]{tocbibind}
\usepackage[colorlinks=true,linkcolor=linkblue,citecolor=linkblue,urlcolor=linkblue]{hyperref}
\hypersetup{
  pdftitle={Mordell--Weil groups over unramified abelian extensions of function fields},
  pdfauthor={Paolo Dolce and Francesco Tropeano}
}
\input{notation_new}

\title{Mordell--Weil groups over unramified abelian extensions\\of function fields}
\author{Paolo Dolce \and Francesco Tropeano}
\date{}

\begin{document}
\maketitle
\begin{abstract}
Let \(k\) be an algebraically closed field of characteristic zero, \(U\) a normal integral quasi-projective \(k\)-variety of positive dimension and \(A\) an abelian variety over \(K=k(U)\). Let \(\Omega\) be the maximal extension of \(K\) unramified over \(U\) and \(\Oab\) its maximal abelian subextension. We extend the Lang--N\'eron theorem by determining the structure of the Mordell--Weil group modulo the \(\Oab/k\)-trace \(T^{\ab}\). We prove that
\[
    A(\Oab)/T^{\ab}(k)\simeq\Q^r\oplus G_0,\qquad r=\rk\bigl(\operatorname{Mor}_k(U,T^{\ab})/T^{\ab}(k)\bigr),
\]
where \(G_0\) is finitely generated. In particular, the Mordell--Weil group modulo trace always has finite rank. 

We also prove Mordell's conjecture over \(\Oab\). For every non-isotrivial smooth projective geometrically connected curve \(X/K\) of genus at least two, \(X(\Oab)\) is finite.

The boundedness of Mordell--Weil ranks in towers of abelian covers with fixed branch locus had remained open even for non-isotrivial elliptic curves. Our results answer questions of Silverman and Ellenberg in this setting. In the special case of the Kummer tower \(\C(t^{1/n})\), \(n\geq1\), we settle a question of Silverman by proving that, for every abelian variety over \(\C(t)\), all points in the tower are defined over a single finite level. We also answer Ulmer's question on boundedness of ranks in towers of rational function fields in the Galois case. More generally, the Mordell--Weil groups of every non-isotrivial elliptic curve over \(\C(t)\) stabilize in any tower of finite extensions whose Galois closures over \(\C(t)\) have bounded genus.

Finally, we answer a question of Corvaja and Zannier in the negative by exhibiting a non-isotrivial elliptic curve \(E\) such that \(\rk E(\Omega)=\infty\).
\end{abstract}
\tableofcontents

\input{01-introduction_new}
\input{02-theorem-A-bounds}
\input{03-monodromy}
\input{04-frobenius}
\input{05-mordell}
\input{06-applications}

\appendix
\input{appendix-a}

\begingroup
\small
\bibliographystyle{amsplain}
\bibliography{references_new}
\endgroup

\vspace{1cm}
\bigskip
\begingroup
\small

\noindent\textsc{P. Dolce, Institute for Theoretical Sciences, Westlake University, China}\\
\textit{E-mail address}\enspace\href{mailto:dolce@westlake.edu.cn}{\texttt{dolce@westlake.edu.cn}}

\bigskip

\noindent\textsc{F. Tropeano, Institute for Theoretical Sciences, Westlake University, China}\\
\textit{E-mail address}\enspace\href{mailto:francesco.tropeano@westlake.edu.cn}{\texttt{francesco.tropeano@westlake.edu.cn}}
\endgroup
\end{document}

%% file: notation_new.tex
\newcommand{\C}{\mathbb C}
\newcommand{\Q}{\mathbb Q}
\newcommand{\Z}{\mathbb Z}
\newcommand{\F}{\mathbb F}
\newcommand{\OO}{\mathcal O}
\newcommand{\LL}{\mathcal L}
\newcommand{\PP}{\mathbb P}
\newcommand{\D}{\mathcal D}
\newcommand{\R}{\mathcal R}
\newcommand{\Hom}{\operatorname{Hom}}
\newcommand{\End}{\operatorname{End}}
\newcommand{\ord}{\operatorname{ord}}
\newcommand{\Gal}{\operatorname{Gal}}
\newcommand{\Pic}{\operatorname{Pic}}
\newcommand{\rk}{\operatorname{rk}}

\newcommand{\tor}{\mathrm{tor}}
\newcommand{\dlog}{\operatorname{dlog}}
\newcommand{\ab}{\mathrm{ab}}
\newcommand{\Tr}{\operatorname{Tr}}

\newcommand{\calH}{\mathcal H}

\newcommand{\calM}{\mathcal M}
\newcommand{\calA}{\mathcal A}

\newtheorem{main}{Theorem}

\newtheorem{prop}{Proposition}[section]
\newtheorem{conj}[prop]{Conjecture}
\newtheorem{thm}[prop]{Theorem}
\newtheorem{lem}[prop]{Lemma}
\newtheorem{cor}[prop]{Corollary}
\theoremstyle{definition}
\newtheorem{defn}[prop]{Definition}

\newtheorem{rem}[prop]{Remark}

\newcommand{\ev}{\operatorname{ev}}
\newcommand{\Lie}{\operatorname{Lie}}
\newcommand{\GL}{\operatorname{GL}}
\newcommand{\rel}{\mathrm{rel}}
\newcommand{\Oab}{\Omega^{\ab}}

\numberwithin{equation}{section}
\setlist[enumerate,1]{label=\textup{(\roman*)},leftmargin=*,topsep=4pt,itemsep=2pt,parsep=0pt}
\allowdisplaybreaks[2]
\AtBeginDocument{%
  \setlength{\abovedisplayskip}{6pt plus 2pt minus 2pt}%
  \setlength{\belowdisplayskip}{6pt plus 2pt minus 2pt}%
  \setlength{\belowdisplayshortskip}{4pt plus 2pt minus 2pt}%
}

%% file: 01-introduction_new.tex
\section{Introduction}\label{intro}

Let \(F/k\) be a finitely generated regular extension and \(A/F\) an abelian variety. The trace morphism \(\Tr_{F/k}(A)_F\to A\) identifies \(\Tr_{F/k}(A)(k)\) with a subgroup of \(A(F)\). The Lang--N\'eron theorem~\cite{LN} asserts that the Mordell--Weil group modulo trace
\[
A(F)/\Tr_{F/k}(A)(k)
\]
is finitely generated. For a geometric proof see Kahn~\cite[\S1]{Kahn09}.

When does finite generation modulo trace persist over an infinite algebraic extension of a function field? Suppose that \(k\) is algebraically closed of characteristic zero. Over \(F\) the usual descent uses the finiteness of \(A(F)/mA(F)\) for \(m\geq2\) and, modulo trace, of the set of points of bounded height~\cite[\S7, Theorem~7.1]{Conrad}. Neither finiteness assertion pass to infinite towers. In this paper we study this question
for maximal abelian extensions of function fields subject to a prescribed ramification condition. Such extensions need not be finitely generated over \(k\).

Let \(U\) be a normal integral quasi-projective \(k\)-variety of positive dimension and put \(K=k(U)\). We say that a finite extension \(L/K\) is
\emph{unramified over \(U\)} if the normalization of \(U\)
in \(L\) is finite \'etale over \(U\). More generally, an
algebraic extension of \(K\) is unramified over \(U\) if
each of its finite subextensions is so. In a fixed algebraic closure \(\overline K\) of \(K\),
let \(\Omega\) be the maximal extension of \(K\) unramified
over \(U\) and denote by \(\Oab\) its maximal abelian
subextension.  In the case of a smooth projective connected curve \(B\), we remove a finite set of points \(S\subseteq B(k)\) and
take \(U=B\setminus S\). Thus \(\Oab\) is the maximal
abelian extension of \(k(B)\) unramified outside \(S\).

We call the finite subextensions of \(\Oab/K\) the \emph{finite abelian levels}. Put \(\Gamma=\Gal(\Oab/K)\). For \(M\geq1\), let \(F_M\) be the fixed field of the subgroup \(\Gamma^M\) of \(M\)-th powers in \(\Gamma\). The \(F_M\) are finite over \(K\) and every finite abelian level is contained in some \(F_M\) (\S\ref{constants}).

Let \(A/K\) be an abelian variety and put \(T^{\ab}=\Tr_{\Oab/k}(A_{\Oab})\). We make no assumption on the reduction of \(A\) over \(U\). We consider two questions.
\begin{itemize}[label=--]
\item Is \(A(\Oab)/T^{\ab}(k)\) finitely generated?
\item Does \(A(\Oab)/T^{\ab}(k)\) have finite rank?
\end{itemize}
We shall prove that the rank is always finite. The group is finitely generated if and only if every morphism \(U\to T^{\ab}\) is constant.

\begin{main}\label{thm:A}
Let \(k\) be an algebraically closed field of characteristic zero, \(U\) a normal integral quasi-projective \(k\)-variety of positive dimension and \(A\) an abelian variety over \(K=k(U)\). For the maximal abelian extension \(\Oab\) unramified over \(U\), put
\[
r=\rk\bigl(\operatorname{Mor}_k(U,T^{\ab})/T^{\ab}(k)\bigr).
\]
Then there is an isomorphism of abelian groups
\[
A(\Oab)/T^{\ab}(k)\simeq\Q^r\oplus G_0,
\]
where \(G_0\) is finitely generated. In particular, the following assertions hold.
\begin{enumerate}
\item The ranks modulo trace at the finite abelian levels satisfy
\[
\sup_{\substack{K\subseteq L\subseteq\Oab\\ [L:K]<\infty}}\rk\bigl(A(L)/\Tr_{L/k}(A_L)(k)\bigr)=\rk\bigl(A(\Oab)/T^{\ab}(k)\bigr)<\infty.
\]
\item We have the following criteria for finite generation.
\begin{enumerate}[label=\textup{(\alph*)}]
\item \(A(\Oab)\) is finitely generated if and only if \(T^{\ab}=0\).
\item \(A(\Oab)/T^{\ab}(k)\) is finitely generated if and only if \(r=0\).
\end{enumerate}
\item We have \(r=0\) if and only if \(A(\Oab)=A(F_M)\) for some \(M\geq1\). For every such \(M\) and every cyclic level \(L/K\) of degree \(n\), we have
\[
A(L)=A(L_{\gcd(n,M)}),
\]
where \(L_d\) denotes the unique subextension of \(L/K\) of degree \(d\) for each \(d\mid n\).
\end{enumerate}
\end{main}

Suppose that \(U\) is smooth and let \(B\) be a smooth projective compactification of \(U\). Every rational map from \(B\) to \(T^{\ab}\) extends to a morphism~\cite[Chapter~I, Theorem~3.2]{MilneAV}. Thus, by the universal property of the Albanese variety,
\[
\operatorname{Mor}_k(U,T^{\ab})/T^{\ab}(k)\simeq T^{\ab}(K)/T^{\ab}(k)\simeq\Hom_k(\operatorname{Alb}(B),T^{\ab}).
\]
In particular, if \(B\) is a curve, then \(r=\rk\Hom_k(J_B,T^{\ab})\), where \(J_B=\Pic^0(B)\). For \(B=\PP^1\) we always have \(r=0\).

The appearance of \(\Q^r\) is explained by the following observation. Given a morphism \(f:U\to T^{\ab}\) and an integer \(n\geq1\), take a connected component of the pullback of \([n]:T^{\ab}\to T^{\ab}\) along \(f\). This gives a finite abelian \'etale cover of \(U\) over which \(f\) admits an \(n\)-division. Any two such divisions differ by a constant torsion point. We shall see that the images of all these divisions under the trace morphism give the maximal divisible subgroup of \(A(\Oab)/T^{\ab}(k)\). Since \([n]\) has finite fibres, a morphism whose \(n\)-fold multiple is constant is itself constant. Thus this subgroup vanishes precisely when every morphism \(U\to T^{\ab}\) is constant. When \(U\) is singular it matters that \(f\) be defined on all of \(U\), as the example of the cone over a plane cubic shows (Remark~\ref{higher-cone}).

The torsion subgroup of \(A(\Oab)/T^{\ab}(k)\) is finite. The torsion subgroup of \(A(\Oab)\) itself is finite if and only if \(T^{\ab}=0\). Indeed, in this case we apply Theorem~\ref{thm:A}\textup{(ii)(a)}, while for \(T^{\ab}\ne0\) the trace supplies points of every order.

For a constant abelian variety \(A_0\), the rank bound in
Theorem~\ref{thm:A}\textup{(i)} has a geometric interpretation.
For each finite abelian level \(L\), let \(U_L\to U\) be
the corresponding finite \'etale cover and let \(Y_L\) be
a smooth projective \(k\)-variety birational to \(U_L\),
so that \(k(Y_L)=L\). Then the ranks of
\(\Hom_k(\operatorname{Alb}(Y_L),A_0)\) are uniformly
bounded as \(L\) varies. In particular, the multiplicity
of a fixed simple abelian variety as an isogeny factor
of these Albanese varieties is bounded
(Corollary~\ref{bounded-multiplicity}). For curves this
gives a bound on its multiplicity in the Jacobians of
the covering curves.

The hypothesis on the characteristic is essential. In \S\ref{global-fields} we take \(k=\C\) or \(\overline{\F}_5\) and consider the elliptic curve
\[
\mathcal E_k/k(z)\colon\qquad y^2=x(x+1)(x+z^2)
\]
and the cyclic covers \(u_n^{3^n}=z\), tamely ramified only at \(0\) and \(\infty\). The \(j\)-invariant is nonconstant in both characteristics, so the trace is zero. By Ulmer's formula~\cite[Theorem~12.1]{UlmerLeg14}, for every \(n\geq1\) we have
\[
\rk\mathcal E_{\C}\bigl(\C(u_n)\bigr)=0,\qquad \rk\mathcal E_{\overline{\F}_5}\bigl(\overline{\F}_5(u_n)\bigr)=2\cdot3^n-2.
\]
\paragraph{Relation to previous work and further results.} Already in the case of elliptic curves over function fields of one variable, Theorem~\ref{thm:A} settles a long-standing open problem. Let \(B\) be a smooth projective geometrically connected curve over a number field \(k_0\) and let \(E/k_0(B)\) be a non-isotrivial elliptic curve. Silverman~\cite[after Theorem~2]{Sil} asked whether \(\rk E(k_0(Y))\) can tend to infinity in an unramified abelian tower of covers \(Y\to B\). Theorem~\ref{thm:A}\textup{(i)} gives a negative answer.

Ellenberg~\cite[Question~1, p.~1216]{Ell} formulates
Silverman's question more generally in terms of finite
generation. He allows the base curve to be open and
considers towers of covers \(Y_n\to U\) which become
\'etale and Galois over \(\overline{k}_0\). He asks
under what circumstances the groups
\[
    \bigcup_n E(k_0(Y_n))
    \qquad\text{and}\qquad
    \bigcup_n E(\overline{k}_0(Y_n))
\]
are finitely generated. Our result shows that when the covers are abelian
over \(\overline{k}_0\), both groups are finitely
generated. Indeed, taking \(k=\overline{k}_0\), both
embed in \(E(\Oab)\), which is finitely generated by
Theorem~\ref{thm:A}\textup{(ii)(a)}, since \(E\) is
non-isotrivial. In particular, both groups stabilize
at a finite level.

For unramified abelian covers, Silverman~\cite[Theorems~1 and~2]{Sil} estimates the arithmetic rank in terms of the number of Galois orbits on the deck group, assuming the Tate conjecture for the covering surface. Ellenberg~\cite[Corollary~2.13]{Ell} removed this assumption. For bounds allowing branching at places of good reduction, see P\'al~\cite{Pal} and Kloosterman~\cite[Corollary~4.15]{Kloosterman}. For certain geometric \(\Z_p\)-towers, under hypotheses on \(p\) and on the Galois action on a Selmer group, Ellenberg~\cite[Theorem~4.4]{Ell} proved finite generation for elliptic curves and Pacheco~\cite[\S4]{Pacheco} extended this result, modulo trace, to nonconstant abelian varieties.

Even for a fixed non-isotrivial elliptic curve \(E/\C(t)\), the boundedness of the Kummer tower
\[
\rk E\bigl(\C(t^{1/n})\bigr),\qquad n\geq1,
\]
was open in general. Silverman~\cite{Sil00} raised this question and Ulmer~\cite[\S9.7]{Ulmer} gave a heuristic for boundedness in characteristic zero. Stiller~\cite[Theorem~4.2]{Stiller} computed the ranks in a tower in which the maximum is \(56\). Fastenberg~\cite{Fast97,Fast,Fast09} studied further examples and proved uniform bounds under a numerical condition on the singular fibres. For other families see Berger~\cite[Theorem~1.2]{Berger12} and Aikawa~\cite{Aikawa19}. For a very general elliptic surface over \(\C\) with base \(\PP^1\) and height at least three, Ulmer~\cite[Theorem~1.1]{UlmerRat} proved that the generic fibre has no nonzero points over any finite rational extension of \(\C(t)\).

For abelian varieties of higher dimension, Ulmer~\cite[Theorem~4.5]{Ulmer07} proved boundedness in the Kummer tower for the quadratic twist of a constant abelian variety by \(t-1\). Ulmer and Zarhin~\cite[Theorem~1.1]{UZ} constructed absolutely simple Jacobians of every dimension \(g\geq2\) of rank \(2g\) over \(\overline{\Q}(t^{1/p^m})\) for every prime \(p\) and every \(m\geq0\).

Taking \(B=\PP^1\) and \(S=\{0,\infty\}\) in Theorem~\ref{thm:A}\textup{(iii)} settles Silverman's question about the Kummer tower. In fact, for every abelian variety over \(\C(t)\) all the points in the Kummer tower are defined over a single finite level. Corollary~\ref{roots} gives the same conclusion for towers obtained by adjoining roots of a fixed nonzero rational function on an arbitrary smooth projective complex curve, even when \(r>0\). Ulmer's conjecture on rational curves~\cite[\S6]{UlmerRat}
would imply that the ranks of a fixed non-isotrivial elliptic curve \(E/\C(t)\) are bounded in every tower
of rational function fields. In Proposition~\ref{ulmer-towers}
we show that the Mordell--Weil groups themselves stabilize whenever the genera of the Galois closures
of the levels over \(\C(t)\) are bounded. In particular, this holds if every level of the rational tower is Galois over \(\C(t)\).

\paragraph{Comparison with number fields.}
In \S\ref{global-fields} we consider the analogue of Theorem~\ref{thm:A}\textup{(i)} over number fields. For a number field \(K\) and a finite set \(S\) of finite
places, let \(\Oab_{K,S}\) be the maximal abelian extension of \(K\) unramified at all finite places outside \(S\). For every elliptic curve \(E/\Q\), Kato's theorem~\cite[Theorem~14.4]{Kato04} and the modularity theorem~\cite[Theorem~A]{BCDT01} imply that \(E(\Oab_{\Q,S})\) is finitely generated.

Surprisingly, even the rank bound can fail over a quadratic field. For \(E=X_0(11)\), \(K=\Q(\sqrt{-2})\) and \(S\) the set of places of \(K\) above \(3\), we have \(\rk E(\Oab_{K,S})=\infty\).
Over \(\Q\) the question remains open for arbitrary abelian varieties. We conjecture that \(A(\Oab_{\Q,S})\) is finitely generated for every abelian variety \(A/\Q\) and every finite set \(S\) of primes (see Conjecture \ref{conj:ab_nf}).

\paragraph{Arbitrary \'etale covers.}
For the Legendre scheme over \(\PP^1_\C\setminus\{0,1,\infty\}\), Shioda's theorem gives rank zero over every finite \'etale cover of the base~\cite[Theorem~2.5]{CZ}. Corvaja and Zannier~\cite[\S1.1]{CZ} ask more generally whether, for a fixed non-isotrivial elliptic scheme over a complex curve, the ranks are bounded over all such covers.

In \S\ref{unrestricted} we give a negative answer. We construct two pullbacks \(E,E'\) of the Legendre curve to \(\C(z)\) with the same six places of bad reduction. For \(E\) the base change is quadratic and ramifies over two points of good reduction. For \(E'\) it is \'etale over the locus of good reduction of the Legendre curve. Over the common locus of good reduction of \(E\) and \(E'\) we construct a nested tower of finite \'etale Galois covers of \(2\)-power degree with function fields \(K_n\) such that
\[
\rk E(K_n)\longrightarrow\infty,\qquad \rk E'(K_n)=0.
\]
In fact, we use the \(2\)-power torsion points of \(E'\) to construct the points of \(E\). The group \(E'(\bigcup_n K_n)\) contains all these torsion points and so, despite having rank zero, is not finitely generated.

\paragraph{Mordell's conjecture.}
Our second main result extends the function field Mordell theorem of Manin and Grauert~\cite{Manin,Grauert} to the unramified abelian tower. For the completion of Manin's original proof see Coleman~\cite{Coleman}. We return to the setting of Theorem~\ref{thm:A}. A variety over \(K\) is \emph{isotrivial} if over \(\overline K\) it is isomorphic to the base change of a variety over \(k\).

\begin{main}\label{thm:B}
Let \(k,U,K\) and \(\Oab\) be as in Theorem~\ref{thm:A}. Let \(X/K\) be a smooth projective geometrically connected curve of genus at least two. If \(X\) is non-isotrivial, then \(X(\Oab)\) is finite.
\end{main}

In particular, for \(K=k(B)\) with \(B\) a smooth projective connected curve, we may allow arbitrary ramification above any fixed finite set \(S\subset B(k)\). The abelian hypothesis cannot be omitted. Over the same tower as in the example of \(E\) and \(E'\), a non-isotrivial curve of genus two acquires infinitely many points (Corollary~\ref{cor:genus-two}).

\subsection{Outline of the proof of Theorem~\ref*{thm:A}}\label{intro:outline}

The main difficulty is to bound the ranks modulo trace independently of the finite abelian level. We first work over \(K=\C(B)\), with \(B\) a smooth projective connected curve and \(U=B\setminus S\), where \(S\) is finite and contains the places of bad reduction of \(A\). It suffices to bound the orders of the characters of \(H_1(U(\C),\Z)\) occurring in the complexified Mordell--Weil groups modulo trace. Indeed, if the orders of these \emph{active} characters divide \(h\), all the eigenspaces already occur over \(F_h\) (Proposition~\ref{activeorders}).

Let \(\chi\) be active of order \(N\geq3\) and let \(q:Y\to B\) be the corresponding cyclic cover. Over \(U\) multiplication of eigenfunctions identifies the eigenline \(\LL_{m\chi}\) in \(q_*\OO_Y\) with \(\LL_\chi^m\). If \(\LL_\chi|_U\) has order \(m_0\) in \(\Pic(U)\), we thus obtain \(m_0\) isomorphism classes, each occurring \(N/m_0\) times among the \(N\) multiples of \(\chi\). We shall prove that
\[
N^\beta\ll m_0\ll(\log N)^\alpha,
\]
where \(\alpha,\beta>0\) and the implied constants depend only on \(A/K\) and \(U\) (Propositions~\ref{polylog} and~\ref{eigenline-lower}). Together these estimates bound \(N\).

The proofs of both bounds rest on two new constructions, normalized relative monodromy and the Frobenius step. Since \(\chi\) is active, we can choose an algebraic section over \(Y\) with nonzero \(\chi\)-component modulo trace. After reduction modulo a suitable prime \(p\) we shall associate to it a sequence of nonzero cohomology classes on \(B\). The dimensions of the spaces in which they lie are bounded independently of \(Y\) and \(p\).

\paragraph{Normalized relative monodromy.}
After a fixed finite base change and shrinking \(U\), we may suppose that \(A\) is a factor of a Jacobian and is either constant or of zero geometric trace. In this reduction \(N\) and \(m_0\) decrease by at most a bounded factor. Assume first that
\begin{equation}\label{tracezero}
\Tr_{\overline K/\C}(A_{\overline K})=0.
\end{equation}
We wish to detect non-torsion sections by the variations of their abelian logarithms along loops. This approach was inspired by the work of the second author~\cite{Tr}, which originated in his Ph.D. thesis. By constructing loops which fix the periods and change an elliptic logarithm by a nonzero period, he gave an alternative, explicit proof of a theorem of Corvaja and Zannier~\cite[Theorem~2.1]{CZ}. We subsequently studied relative integral monodromy for ramified sections of higher-dimensional abelian schemes~\cite{DTmon}.

The variations along loops fixing all the periods form the relative integral monodromy group. To obtain the relative algebraic monodromy group studied by Andr\'e~\cite{And92,And}, one takes the Zariski closure of the simultaneous monodromy of the periods and the logarithm before passing to the kernel of the action on the periods. Since these operations need not commute, the nontriviality of the algebraic group does not by itself imply that of the integral group. In particular, we cannot conclude that loops fixing the periods suffice to detect every non-torsion section.

We therefore no longer require the loops to act trivially on the period lattice \(\Lambda\). As the covers are unramified over \(U\), paths in \(U\) lift to every level. To obtain closed lifts on every sheet, we restrict ourselves to loops in the commutator subgroup \(G'\) of \(\pi_1(U)\). Indeed, \(G'\) acts trivially on the fibres of every abelian cover. The variation along such a loop may now depend on the choice of logarithm.

By the theorem of the fixed part, the only period fixed by every element of \(\pi_1(U)\) is zero. The difficulty is to find a \emph{single} element \(\delta\in G'\) which fixes no nonzero period. We need this stronger property to determine a logarithm uniquely by its invariance under \(\delta\). Indeed, any period fixed by \(\delta\) could still be added to the logarithm. To find such a loop we show that zero is not a weight of the connected algebraic monodromy group on \(\Lambda_\C\). Hence the elements without eigenvalue \(1\) form a nonempty Zariski open subset of this group. By semisimplicity the image of \(G'\) meets this open set.

We can therefore cancel the variation of a logarithm along \(\delta\) by adding a unique element of \(\Lambda_\Q\). Clearing a common denominator depending only on \(\delta\), we obtain at every level a normalized logarithm of a fixed multiple of each section. The variations of this logarithm form a cocycle which vanishes at \(\delta\).

By construction \(\delta\) itself detects no section. We prove that a section is non-torsion precisely when some conjugate of \(\delta\) in \(G'\) changes the normalized logarithm by a nonzero period. The values of the cocycle on this conjugacy class generate the \emph{normalized integral monodromy group} and are Zariski dense in Andr\'e's group. We recover these periods from the Manin map. A nonzero variation gives a nonzero cohomology class, since the only coboundary vanishing at \(\delta\) is zero.

On the constant factor we simply integrate the pullbacks of invariant differentials along loops on \(Y\). In either case a single period evaluation detects a fixed positive proportion of the primitive multiples \(m\chi\). For each of them our section gives rise to a nonzero \(m\chi\)-component in de Rham cohomology.

\paragraph{The Frobenius step.}
Fix one such \(m\chi\) and a suitable prime \(p\nmid N\). We seek nonzero classes on \(B\) with coefficients in the successive eigenlines
\[
\LL_{m\chi},\qquad \LL_{pm\chi},\qquad \LL_{p^2m\chi},\qquad\ldots.
\]
The map \(f\mapsto f^p\) carries eigenfunctions from one eigenline to the next. In characteristic zero it is not additive and need not preserve the cocycle relation. We therefore reduce modulo \(p\), where it is \(p\)-semilinear and \(d(f^p)=0\).

The Deligne--Illusie splitting~\cite{DI} sends a graded class for the Hodge filtration to a logarithmic de Rham class, replacing the eigenline by its \(p\)-th tensor power. To iterate we need a lift to the first step of the filtration with coefficients in the next eigenline. This amounts to solving a linear equation with poles at \(S\) prescribed by the local monodromy. Where the obstruction vanishes, the graded image of the lift defines the \(p\)-semilinear \emph{Frobenius step}.

For our algebraic section the successive lifts are the character components of a single filtered class on \(Y\). In the case of zero geometric trace, crystalline Frobenius multiplies the associated divisor classes on a surface over \(Y\) by \(p\). In the constant case it commutes with pullback by the section. We project onto the whole Frobenius orbit of \(m\chi\) and rescale by a common power of \(p\) to obtain a nonzero reduction.

The comparison of Huyghe and Wach~\cite{HW} with divided Frobenius, applied before allowing logarithmic poles, shows that the splitting recovers the filtered class from its nonzero graded image. By equivariance and \(p\)-semilinearity the Frobenius step takes the \(p^im\chi\)-component \(\xi_i\) of this image to \(\xi_{i+1}\). Since the characters form a cycle, all the \(\xi_i\) are nonzero.

Each lift gives a differential on \(B\). In both proofs we choose the allowed poles so that no \(g+1\) consecutive differentials vanish, where \(g\) is the dimension of the chosen factor.

\paragraph{The upper bound.}
We vary the initial eigenline, keeping the allowed poles fixed for a sufficiently large number of steps independent of \(N\). With \(p\asymp(\log N)^2\), primitive multiples of \(\chi\) detected by the periods and conjugates of their eigenlines give a lower bound in terms of \(m_0\) for the number of distinct eigenlines after reduction.

For the opposite estimate we pair each eigenline with a class \(\xi_0\) as above. Suppose that all the obstructions vanish identically on an irreducible family of bounded degree containing sufficiently many of these pairs.

Since the poles are fixed, after \(j\) steps the eigenline varies by multiplication by \(p^j\) on \(J_B\), up to translation. On a suitable parameter curve this multiplies the degree of the pullback of a polarization by \(p^{2j}\), whereas by semilinearity the \(j\)-th differential is homogeneous of degree \(p^j\) in \(\xi_0\). The zero divisor on \(B\) of a nonzero component determines this eigenline up to a fixed twist. For large \(j\) the comparison forces the differential to vanish, which is impossible for \(g+1\) consecutive steps at our pairs.

The first generically nonzero obstruction still vanishes at our pairs, so we cover them by divisors of controlled degree and argue by induction on dimension. Comparing the two estimates gives the upper bound on \(m_0\) and excludes unramified \(\chi\) for large \(N\).

\paragraph{The lower bound.}
We now keep the initial eigenline fixed and vary the allowed poles. If the lower bound fails, there is a sequence with \(N\to\infty\) and \(m_0=N^{o(1)}\). The \(N/m_0\) multiples of \(\chi\) giving the same eigenline on \(U\) differ by characters coming from roots of units.

Let \(W_0\) be the space of initial graded classes and \(d\) a uniform bound for its dimension. For a different choice of \(p\) we can vary the local monodromy at \(S\) among these multiples while keeping the eigenline fixed even on \(B\). This gives us several possible pole bounds at each of \(n=d(g+1)\) steps.

We apply each available Frobenius step to its domain in \(W_i\) and take for \(W_{i+1}\) an image of least dimension. By semilinearity each image has dimension at most that of its domain.

Thus if the dimension does not drop, every available step is defined on all of \(W_i\). We show that for each class in \(W_i\) the lifting equation then admits a solution satisfying the smallest pole bound at each point of \(S\). With these bounds the components of the differential are sections of a line bundle of negative degree and vanish.

A discrepancy estimate of Dimitrov and Habegger~\cite{DH} allows us to realize the whole chain by a single primitive multiple \(m\chi\) detected by the periods. The corresponding nonzero classes \(\xi_i\) belong to \(W_i\) by induction. Thus the dimension drops whenever the differential is nonzero, hence at least once in each of the \(d\) blocks of \(g+1\) steps. Since \(\dim W_0\leq d\), we obtain the contradiction
\[
W_n=0,\qquad 0\ne\xi_n\in W_n.
\]

\subsection{Organization of the paper and declarations}\label{intro:overview}\label{intro:overview}

In \S\ref{proof-A} we deduce Theorem~\ref{thm:A} from the two bounds on \(m_0\) stated in Propositions~\ref{polylog} and~\ref{eigenline-lower}. We prove both bounds in \S\ref{sec:frob}, using the period evaluations of \S\ref{loops} and the cohomological comparisons in Appendix~\ref{app:frobeniusformulas}. In \S\ref{sec:mordell} we deduce Theorem~\ref{thm:B} from Theorem~\ref{thm:A} and Grauert's theorem. In \S\ref{kummer-towers} we prove stabilization in Kummer towers and apply this result to the Galois case of Ulmer's question. The rank bound can fail for abelian covers with varying branch locus (\S\ref{branch}). In \S\ref{unrestricted} we keep the open curve fixed and show that both theorems can fail without the abelian hypothesis. Finally, in \S\ref{global-fields} we discuss the analogue of the rank bound over global fields and the role of the characteristic.

\paragraph{Funding.}
The first author is supported by the National Natural
Science Foundation of China under RFIS-I 2025,
Grant No.~W2533007, for the project
\emph{Interdisciplinary Perspectives in Diophantine Geometry:
Analytic, Dynamical and Arithmetic Explorations}
and by the Zhejiang Science and Technology Development Fund
under [2024] No.~28 for the project
\emph{New Perspectives in Diophantine Geometry}.

\paragraph{Declaration on the use of AI.}
This project began several years ago and originated in the second author's Ph.D. thesis and his work on the explicit construction of loops detecting non-torsion sections of elliptic schemes~\cite{Tr}. The extension of this approach to abelian schemes in \S\ref{loops} builds on the authors' joint work~\cite{DTmon}.

Before using AI in this project, the authors had introduced the normalized logarithm and the associated normalized integral monodromy group (Definition~\ref{normalized}) and had reduced the boundedness problem, in the case of zero geometric trace, to bounding the orders of the active characters (\S\ref{active}). They had also constructed examples of non-isotrivial elliptic curves of infinite Mordell--Weil rank over \(\Omega\), thereby answering a question of Corvaja and Zannier in the negative (see \S\ref{unrestricted}).

The principal outstanding difficulty was to establish a uniform bound on the orders of the active characters in the general case. The authors proposed to investigate the extent to which normalized integral monodromy detects divisibility and how its generators can be recovered from the Manin map (\S\ref{operator-sub}). Their idea was to study the growth of the number of active characters of order \(N\) as \(N\) increases. Since this number is either zero or at least \(\varphi(N)\), a sufficiently slow growth would force the orders to be bounded. They expected that reduction modulo suitable primes would impose simultaneous restrictions on the primitive multiples of an active character, thereby excluding characters of arbitrarily large order.

The authors discussed these ideas and their proposed strategy with OpenAI's GPT models. In the course of these discussions, the models suggested a mathematical framework that enabled the authors to implement their strategy and complete the proofs of Propositions~\ref{polylog} and~\ref{eigenline-lower} in \S\ref{sec:frob}. In particular, the models assisted in formulating the argument linking the nonvanishing of successive Frobenius images of logarithmic Chern classes (\S\ref{sec:relative-step}) to the construction of sequences of Frobenius steps forcing the dimension of the space of possible images to decrease to zero (\S\ref{prescribe}).

The authors also used these models to identify relevant literature, investigate possible overlaps with existing results, examine the mathematical arguments for gaps and errors, and assist in drafting and revising portions of the manuscript.

The authors take full responsibility for the contents of the manuscript, including the correctness of all mathematical statements and proofs and the accuracy of the references.

\subsection{Notation and conventions}\label{notations}

Unless otherwise specified, \(B\) is a smooth projective connected complex curve, \(K=\C(B)\) and \(A/K\) is an abelian variety of dimension \(g\geq1\). We put \(U=B\setminus S\), where \(S\subset B(\C)\) is a finite set containing the places of bad reduction of \(A\). We call the points of \(S\) the marks.

In \S\ref{higher-bases} the complex base may have arbitrary positive dimension. The field of constants in \S\ref{constants} and \S\ref{sec:mordell} may be any algebraically closed field of characteristic zero. In \S\ref{sec:frob} we use the integral models of Appendix~\ref{app:frobeniusformulas} to reduce to positive characteristic, as outlined in \S\ref{intro:outline}. Section~\ref{global-fields} treats number fields and function fields in positive characteristic.

We use the same notation for a smooth complex algebraic curve and its associated Riemann surface. For a smooth projective connected curve \(Y\) we write \(g(Y)\) for its genus and \(J_Y=\Pic^0(Y)\) for its Jacobian. By a section of an abelian scheme we mean an algebraic section.

Since the base \(U\) in Theorem~\ref{thm:A} is normal, every connected finite \'etale cover \(V\to U\) is the normalization of \(U\) in \(k(V)\). Thus, up to isomorphism, \(V\mapsto k(V)\) identifies these covers with the finite subextensions of \(\Omega/K\). The finite abelian levels correspond to those covers which are Galois with abelian group.

For a complex curve \(U=B\setminus S\), a finite-order character \(\chi\) of \(H_1(U(\C),\Z)\) is unramified in the sense of Definition~\ref{local-weights} precisely when the associated cyclic cover of \(U\) extends to a finite \'etale cover of \(B\).

For a group \(H\) we write \(H'=[H,H]\) and denote by \(\widehat H\) the profinite completion of \(H\). We take \([g,h]=ghg^{-1}h^{-1}\) and compose paths from right to left, so that in \(gh\) we first follow \(h\) and then \(g\).

For an abelian group \(M\) we write \(M_{\tor}\) for its torsion subgroup and put \(M_\Q=M\otimes_\Z\Q\), \(M_\C=M\otimes_\Z\C\) and \(\rk M=\dim_\Q M_\Q\). The action \((f,P)\mapsto f(P)\) makes \(A(\overline K)_\Q\) a left module over \(\End_{\overline K}(A)\otimes_\Z\Q\).

For an algebraic group \(\mathbf G\) we denote by \(\mathbf G^\circ\) its identity component in the Zariski topology and by \(\overline\Gamma^{\mathrm{Zar}}\) the Zariski closure of a subgroup \(\Gamma\subseteq\mathbf G\). We identify a vector group over \(\Q\) with its space of rational points.

%% file: 02-theorem-A-bounds.tex
\section{Deduction of Theorem~\ref*{thm:A} from the bounds on character orders}\label{proof-A}

We retain the notation of \S\ref{notations}. Thus \(B\) is a smooth projective connected complex curve, \(K=\C(B)\) and \(A/K\) is an abelian variety of dimension \(g\geq1\). We fix a finite set \(S\subset B(\C)\) containing the places of bad reduction of \(A\) and put \(U=B\setminus S\). We make no assumption on the trace of \(A\).

Our aim is to deduce Theorem~\ref{thm:A} from a bound on the orders of the characters of \(H_1(U(\C),\Z)\) occurring in the complexified Mordell--Weil groups modulo trace. The main difficulty is to obtain a bound independent of the finite abelian level. We defer the proof of this bound to the following sections. Here we first show that such a bound exists if and only if \(A(\Oab)/T^{\ab}(\C)\) has finite rank. We then use finite rank to determine the structure of this group.

\subsection{Monodromy action on the maximal unramified abelian  extension}\label{unramified}

Since \(A\) has good reduction at every point of \(U\), it extends to an abelian scheme \(\pi:\mathcal A\to U\) with generic fibre \(A\). We allow \(S\) to contain points of good reduction as well. Notice that \(S\) may be empty. Fix \(u\in U(\C)\) and put \(G=\pi_1(U(\C),u)\). We identify \(\Lambda=H_1(\mathcal A_u(\C),\Z)\) with the period lattice \(\ker(\exp_u:\Lie(\mathcal A_u)\to\mathcal A_u(\C))\). The monodromy of the periods gives a representation
\[
\rho:G\longrightarrow\GL(\Lambda).
\]
We denote by
\[
\mathbf H=\bigl(\overline{\rho(G)}^{\,\rm Zar}\bigr)^\circ\subseteq\GL(\Lambda_\Q)
\]
the connected algebraic monodromy group of \(\mathcal A\), where the Zariski closure is taken over \(\Q\).

\begin{lem}\label{monodromy}
The group \(\mathbf H\) is semisimple and is unchanged upon replacing \(G\) by a subgroup of finite index. If, moreover, \(A\) has zero geometric trace, then \(\Lambda_\Q^{\mathbf H}=0\).
\end{lem}

\begin{proof}
Semisimplicity follows from \cite[Corollary~4.2.9(a)]{Del}. The second assertion follows immediately from the definition of \(\mathbf H\).

Assume now that \(A\) has zero geometric trace. After a finite \'etale base change, we may assume that \(\rho(G)\) is Zariski dense in \(\mathbf H\). Thus, $\Lambda_\Q^{\mathbf H}=\Lambda_\Q^G=0$, where the last equality follows from the theorem of the fixed part \cite[Corollary~4.1.2 and (4.4.3)]{Del} and \eqref{tracezero}.
\end{proof}

The monodromy of the periods also determines which torsion points of \(\mathcal A_u(\C)\) extend to sections over a given cover of \(U\). The exponential map identifies \(\Lambda_\Q/\Lambda\) with \(\mathcal A_u(\C)_{\tor}\), compatibly with the action of \(G\). Since \(\mathcal A[n]\to U\) is finite \'etale for every \(n\geq1\), a point of \(\mathcal A_u[n](\C)\) extends to a section of \(\mathcal A[n]\) over a pointed connected finite \'etale cover of \(U\) if and only if it is fixed by the corresponding subgroup of \(G\). Such a section is unique.

Fix an algebraic closure \(\overline K\) of \(K\). Given a finite extension \(L/K\) in \(\overline K\), let \(B'\) be the normalization of \(B\) in \(L\) and let \(\overline\varphi:B'\to B\) be the corresponding finite cover. Put \(V=\overline\varphi^{-1}(U)\) and \(\mathcal A_V=\mathcal A\times_U V\). By properness, restriction to the generic fibre gives
\[
\mathcal A_V(V)=A(L),\qquad L=\C(V)=\C(B').
\]
We shall also view a section of \(\mathcal A_V\to V\) as a morphism \(V\to\mathcal A\) over \(U\). Put
\[
\Omega=\bigcup_{\substack{L/K\ \mathrm{finite}\\ \mathrm{unramified\ over}\ U}}L.
\]
These extensions are stable under composita and Galois closures, so \(\Omega/K\) is Galois. We fix compatible base points above \(u\) on the covers corresponding to the finite subextensions of \(\Omega/K\). By the Riemann existence theorem \cite[Exp.~XII, Th\'eor\`eme~5.1 and Corollaire~5.2]{SGA}, this choice identifies \(\widehat G\) with \(\Gal(\Omega/K)\).

For a finite level \(L=\C(V)\) in \(\Omega\), let \(\varphi:(V,v)\to(U,u)\) be the corresponding pointed connected finite \'etale cover. Via the injection \(\varphi_*\) we identify \(G_V=\pi_1(V(\C),v)\) with the subgroup of \(G\) consisting of homotopy classes of loops whose lifts starting at \(v\) are closed. If \(\rho_V\) denotes the monodromy of the periods of \(\mathcal A_V\), then
\[
[G:G_V]=[L:K],\qquad \rho_V=\rho|_{G_V}.
\]

The importance of the unramifiedness assumption is that it allows us to work with the same fundamental group throughout the tower, since \(G\) acts on the fibre above \(u\) at every finite level. Put \(V_u=\varphi^{-1}(u)\). For \(x\in V_u\) and \(\gamma\in G\), denote by \(\gamma x\) the endpoint of the lift of \(\gamma\) starting at \(x\).

We now restrict our attention to the maximal abelian subextension of \(\Omega/K\),
\[
\Oab=\bigcup_{\substack{L/K\ \mathrm{finite\ abelian}\\\mathrm{unramified\ over}\ U}}L.
\]
Let \(\varphi:(V,v)\to(U,u)\) be as above and put \(L=\C(V)\). Denote by \(G'=[G,G]\) the commutator subgroup of \(G\). Recall that
\[
L\subseteq\Oab\quad\Longleftrightarrow\quad L/K\text{ is abelian}\quad\Longleftrightarrow\quad G'\subseteq G_V.
\]
The advantage of restricting to abelian extensions is that we can work with a subgroup of loops independent of the level. Indeed, at every finite abelian level, the action of \(G\) on the fibre \(V_u\simeq G/G_V\) factors through \(G/G'\). Consequently, every \(\beta\in G'\) lifts to a closed loop on every sheet, simultaneously at all finite abelian levels.

It follows that a torsion point of \(\mathcal A_u(\C)\) extends to a section over a finite abelian cover of \(U\) if and only if its stabilizer in \(G\) contains \(G'\). Indeed, the stabilizer has finite index, since the orbit of a point of order \(n\) is contained in \(\mathcal A_u[n](\C)\). Thus, if it contains \(G'\), it defines a finite abelian cover over which the point extends. Specialization at the chosen points above \(u\) therefore gives an isomorphism
\begin{equation}\label{torsion-invariants}
    A(\Oab)_{\tor}\simeq(\Lambda_\Q/\Lambda)^{G'}.
\end{equation}

Put
\[
    \Pi=G/G'\simeq H_1(U(\C),\Z)
\]
and write \(\bar\gamma\) for the image of \(\gamma\in G\) in
\(\Pi\). At every finite abelian level \(L=\C(V)\), the
inclusion \(G'\subseteq G_V\) gives the natural surjection
\[
    \tau_L:\Pi\twoheadrightarrow G/G_V\simeq\Gal(L/K).
\]
The identification \(\widehat G\simeq\Gal(\Omega/K)\)
depends on the choice of compatible base points only up to
inner automorphisms. Since \(\Gal(L/K)\) is abelian,
\(\tau_L\) is independent of this choice.

The homomorphisms \(\tau_L\) are compatible with restriction. By the universal property of the inverse limit, we therefore
obtain a canonical homomorphism
\[
    \tau:\Pi\longrightarrow
    \varprojlim_L\Gal(L/K)=\Gal(\Oab/K),\qquad
    a\longmapsto\bigl(\tau_L(a)\bigr)_L.
\]
As \(L\) varies, the kernels of the \(\tau_L\) run through
all the subgroups of finite index in \(\Pi\). Thus, passing
to the inverse limit in the isomorphisms
\(\Pi/\ker\tau_L\simeq\Gal(L/K)\), we obtain a canonical
isomorphism \(\widehat\Pi\simeq\Gal(\Oab/K)\) fitting into the commutative diagram
\begin{equation}\label{diag:tau}
\begin{tikzcd}[column sep=large, row sep=large]
    \Pi \arrow[r, hook]
        \arrow[d, two heads, "\tau_L"']
        \arrow[dr, "\tau"]
    & \widehat{\Pi} \arrow[d, "\sim"] \\
    \Gal(L/K)
    & \Gal(\Oab/K)
        \arrow[l, two heads, "\operatorname{res}_L"]
\end{tikzcd}
\end{equation}
for every finite abelian level \(L\), where the upper horizontal
arrow is the canonical map to the profinite completion and the
lower one is the restriction homomorphism
\(\sigma\mapsto\sigma|_L\). In particular, \(\tau\) is injective
since \(\Pi\) is free abelian of finite rank.

Since \(A\) is defined over \(K\), the homomorphism \(\tau\)
induces an action of \(\Pi\) on \(A(\Oab)\), which we also
denote by \(\tau\). More explicitly, regarding
\(P\in A(\Oab)\) as a \(K\)-morphism
\(P:\operatorname{Spec}\Oab\to A\), we put
\[
    \tau(a)P=P\circ\operatorname{Spec}(\tau(a))
    \qquad(a\in\Pi).
\]
Since \(A\) is a group scheme over \(K\), this action respects
addition.  Since \(L/K\) is Galois, \(A(L)\) is \(\Pi\)-stable.
Moreover, by the commutativity of diagram~\eqref{diag:tau},
the action of \(\Pi\) on \(A(L)\) is given by
\[
    \tau(a)P=P\circ\operatorname{Spec}(\tau_L(a))
    \qquad(a\in\Pi,\ P\in A(L)).
\]
Fix a finite abelian level \(L=\C(V)\). Since the monodromy
action on \(V_u\) factors through \(\Pi\), we may write
\(v_a=\gamma v\) whenever \(\bar\gamma=a\). Let \(t_a\) be
the unique deck transformation carrying \(v\) to \(v_a\).
Since analytic continuation along \(\gamma\) takes the local
inverse of \(\varphi\) through \(v\) to the one through \(v_a\),
we have
\begin{equation}\label{deck}
    \tau(a)f=f\circ t_a,\qquad \tau(a)P=P\circ t_a
    \qquad(f\in L,\ P\in A(L)).
\end{equation}

On torsion points we can compare this action with the monodromy
of the periods. The isomorphism~\eqref{torsion-invariants}
is \(\Pi\)-equivariant. Indeed, for \(P\in A(L)_{\tor}\)
and \(\gamma\in G\), we have by~\eqref{deck}
\[
    (\tau(\bar\gamma)P)(v)=P(\gamma v)=\gamma\cdot P(v).
\]
The important point is that the same finitely generated
free abelian group, namely the homology group of the base
\(U\), realizes the full Galois action on the Mordell--Weil
group at every finite abelian level. Indeed, by the
commutativity of diagram~\eqref{diag:tau} and the
surjectivity of \(\tau_L\), for every \(P\in A(L)\) we have
\[
    H_1(U(\C),\Z)\cdot P
    =\Gal(L/K)\cdot P
    =\Gal(\Oab/K)\cdot P.
\]

\subsection{Active characters}\label{active}
Since the Galois group of each finite level is finite
and abelian, its action on the Mordell--Weil group modulo
trace, after extension of scalars to \(\C\), is simultaneously
diagonalizable. The advantage of the action introduced in
\S\ref{unramified} is that we can index the resulting
eigenspaces by characters of the same group \(\Pi\) at
every level.

We shall see that the rank modulo trace increases precisely
when a new character appears in this decomposition, and that
bounding the ranks amounts to bounding the orders of these
characters.

We first recall some facts about characters. Since we shall also consider representations in characteristic \(p\), we begin over an arbitrary field \(k\).

\begin{defn}
    Let \(k\) be a field. A \emph{character} of \(\Pi\) with values in \(k\) is a homomorphism \(\chi:\Pi\to k^\times\) of finite order.
\end{defn}

We write characters additively and their values multiplicatively, so that \((m\chi)(a)=\chi(a)^m\) for every \(m\in\Z\) and \(a\in\Pi\). If \(\chi\) has order \(N\), we call \(m\chi\) a \emph{primitive multiple} of \(\chi\) whenever \((m,N)=1\).

To see how characters arise in the study of linear
representations of \(\Pi\), let \(W\) be a \(k\)-vector space
endowed with a linear action \(\tau\) of \(\Pi\). Since \(\Pi\)
is finitely generated and abelian, the operators \(\tau(a)\),
with \(a\in\Pi\), commute and are simultaneously diagonalizable
whenever each of them is diagonalizable. This need not hold
for an arbitrary representation of \(\Pi\).

Let \(w\) be a common eigenvector of the operators
\(\tau(a)\), \(a\in\Pi\). The corresponding eigenvalues
define a homomorphism \(\lambda:\Pi\to k^\times\) by
\(\tau(a)w=\lambda(a)w\) for every \(a\in\Pi\).
In general, \(\lambda\) may have infinite order and hence
need not be a character in our sense.

\begin{defn}\label{occurrence}
For every character \(\chi:\Pi\to k^\times\), we call
\[
    W_\chi=\{w\in W:\tau(a)w=\chi(a)w
    \text{ for every }a\in\Pi\}
\]
the \emph{\(\chi\)-eigenspace} of \(W\). We say that \(\chi\)
\emph{occurs} in \(W\) if \(W_\chi\ne0\).
\end{defn}

Let \(H\) be a finite quotient of \(\Pi\) and denote by
\(q:\Pi\twoheadrightarrow H\) the natural projection.
Every homomorphism \(H\to k^\times\) has finite order and
is therefore a character. Via the map
\(\chi\mapsto\chi\circ q\) we identify the characters of
\(H\) with the characters of \(\Pi\) factoring through \(q\).

Suppose now that the action of \(\Pi\) on \(W\) factors
through \(q\) and denote by \(\tau_H\) the induced action
of \(H\) on \(W\), so that \(\tau=\tau_H\circ q\).
Since \(\ker q\) acts trivially on \(W\), the homomorphism
\(\lambda\) associated with any common eigenvector factors
through \(q\) and hence has finite order. Thus every common
eigenvector belongs to the eigenspace of some character of
\(H\), and only finitely many characters occur in \(W\).

Under the above identification of characters, the eigenspaces
for the two actions coincide. Indeed, since \(q\) is surjective,
for every character \(\chi\) of \(H\) we have
\[
    W_{\chi\circ q}
    =\{w\in W:\tau_H(h)w=\chi(h)w
    \text{ for every }h\in H\}.
\]
We shall denote this common eigenspace simply by \(W_\chi\).

\begin{lem}\label{diagonalization}
Suppose that \(k\) is algebraically closed and that the
action of \(\Pi\) on \(W\) factors through a finite quotient
\(H\) whose order is invertible in \(k\). Then the operators
\(\tau(a)\), \(a\in\Pi\), are simultaneously diagonalizable.
More precisely, we have
\[
    W=\bigoplus_{\chi\in\Hom(H,k^\times)} W_\chi\,.
\]
 The nonzero summands in this decomposition correspond
precisely to the characters occurring in \(W\).
\end{lem}

\begin{proof}
For every character \(\chi:H\to k^\times\) consider the
projector onto \(W_\chi\) given by
\begin{equation}\label{eq:character-projector}
    e_\chi=\frac{1}{|H|}\sum_{h\in H}
    \chi(h)^{-1}\tau_H(h).
\end{equation}
Indeed, changing variables in the sum gives
\(\tau_H(g)e_\chi=\chi(g)e_\chi\) for every \(g\in H\),
while \(e_\chi\) acts as the identity on \(W_\chi\).
Notice that the construction of these projectors only
requires that \(|H|\) be invertible in \(k\).

Since \(k\) is algebraically closed, \(H\) has exactly
\(|H|\) characters with values in \(k\), and these separate
the elements of \(H\). Indeed, writing \(H\) as a product
of cyclic groups, we may send a generator of each cyclic
factor of order \(n\) to any of the \(n\) distinct roots
of \(X^n-1\) in \(k\). The orthogonality relations for
characters then give
\[
    \sum_\chi e_\chi=\operatorname{id}_W,\qquad
    e_\chi e_{\chi'}=0\quad\text{for }\chi\ne\chi',
\]
whence the asserted decomposition.
\end{proof}

We now return to the action of \(\Pi\) on the Mordell--Weil
groups and take \(k=\C\). For \(K\subseteq L\subseteq\overline K\)
put
\[
    V_A(L)=\bigl(A(L)/\Tr_{L/\C}(A_L)(\C)\bigr)\otimes_\Z\Q.
\]
Since the trace may increase upon extending the ground field,
we first check that points which are independent modulo trace
remain so after base change. This will allow us to regard the
spaces \(V_A(L)\), as \(L\) ranges over the finite abelian
levels, as subspaces of \(V_A(\Oab)\) and to compare their
character decompositions after extension of scalars to \(\C\).

\begin{lem}\label{pullback-trace}\leavevmode
\begin{enumerate}
    \item For \(K\subseteq L\subseteq L'\subseteq\overline K\),
    pullback induces an injection
    \(V_A(L)\hookrightarrow V_A(L')\).

    \item The action of \(\Pi\) on \(A(\Oab)\) descends to
    \(V_A(\Oab)\). For every \(K\subseteq L\subseteq\Oab\),
    the subspace \(V_A(L)\) is \(\Pi\)-stable and
    \[
        V_A(L^H)=V_A(L)^H
    \]
    for every subgroup \(H\) of \(\Pi\).
\end{enumerate}
\end{lem}

\begin{proof}
(i) By the universal property of the trace, pullback sends
\(\Tr_{L/\C}(A_L)(\C)\) into \(\Tr_{L'/\C}(A_{L'})(\C)\)
and hence induces a homomorphism \(V_A(L)\to V_A(L')\).

For \(K\subseteq E\subseteq\overline K\), write \(E\) as
the union of its finite subextensions \(F/K\). By
\cite[Lemma~5.3 and Remark~6.7]{Conrad}, the natural map
\(\Tr_{F/\C}(A_F)\to\Tr_{E/\C}(A_E)\) is an isomorphism
for all sufficiently large \(F\). Since \(A(E)=\bigcup_F A(F)\),
we obtain
\[
    V_A(E)=\varinjlim_F V_A(F).
\]
The transition maps are injective by \cite[Lemma~9.16]{Conrad},
since their kernels before tensoring with \(\Q\) are finite.
Applying this to \(E=L\) and \(E=L'\) proves (i).

(ii) Let \(K\subseteq L\subseteq\Oab\). Since \(\Oab/K\)
is abelian, \(L\) is \(\Pi\)-stable. By the universal property
of the trace, every conjugate of the trace morphism of \(A_L\)
under \(\Pi\) factors through the trace morphism itself.
Thus \(\Pi\) preserves \(\Tr_{L/\C}(A_L)(\C)\), and the
induced actions on the spaces \(V_A(L)\) are compatible with
pullback.

Finally, let \(v\in V_A(L)^H\) and choose \(n\geq1\) such
that \(nv\) is represented by a point \(P\in A(L)\).
Since \(P\) is defined at a finite level, its \(H\)-orbit
\(\{P_1,\ldots,P_r\}\) is finite. The sum \(P_1+\cdots+P_r\)
belongs to \(A(L^H)\) and represents \(rnv\). Hence
\(v\in V_A(L^H)\), and the reverse inclusion is clear.
\end{proof}

\begin{defn}\label{activecharacter}
Let \(K\subseteq L\subseteq\Oab\). We say that a character \(\chi\) of \(\Pi\) is \emph{active on \(L\)} for \(A\) if it occurs in \(V_A(L)\otimes_\Q\C\). We simply say that \(\chi\) is \emph{active} if it is active on \(\Oab\).
\end{defn}

If \(A\) has zero geometric trace, we have \(T^{\ab}=0\), so that the active characters are precisely those occurring in \(A(\Oab)_\C\). For a constant abelian variety \(A_0\) and a finite level
\(L=\C(Y)\), the universal property of the Jacobian gives,
as recalled in the introduction, a canonical isomorphism
\[
    V_{A_0}(L)\simeq\Hom_\C(J_Y,A_0)\otimes_\Z\Q.
\]
For \(K\subseteq L\subseteq\Oab\) put
\[
    W_L=V_A(L)\otimes_\Q\C,\qquad W=W_{\Oab}.
\]
By Lemma~\ref{pullback-trace} we may regard each \(W_L\)
as a \(\Pi\)-stable subspace of \(W\). Let \(L\) be a finite abelian level. Since the action of
\(\Pi\) on \(W_L\) factors through \(\Gal(L/K)\),
Lemma~\ref{diagonalization} gives
\[
    W_L=\bigoplus_{\chi\in\Hom(\Gal(L/K),\C^\times)}
    (W_L)_\chi,
\]
with projectors \(e_\chi\) given by
\eqref{eq:character-projector}. As usual, we regard the
characters of \(\Gal(L/K)\) as characters of \(\Pi\)
via \(\tau_L\). These decompositions are compatible with pullback. Indeed,
for every character \(\chi\) of \(\Pi\) we have
\[
    (W_L)_\chi=W_L\cap W_\chi.
\]
Since every finite collection of elements of \(W\) is
contained in \(W_L\) for some finite abelian level \(L\),
passing to the union gives
\[
    W=\bigoplus_{\chi\ \mathrm{active}}W_\chi.
\]

At each finite abelian level \(L\), the action of \(\Pi\)
on \(W_L\) factors through \(\Gal(L/K)\). However, the
order of this group is \([L:K]\), which need not be bounded
as \(L\) varies. We ask whether there exists a single finite
quotient of \(\Pi\), independent of the level, through which
the action on \(W\) factors.

It suffices to consider quotients of the form \(\Pi/h\Pi\),
where \(h\geq1\) is an integer. Indeed, every finite quotient
of \(\Pi\) of exponent \(h\) is a quotient of \(\Pi/h\Pi\),
which is itself finite since \(\Pi\) is finitely generated.
Recall that the corresponding level \(F_h\) is the fixed
field of \(h\Pi\) in \(\Oab\).

The following proposition shows that the existence of such
a quotient amounts precisely to the boundedness of the ranks
modulo trace throughout the tower.

\begin{prop}\label{activeorders}\leavevmode
\begin{enumerate}
    \item We have
    \[
        \dim_\Q V_A(\Oab)=\sup_L\dim_\Q V_A(L),
    \]
    where \(L\) runs over the finite abelian levels.

    \item Let \(\chi\) be active and let \(L\) be a finite
    abelian level. Then \(\chi\) is active on \(L\) if and
    only if it factors through \(\Gal(L/K)\). In this case
    \((W_L)_\chi=W_\chi\) and all the primitive multiples
    of \(\chi\) are active on \(L\).

    \item For every integer \(h\geq1\), we have
    \(V_A(\Oab)=V_A(F_h)\) if and only if the action of
    \(\Pi\) on \(W\) factors through \(\Pi/h\Pi\).
    These conditions hold precisely when the order of
    every active character divides \(h\).
\end{enumerate}
In particular, \(A(\Oab)/T^{\ab}(\C)\) has finite rank
if and only if the orders of the active characters are
bounded.
\end{prop}

\begin{proof}
(i) Since every finite abelian level \(L\) is contained in
\(F_{n!}\) for \(n\) sufficiently large, we have
\[
    V_A(\Oab)=\bigcup_{n\geq1}V_A(F_{n!}).
\]
The assertion follows since the union is increasing.

(ii) Put \(H=\ker\tau_L\). Since \((\Oab)^H=L\),
Lemma~\ref{pullback-trace}(ii) gives, after complexification,
\begin{equation}\label{level-eigenspaces}
    W_L=W^H=\bigoplus_{\chi\,:\,\chi|_H=1}W_\chi.
\end{equation}
Thus an active character \(\chi\) is active on \(L\)
precisely when it factors through \(\Gal(L/K)\), in which
case \((W_L)_\chi=W_\chi\). Since the action on \(V_A(L)\)
is defined over \(\Q\), the characters occurring in \(W_L\)
are stable under Galois conjugation. The conjugates of
\(\chi\) are precisely its primitive multiples.

(iii)  Since \(\ker\tau_{F_h}=h\Pi\), taking \(L=F_h\)
in \eqref{level-eigenspaces} gives
\[
    W_{F_h}=W^{h\Pi}
    =\bigoplus_{\chi\,:\,\ord\chi\mid h}W_\chi,
\]
where the second equality follows from
\(\chi(ha)=\chi(a)^h\) for every \(a\in\Pi\).
The first equality shows that \(V_A(\Oab)=V_A(F_h)\)
if and only if \(h\Pi\) acts trivially on \(W\), i.e.\
if the action of \(\Pi\) on \(W\) factors through
\(\Pi/h\Pi\). Comparing the second equality with the
decomposition of \(W\) into character eigenspaces, we see
that \(W^{h\Pi}=W\) precisely when the order of every
active character divides \(h\).

Finally, by the Lang--N\'eron theorem~\cite{LN}, each
\(V_A(F_{n!})\) is finite-dimensional. Thus the increasing
union in \textup{(i)} is finite-dimensional if and only if
it stabilizes. By \textup{(iii)} this amounts to requiring
that the orders of all active characters divide \(n!\)
for some \(n\geq1\), or equivalently that they be bounded.
\end{proof}
It remains to bound the orders of the active characters.
Let \(\chi\) be a character of \(\Pi\) of order \(N\).
Since \(\Pi/\ker\chi\simeq\chi(\Pi)\), the field
\[
    K_\chi=(\Oab)^{\ker\chi}
\]
is a cyclic extension of \(K\) of degree \(N\). If \(\chi\) is active, then by Proposition~\ref{activeorders}\textup{(ii)} \(K_\chi\) is the smallest level on which it is active, and \((W_{K_\chi})_\chi=W_\chi\).
Denote by \(q_\chi:Y_\chi\to B\) the corresponding
cyclic cover. We shall use this cover to associate to
\(\chi\) a line bundle \(\LL_\chi\) on \(B\).
When \(\chi\) is active, we shall obtain upper and lower
bounds for the order of \(\LL_\chi|_U\) in \(\Pic(U)\)
which are incompatible for \(N\) sufficiently large.

Let \(q:Y\to B\) be the cover corresponding to a finite
abelian level \(L\) containing \(K_\chi\) and put
\(H=\Gal(L/K)\). Since \(Y\) is the normalization of \(B\)
in \(L\), the sheaf \(q_*\OO_Y\) is the integral closure
of \(\OO_B\) in \(L\). Thus the action of \(\Pi\) on \(L\)
via \(\tau_L\) induces a homomorphism
\[
    \Pi\longrightarrow
    \operatorname{Aut}_{\OO_B\text{-alg}}(q_*\OO_Y),
    \qquad
    a\longmapsto\bigl(f\longmapsto\tau_L(a)f\bigr).
\]
These automorphisms commute with restriction and,
by \eqref{diag:tau}, are compatible with pullback
between finite abelian levels. We can therefore apply Definition~\ref{occurrence} to
the space of sections of \(q_*\OO_Y\) over each open
subset of \(B\). More precisely, for every open subset
\(U\subseteq B\), put
\[
    (q_*\OO_Y)_\chi(U)
    =\{f\in\OO_Y(q^{-1}(U)):
    \tau(a)f=\chi(a)f\text{ for every }a\in\Pi\}.
\]
Since the action of \(\Pi\) is \(\OO_B\)-linear and
commutes with restriction, these eigenspaces form an
\(\OO_B\)-submodule of \(q_*\OO_Y\), which we call
its \emph{\(\chi\)-eigensheaf}.

We claim that this eigensheaf is independent of the
choice of the finite abelian level \(L\) containing
\(K_\chi\). Indeed, since \(L^{\ker\chi}=K_\chi\),
the invariant subsheaf \((q_*\OO_Y)^{\ker\chi}\) is
the integral closure of \(\OO_B\) in \(K_\chi\).
Thus pullback along \(Y\to Y_\chi\) gives a
\(\Pi\)-equivariant isomorphism
\[
    (q_\chi)_*\OO_{Y_\chi}
    \xrightarrow{\ \sim\ }(q_*\OO_Y)^{\ker\chi}.
\]
Since every local section of character \(\chi\) is fixed
by \(\ker\chi\), this isomorphism restricts to an
isomorphism
\[
    \bigl((q_\chi)_*\OO_{Y_\chi}\bigr)_\chi
    \xrightarrow{\ \sim\ }(q_*\OO_Y)_\chi.
\]
Since \(q:Y\to B\) is a finite abelian cover of smooth curves, each eigensheaf \((q_*\OO_Y)_\chi\) is a line bundle on \(B\) \cite[\S1, (1.1)]{Par91} (see also \cite[\S1.1]{AP12}).

\begin{defn}\label{eigenline}
We call \(\LL_\chi=(q_*\OO_Y)_\chi\) the \emph{eigenline} associated with \(\chi\). A nonzero rational section of \(\LL_\chi|_U\) is precisely
a function \(f\in L^\times\) such that
\(\tau_L(a)f=\chi(a)f\) for every \(a\in\Pi\).
We call such an \(f\) an \emph{eigenfunction of character
\(\chi\)}.
\end{defn}

Applying Lemma~\ref{diagonalization} to the local sections
of \(q_*\OO_Y\), we obtain
\[
    q_*\OO_Y=\bigoplus_{\chi\in\Hom(H,\C^\times)}\LL_\chi.
\]

Put \(V=q^{-1}(U)\) and write \(\varphi:V\to U\) for the restriction of \(q\). Since \(\varphi\) is an \(H\)-torsor, Galois descent \cite[Tag~0D1V]{Stacks}
shows that the morphism adjoint to the inclusion
\(\LL_\chi|_U\hookrightarrow\varphi_*\OO_V\) is an
isomorphism
\[
    \varphi^*(\LL_\chi|_U)\xrightarrow{\ \sim\ }\OO_V,
    \qquad g\otimes s\longmapsto gs.
\]
 Choose an eigenfunction and denote by \(D_\chi\) its divisor as a section on \(U\). Since the adjunction isomorphism
sends \(1\otimes f\) to \(f\), we have
\begin{equation}\label{eq:character-divisor}
    \operatorname{div}_V(f)=\varphi^*D_\chi,\qquad
    \LL_\chi|_U\simeq\OO_U(D_\chi).
\end{equation}
For any two characters \(\chi,\chi'\) of \(H\),
multiplication of functions induces a morphism
\[
    \LL_\chi\otimes\LL_{\chi'}
    \longrightarrow\LL_{\chi+\chi'}.
\]
This is an isomorphism over \(U\), since under the canonical trivializations its faithfully flat pullback to \(V\) is the usual multiplication in \(\OO_V\).

Since any two characters of \(\Pi\) factor through
a common finite quotient and the construction of the
eigenlines is compatible with pullback between levels,
we obtain a homomorphism
\begin{equation}\label{eqn:homoPic}
    \Hom(\Pi,\C^\times)_\tor\longrightarrow\Pic(U),\qquad
    \chi\longmapsto[\LL_\chi|_U].
\end{equation}
The homomorphism \eqref{eqn:homoPic} need not preserve
the order of a character. The order
\[
    m_0=m_0(\chi)=\ord_{\Pic(U)}(\LL_\chi|_U)
\]
is finite and divides \(N\). Thus the \(N\) distinct
multiples of \(\chi\) give exactly \(m_0\) isomorphism
classes of eigenlines on \(U\), each occurring \(N/m_0\)
times.

We can also characterize \(m_0\) in terms of units on
\(V\). By \eqref{eqn:homoPic}, \(m_0\) is the least
positive integer \(m\) for which \(\LL_{m\chi}|_U\)
is trivial, or equivalently admits a nowhere vanishing
global section. By definition, the global sections of \(\LL_{m\chi}|_U\)
are the regular functions \(f\) on \(V\) satisfying
\[
    \tau_L(a)f=\chi(a)^m f\qquad(a\in\Pi).
\]
We call a unit \(f\in\OO(V)^\times\) satisfying this
relation a \emph{unit of character \(m\chi\)}.
Under the canonical trivialization of
\(\varphi^*(\LL_{m\chi}|_U)\), the pullback of the
section corresponding to \(f\) is \(f\) itself.
Since \(\varphi\) is surjective, this section vanishes
nowhere on \(U\) if and only if \(f\) is a unit on \(V\).
Thus
\[
    m_0=\min\{m\geq1:\text{there exists a unit on \(V\)
    of character \(m\chi\)}\}.
\]

For active characters we shall obtain two bounds
for \(m_0\) in terms of \(N\).  In both estimates the exponents and implied constants
depend only on \(A/K\) and \(U\).

\begin{prop}[Upper bound]\label{polylog}
There exists \(\alpha>0\) such that every active character \(\chi\) of order \(N\geq3\) satisfies
\[
    m_0\ll(\log N)^\alpha.
\]
\end{prop}
If \(S=\varnothing\), the curve \(V\) is projective,
so its only units are constants and hence have trivial
character. Thus \(m_0=N\), and the preceding proposition already  gives  $N\ll(\log N)^\alpha$, which is impossible for \(N\) sufficiently large. In this case the upper bound alone therefore suffices to bound the orders of the active characters. In general we need also the following lower bound for $m_0$.

\begin{prop}[Lower bound]\label{eigenline-lower}
There exists \(\beta>0\) such that every active character \(\chi\) of order \(N\geq3\) satisfies
\[
    m_0\gg N^\beta.
\]
\end{prop}

Fix \(u_0\in\OO(U)^\times\) and consider the Kummer tower \(K(u_0^{1/n})\), \(n\geq1\). At each level \(L=K(w)\), where \(w^n=u_0\), the function \(w\) is a unit on \(V\) and its character \(\sigma\mapsto\sigma(w)/w\) is faithful. Hence the powers of \(w\) give units of every character \(\chi\) of \(\Gal(L/K)\), so \(m_0(\chi)=1\). If \(\chi\) is active of order \(N\geq3\), the lower bound alone gives \(N^\beta\ll1\), independently of \(n\).

Together the two estimates give \(N^\beta\ll(\log N)^\alpha\), which bounds \(N\) independently of the level. We defer the proofs of Propositions~\ref{polylog} and~\ref{eigenline-lower}, which form the main technical part of the paper, and turn to the deduction of Theorem~\ref{thm:A}.

\subsection{Theorem~\ref*{thm:A} over a complex curve}\label{proof:theorem-A}

By Proposition~\ref{activeorders}\textup{(iii)}, the two bounds on \(m_0\) give \(V_A(\Oab)=V_A(F_h)\) for some \(h\geq1\). Thus every class modulo trace has a positive multiple represented by a point of \(A(F_h)\). The multiple may depend on the class. We shall show that the divisions of morphisms \(B\to T^{\ab}\) give a subgroup of \(A(\Oab)/T^{\ab}(\C)\) with finitely generated quotient. We first isolate the argument which applies in arbitrary dimension.

Let \(K/\C\) be a finitely generated extension, \(A/K\) an abelian variety and \(E/K\) an abelian extension, possibly infinite. Put \(\Gamma=\Gal(E/K)\), let \(T=\Tr_{E/\C}(A_E)\) and denote by \(\iota:T_E\to A_E\) the trace morphism. Write
\[
    M_A=A(E)/\iota T(\C),\qquad \calM=T(E)/T(\C).
\]
We give \(\calM\) the natural action of \(\Gamma\) on the points of the constant abelian variety \(T\). The morphism \(\iota\) need not be defined over \(K\).

Every division point of a constant point is constant, so \(\calM\) is torsion-free. We claim that \(\calM^\Gamma\) consists of the classes having a positive multiple represented by a point of \(T(K)\). Indeed, if \(x\in\calM^\Gamma\) is represented by \(P\in T(L)\) at a finite level, then \(\sum_{\sigma\in\Gal(L/K)}\sigma P\in T(K)\) represents \([L:K]x\). Conversely, if a positive multiple of \(x\in\calM\) is fixed by \(\Gamma\), so is \(x\) by torsion-freeness. Thus, inside \(\calM_\Q\),
\begin{equation}\label{invariant-divisions}
    \calM^\Gamma=\calM\cap\bigl(T(K)/T(\C)\bigr)_\Q.
\end{equation}
The following lemma is a variant of a descent argument used by Ellenberg~\cite[Lemma~4.7]{Ell} for non-isotrivial elliptic curves over geometric \(\Z_p\)-towers.
The presence of a nonzero trace requires a further
argument, in which we use the commutativity of \(\Gamma\).
\begin{lem}\label{trace-differences}
If \(M_A\) has finite rank and its torsion subgroup is finite, then \(M_A/\iota\calM^\Gamma\) is finitely generated.
\end{lem}

\begin{proof}
The trace morphism is a closed immersion and the quotient by its image has zero \(E/\C\)-trace~\cite[Theorems~6.4 and~6.12]{Conrad}. By universality, every Galois conjugate of \(\iota\) factors through \(\iota\). Thus its image is Galois invariant and descends to an abelian subvariety \(C\subseteq A\) over \(K\). The same argument applies to any Galois extension, in particular to \(\overline K/K\).

Put \(D=A/C\) and let \(I\) be the image of \(A(E)\) in \(D(E)\). We have an exact sequence
\begin{equation}\label{actual-trace}
    0\longrightarrow\calM\xrightarrow{\ \iota\ } M_A\longrightarrow I\longrightarrow0.
\end{equation}
Choose a finite level \(F\) over which \(\iota\) and points representing a basis of \((M_A)_\Q\) are defined. Then \eqref{actual-trace} is equivariant under \(H=\Gal(E/F)\) and \(H\) fixes \((M_A)_\Q\) pointwise.

Let \(d\geq1\) annihilate \((M_A)_{\tor}\). Since \(hx-x\) is torsion for every \(h\in H\) and \(x\in M_A\), the group \(H\) fixes \(dM_A\). In particular, \(dI\subseteq D(F)\). The latter group is finitely generated by Lang--N\'eron, since \(D\) has zero trace even over \(E\). As \(I[d]\subseteq D[d](E)\) is finite, \(I\) is finitely generated.

It remains to show that \(\calM/\calM^\Gamma\) is finitely generated. Since \(\calM\) is torsion-free, \(H\) fixes \(\calM\) pointwise. Thus \((h-1)P\in T(\C)\) for every \(P\in T(E)\) and \(h\in H\). Since \(\Gamma\) is abelian, for every \(\sigma\in\Gamma\) we have
\[
    (h-1)(\sigma-1)P=(\sigma-1)(h-1)P=0.
\]
Hence \(\sigma P-P\in T(F)\), and its class modulo constants depends only on \(\sigma\bmod H\). We obtain an injection
\[
    \calM/\calM^\Gamma\hookrightarrow
    \prod_{\sigma\in\Gamma/H}\bigl(T(F)/T(\C)\bigr),\qquad
    x\bmod\calM^\Gamma\longmapsto(\sigma x-x)_\sigma.
\]
The target is finitely generated by Lang--N\'eron. The assertion follows from \eqref{actual-trace}.
\end{proof}

We return to the curve \(B\) and take \(E=\Oab\), so that \(T=T^{\ab}\).

\begin{thm}\label{curve-case}
Let \(B\) be a smooth projective connected complex curve, \(K=\C(B)\) and \(A/K\) an abelian variety with good reduction over \(U=B\setminus S\), where \(S\subset B(\C)\) is finite. Then
\[
    A(\Oab)/T^{\ab}(\C)\simeq\Q^r\oplus G_0,\qquad
    r=\rk\Hom_\C(J_B,T^{\ab}),
\]
where \(G_0\) is finitely generated, and assertions \textup{(i)}--\textup{(iii)} of Theorem~\ref{thm:A} hold.
\end{thm}

\begin{proof}
We first prove the rank assertion \textup{(i)}. We then show that the torsion subgroup of \(M_A\) is finite. These are precisely the two hypotheses of Lemma~\ref{trace-differences}, which will allow us to obtain the asserted decomposition. Finally, we deduce \textup{(ii)} and \textup{(iii)}.

\smallskip\noindent\textup{(i)}
By Propositions~\ref{polylog} and~\ref{eigenline-lower}, the orders of the active characters are bounded. Let \(h\geq1\) be a common multiple of these orders. By Proposition~\ref{activeorders}\textup{(i)} and \textup{(iii)} we have
\[
    \rk M_A=\sup_L\dim_\Q V_A(L)=\dim_\Q V_A(F_h)<\infty,
\]
where \(L\) runs over the finite abelian levels and the finiteness follows from Lang--N\'eron.

\smallskip\noindent\emph{Proof of the decomposition.}
We shall show that \(\iota\calM^\Gamma\) is the desired summand \(\Q^r\) and that the quotient \(M_A/\iota\calM^\Gamma\) is finitely generated. We begin with the latter assertion. In view of \textup{(i)} and Lemma~\ref{trace-differences}, it suffices to prove that \((M_A)_{\tor}\) is finite.

Since \(T(\C)\) is divisible, the natural projection \(A(\Oab)\to M_A\) induces a surjection
\[
    A(\Oab)_{\tor}\twoheadrightarrow(M_A)_{\tor}.
\]
By \eqref{torsion-invariants}, we may identify \(A(\Oab)_{\tor}\) with the torsion subgroup of
\[
    Z=\bigl((\Lambda\otimes_\Z\mathbb R)/\Lambda\bigr)^{G'}.
\]
As a closed subgroup of a compact real torus, \(Z\) has finitely many connected components. Since \(Z_{\tor}/(Z^\circ)_{\tor}\) embeds in \(Z/Z^\circ\), it suffices to show that the torsion points of the identity component \(Z^\circ\) map to zero in \(M_A\).

We claim that all these points are defined over a single finite abelian level. Indeed, \(Z^\circ\) is a torus with Lie algebra
\[
    \Lie(Z^\circ)=(\Lambda\otimes_\Z\mathbb R)^{G'}.
\]
By Lemma~\ref{monodromy}, the group \(\mathbf H\) is semisimple. Since the commutator map is algebraic, the Zariski closure of \(\rho(G')\) contains \([\mathbf H,\mathbf H]=\mathbf H\). Thus \(\rho^{-1}(\mathbf H)\) acts trivially on the Lie algebra of \(Z^\circ\), hence on \(Z^\circ\) itself. Since this subgroup has finite index in \(G\), the action on \(Z^\circ\) factors through a finite quotient of \(G/G'\). The claim follows from the equivariance of \eqref{torsion-invariants}. Let \(L\) be such a level. By Lang--N\'eron, the group
\[
    A(L)/\Tr_{L/\C}(A_L)(\C)
\]
is finitely generated. The divisible group \((Z^\circ)_{\tor}\) therefore maps to zero in this quotient, hence also in \(M_A\). This proves that \((M_A)_{\tor}\) is finite. By Lemma~\ref{trace-differences}, the group
\[
    G_0:=M_A/\iota\calM^\Gamma
\]
is therefore finitely generated.

It remains to show that \(\calM^\Gamma\simeq\Q^r\). By \eqref{invariant-divisions}, it suffices to show that every point of \(T(K)\) admits an \(n\)-division in \(T(\Oab)\) for every \(n\geq1\). Indeed, every such point extends to a morphism \(f:B\to T\). Each connected component of the pullback of \([n]:T\to T\) along \(f\) is a torsor under its stabilizer in \(T[n]\). It is therefore a finite abelian \'etale cover of \(B\) on which \(f\) admits an \(n\)-division. Thus, by \eqref{invariant-divisions} and the universal property of the Jacobian, we obtain
\[
    \calM^\Gamma=\bigl(T(K)/T(\C)\bigr)_\Q
    \simeq\Hom_\C(J_B,T)_\Q\simeq\Q^r.
\]
Since \(\iota\calM^\Gamma\) is divisible, its inclusion in \(M_A\) splits, giving the asserted decomposition
\[
    M_A\simeq\Q^r\oplus G_0.
\]

\smallskip\noindent\textup{(ii)}
The decomposition shows that \(M_A\) is finitely generated if and only if \(r=0\), proving \textup{(b)}. If \(T=0\), then \(r=0\) and \(A(\Oab)=M_A\) is finitely generated. Otherwise \(A(\Oab)\) contains the nonzero divisible subgroup \(\iota T(\C)\) and cannot be finitely generated. This proves \textup{(a)}.

\smallskip\noindent\textup{(iii)}
We now determine when all the points of \(A(\Oab)\) are defined over a single finite level. Choose lifts in \(A(\Oab)\) of a finite set of generators of \(G_0\). By cofinality of the levels \(F_m\), these lifts and \(\iota\) are defined over \(F_M\) for some \(M\geq1\).

If \(r=0\), the chosen lifts together with \(\iota T(\C)\) generate \(A(\Oab)\), so \(A(\Oab)=A(F_M)\). Conversely, if this equality holds for some \(M\), functoriality of the trace makes \(M_A\) a quotient of the finitely generated group
\[
    A(F_M)/\Tr_{F_M/\C}(A_{F_M})(\C).
\]
Thus \(r=0\) by \textup{(ii)(b)}.

Finally, let \(M\) be any integer satisfying \(A(\Oab)=A(F_M)\) and let \(L/K\) be a cyclic level of degree \(n\). The image of \(\Gamma^M\) in \(\Gal(L/K)\) has index \(\gcd(n,M)\) and fixed field \(L\cap F_M\). Thus \(L\cap F_M=L_{\gcd(n,M)}\). Since every point of \(A(L)\) is defined over \(F_M\), we conclude that
\[
    A(L)=A(L\cap F_M)=A\bigl(L_{\gcd(n,M)}\bigr).\qedhere
\]
\end{proof}

We record a consequence of the proof which holds for arbitrary \(r\). Let \(F_{\rm et}\) be the maximal abelian extension of \(K\) unramified over all of \(B\). The divisions constructed above show that every class in \(\calM^\Gamma\) has a representative in \(T(F_{\rm et})\). Choosing a level \(F_M\) over which \(\iota\) and lifts of a finite set of generators of \(G_0\) are defined, we therefore obtain
\begin{equation}\label{etale-part}
    A(\Oab)=A(F_M)+\iota\bigl(T(F_{\rm et})\bigr).
\end{equation}
In particular, for every meridian \(\ell\) about a point of \(S\), the automorphism \(\tau(M\bar\ell)\) fixes \(A(\Oab)\) pointwise, since it fixes both \(F_M\) and \(F_{\rm et}\) and \(\iota\) is defined over \(F_M\).

\subsection{Bases of arbitrary dimension}\label{higher-bases}

We now prove Theorem~\ref{thm:A} over \(\C\). To bound the rank and the torsion modulo trace we shall restrict sections to a single curve, chosen independently of the finite abelian level. To determine the maximal divisible subgroup we shall return to the original base.

Let \(U\) be a normal integral complex quasi-projective variety of positive dimension, \(K=\C(U)\) and \(A/K\) an abelian variety. Take \(E=\Oab\) as in the introduction and keep the notation \(\Gamma,T,\iota,M_A\) and \(\calM\) of \S\ref{proof:theorem-A}. By the Riemann existence theorem~\cite[Exp.~XII, Corollaire~5.2]{SGA}, \(\Gamma\) is the profinite completion of \(\Pi=H_1(U(\C),\Z)\). The group \(\Pi\) may now have torsion, but it is still finitely generated. Thus the levels \(F_m\), corresponding to \(\Pi/m\Pi\), are finite and cofinal.

\begin{lem}\label{higher-restriction}
Suppose that \(U\) is smooth and that \(A\) extends to an abelian scheme \(\calA\to U\). There is a smooth connected curve \(C^\circ\subseteq U\) for which restriction of sections induces an injection
\[
M_A\hookrightarrow A_C(E_C)/T_C(\C),
\]
where \(A_C\) is the generic fibre of \(\calA|_{C^\circ}\), \(E_C\) is the maximal abelian extension of \(\C(C^\circ)\) unramified over \(C^\circ\) and \(T_C=\Tr_{E_C/\C}((A_C)_{E_C})\).
\end{lem}

\begin{proof}
We use \'etale fundamental groups and choose compatible geometric base points. If \(\dim U=1\), take \(C^\circ=U\). Otherwise choose a smooth projective compactification of \(U\) and fix a projective embedding. By Bertini's theorem and the Lefschetz theorem for quasi-projective varieties~\cite[Theorem~1.1]{Landesman20}, a general linear section of dimension one meets \(U\) in a smooth connected curve \(C^\circ\) such that
\[
\alpha:\pi_1(C^\circ)\longrightarrow\pi_1(U)
\]
is surjective.

Let \(V\to U\) be the cover corresponding to a finite level \(L=\C(V)\). By surjectivity of \(\alpha\), the cover \(C_V^\circ=C^\circ\times_U V\) of \(C^\circ\) is connected. Every \(P\in A(L)\) extends uniquely to a section over \(V\), since \(V\) is smooth and the geometric fibres of \(\calA\) contain no rational curves~\cite[Proposition~6.2]{GLL15}. Restricting to \(C_V^\circ\) commutes with pullback and thus gives a homomorphism \(A(E)\to A_C(E_C)\).

At every finite level \(L\) we have
\[
\Tr_{L/\C}(A_L)(\C)=\bigcap_{n\geq1}nA(L),
\]
since the left-hand side is divisible and the quotient by it is finitely generated by Lang--N\'eron. The same holds on the curve. In either tower the trace subgroup is the union of the finite-level trace subgroups, by functoriality and descent of the trace morphism to a finite level. Thus restriction preserves the trace subgroups.

Suppose conversely that the restriction of \(P\) belongs to \(T_C(\C)\). We must find a single finite abelian level over which \(P\) is divisible by every \(n\). Choose a connected finite abelian \'etale cover \(W\to C^\circ\) dominating \(C_V^\circ\) such that the restriction belongs to the trace subgroup at the level \(\C(W)\). The subgroup \(\alpha(\pi_1(W))\) is open in \(\pi_1(U)\) and contains its commutator subgroup, since \(\alpha\) is surjective and \(W\to C^\circ\) is abelian. It is contained in \(\pi_1(V)\), hence defines a finite abelian \'etale cover \(V'\to U\) dominating \(V\). By construction the lift \(W\to V'\) induces a surjection on fundamental groups.

For every \(n\geq1\) the scheme of \(n\)-division points of \(P\) over \(V'\) is finite \'etale. After pullback to \(W\) it has a section, since the restriction of \(P\) admits an \(n\)-division over \(\C(W)\) and this division extends over \(W\). Thus a point of its geometric fibre is fixed by \(\pi_1(W)\), hence by \(\pi_1(V')\), and gives a section over \(V'\) (cf.~\cite[proof of Lemma~2.1]{Fakhruddin03}). It follows that \(P\) belongs to the trace subgroup at the level \(\C(V')\).
\end{proof}

\begin{proof}[Proof of Theorem~\ref{thm:A} over \(\C\)]
Choose a dense smooth open subset \(U_0\subseteq U\) over which \(A\) extends to an abelian scheme. Denote by \(E_0\) the maximal abelian extension of \(K\) unramified over \(U_0\) and put \(T_0=\Tr_{E_0/\C}(A_{E_0})\). By Lemma~\ref{higher-restriction} applied over \(U_0\) and Theorem~\ref{curve-case}, \(A(E_0)/T_0(\C)\) has finite rank and a finite torsion subgroup.

Since \(E\subseteq E_0\), we have a natural homomorphism
\[
M_A\longrightarrow A(E_0)/T_0(\C).
\]
Its kernel is finite. Indeed, choose a finite Galois extension of \(E\) in \(E_0\) over which the trace morphism \(\iota_0:(T_0)_{E_0}\to A_{E_0}\) is defined and denote its degree by \(d\). If \(P=\iota_0(t)\in A(E)\) with \(t\in T_0(\C)\), the sum of the \(d\) conjugates of \(\iota_0\) sends \(t\) to \([d]P\). This sum is defined over \(E\) and therefore factors through \(\iota\). Thus the kernel is killed by \(d\). Since \(T(\C)\) is divisible, \(M_A[d]\) is the image of \(A(E)[d]\), hence is finite.

It follows that \(M_A\) has finite rank and a finite torsion subgroup. Applying the same argument to \(L\subseteq E\) for every finite level \(L\), we see that \((M_A)_\Q\) is the directed union of the spaces \(V_A(L)\). This proves \textup{(i)}.

Put \(\mathcal P=\operatorname{Mor}_\C(U,T)/T(\C)\). As in the proof of Theorem~\ref{curve-case}, pulling back multiplication by \(n\) along a morphism \(U\to T\) gives an \(n\)-division over a finite abelian \'etale cover of \(U\). Hence by \eqref{invariant-divisions},
\[
\mathcal P_\Q\subseteq\calM^\Gamma\subseteq\bigl(T(K)/T(\C)\bigr)_\Q.
\]
If \(U\) is smooth, Weil's extension theorem~\cite[Chapter~I, Theorem~3.2]{MilneAV} ensures that every rational map \(U\dashrightarrow T\) extends to a morphism on \(U\). Thus \(\mathcal P=T(K)/T(\C)\), and the above inclusions
give \(\calM^\Gamma=\mathcal P_\Q\). If \(U\) is singular, a rational map \(U\dashrightarrow T\) still extends to a morphism on a resolution of \(U\). However, this morphism need not be constant on the fibres of the resolution.

Let \(\pi:X\to U\) be a projective resolution of singularities. For every irreducible component \(Z\) of a closed fibre of \(\pi\), with its reduced structure, we define a restriction homomorphism
\[
\rho_Z:\calM^\Gamma\longrightarrow\operatorname{Mor}_\C(Z,T)/T(\C).
\]
Represent \(x\in\calM^\Gamma\) by a point of \(T(\C(V))\) for a connected finite abelian \'etale cover \(V\to U\). Since \(X\times_U V\) is smooth, this point extends to a morphism \(X\times_U V\to T\). Since \(Z\) lies over a closed point \(u\in U\), its inverse image is a disjoint union of copies of \(Z\) indexed by the points of \(V\) above \(u\). We restrict the morphism to any one of them and take its class modulo constants. This class is independent of the copy, since the deck group permutes the copies transitively and fixes \(x\). Passing to a common cover shows that \(\rho_Z\) is well defined and additive.

We claim that
\[
\bigcap_Z\ker\rho_Z=\mathcal P_\Q.
\]
Indeed, the target of \(\rho_Z\) embeds in the torsion-free group \(T(\C(Z))/T(\C)\), which is finitely generated by Lang--N\'eron. Thus \(\rho_Z\) vanishes on the divisible group \(\mathcal P_\Q\).

Conversely, suppose that \(\rho_Z(x)=0\) for every \(Z\). By \eqref{invariant-divisions} we have \(nx=[f]\) for some \(n\geq1\) and \(f\in T(K)\). Denote again by \(f:X\to T\) the corresponding morphism. For every \(Z\) we have
\[
[f|_Z]=\rho_Z(nx)=n\rho_Z(x)=0.
\]
Since the fibres of \(\pi\) are connected by normality of \(U\), \(f\) maps each closed fibre to a point. Thus it descends to \(U\). Indeed, the reduced image of \((\pi,f)\) in \(U\times T\) is proper, quasi-finite and birational over \(U\), hence isomorphic to \(U\). It follows that \(x\in\mathcal P_\Q\).

Among the intersections of finitely many of the kernels choose one of minimal rank. It is contained in every \(\ker\rho_Z\), since otherwise its image under \(\rho_Z\) would have positive rank by torsion-freeness, and intersecting with \(\ker\rho_Z\) would lower the rank. Thus \(\calM^\Gamma/\mathcal P_\Q\) embeds in a finite product of finitely generated groups. Hence \(M_A/\iota\mathcal P_\Q\) is finitely generated. Since a finitely generated abelian group has no nonzero divisible subgroup, \(\iota\mathcal P_\Q\) is the maximal divisible subgroup of \(M_A\).

Splitting off the divisible subgroup \(\iota\mathcal P_\Q\simeq\Q^r\) gives the asserted decomposition and \textup{(ii)} as in the curve case. If \(r=0\), choose \(F_M\) over which \(\iota\) and lifts of generators of \(M_A\) are defined. Then \(A(E)=A(F_M)\). Conversely, this equality implies that \(M_A\) is finitely generated by Lang--N\'eron. The calculation of \(L\cap F_M\) at the end of \S\ref{proof:theorem-A} applies to every cyclic level \(L/K\) and proves the last assertion of \textup{(iii)}.
\end{proof}

\begin{rem}\label{higher-cone}
The following example shows that, when \(U\) is singular
and projective, the equality
\[
    r=\rk\Hom_\C(\operatorname{Alb}(X),T^{\ab})
\]
may fail for a resolution of singularities \(\pi:X\to U\).
Indeed, a morphism \(X\to T^{\ab}\) need not descend to
a morphism \(U\to T^{\ab}\). Let \(U\) be the projective cone over a smooth plane cubic
\(E_1\). Being a hypersurface smooth away from the vertex,
\(U\) is normal. Choose an origin on \(E_1\) and take
\(A=(E_1)_K\), so that \(T^{\ab}=E_1\).
Every morphism \(U\to E_1\) is constant. Indeed, its
restriction to each ruling line is constant, since there
are no nonconstant morphisms from \(\PP^1\) to \(E_1\),
and all the ruling lines pass through the vertex. Hence
\[
    r=\rk\bigl(\operatorname{Mor}_\C(U,E_1)/E_1(\C)\bigr)=0.
\]
On the other hand, projection from the vertex defines a
nonconstant rational map \(U\dashrightarrow E_1\).
Blowing up the vertex gives a resolution
\(\pi:X\to U\) on which this rational map extends to a
morphism \(f:X\to E_1\). The surface \(X\) is a
\(\PP^1\)-bundle over \(E_1\), with projection \(f\), so
that \(\operatorname{Alb}(X)\simeq E_1\). In particular,
\[
    \rk\Hom_\C(\operatorname{Alb}(X),E_1)
    =\rk\End_\C(E_1)>0.
\]
The obstruction to descent is precisely that \(f\) maps
the exceptional curve isomorphically onto \(E_1\), whereas
every morphism factoring through \(\pi\) must be constant
on this curve.
\end{rem}

\subsection{Extension of the field of constants}\label{constants}

We complete the proof of Theorem~\ref{thm:A} by showing that extension of the algebraically closed field of constants preserves the group modulo trace, even before tensoring with \(\Q\). We shall also see that it preserves the equality \(A(\Oab)=A(F_M)\) for each \(M\).

Let \(k\subseteq k'\) be an extension of algebraically closed fields of characteristic zero. For every field \(F\) containing \(k\) put \(F'=\operatorname{Frac}(F\otimes_k k')\). The tensor product is a domain since \(k\) is algebraically closed. We allow \(F\) to be an infinite algebraic extension of a function field, since we shall take \(F=\Oab\).

\begin{lem}\label{constant-points}
Let \(D/F\) be an abelian variety with \(F/k\)-trace \(T\) and trace morphism \(\iota:T_F\to D\). Then the \(F'/k'\)-trace of \(D_{F'}\) is \(T_{k'}\) and
\begin{equation}\label{points-constants}
D(F')=D(F)+\iota T(k'),\qquad D(F)\cap\iota T(k')=\iota T(k).
\end{equation}
In particular, pullback induces an isomorphism
\[
D(F)/\iota T(k)\xrightarrow{\ \sim\ }D(F')/\iota T(k').
\]
\end{lem}

\begin{proof}
The assertion on the trace is Theorem~6.8 of~\cite{Conrad}. The second equality in \eqref{points-constants} follows from \(F\cap k'=k\) in \(F'\), since \(\iota\) is a closed immersion.

For the first equality it suffices to treat the case in which \(k'/k\) has transcendence degree one. Indeed, a point of \(D(F')\) involves only finitely many elements of \(k'\), so we may assume that \(k'/k\) has finite transcendence degree. If \(t_1,\ldots,t_s\) is a transcendence basis, we apply the assertion successively to the relative algebraic closures of \(k(t_1,\ldots,t_i)\) in \(k'\), using compatibility of the trace with extension of constants.

Suppose then that \(k'/k\) has transcendence degree one and let \(P\in D(F')\). The finitely many constants needed to define \(P\), together with one transcendental element of \(k'\), generate the function field \(k(C)\) of a smooth projective connected curve \(C/k\). Thus \(P\) is defined over \(F(C)\) and by properness gives a morphism \(f:C_F\to D\). Let \(x\in C(k')\) be the point given by the inclusion \(k(C)\subseteq k'\), so that \(P=f(x)\) over \(F'\).

Fix \(c\in C(k)\). If \(C\simeq\PP^1\), then \(f\) is constant, since \(D\) contains no rational curves. Otherwise \(f-f(c)\) induces a homomorphism \((J_C)_F\to D\) by the universal property of the Jacobian~\cite[Proposition~6.1]{MilneJac}. It factors through \(\iota\) by the universal property of the trace. Thus for some homomorphism \(u:J_C\to T\) over \(k\) we have
\[
P-f(c)=f(x)-f(c)=\iota\bigl(u([x-c])\bigr)\in\iota T(k').\qedhere
\]
\end{proof}

\begin{proof}[Conclusion of the proof of Theorem~\ref{thm:A}]
Let \(U,K,A\) be as in Theorem~\ref{thm:A} and put \(E=\Oab\), \(T=T^{\ab}\). Since \(k\) is algebraically closed, \(U_{k'}\) is again normal and integral. By the K\"unneth formula for \'etale fundamental groups~\cite[Exp.~XIII, Proposition~4.6]{SGA}, applied to \(U\) and \(\operatorname{Spec}k'\), the natural map
\[
\pi_1(U_{k'})\longrightarrow\pi_1(U)
\]
is an isomorphism. Here we use resolution of singularities in characteristic zero. Thus \(L\mapsto L'\) identifies the finite abelian levels over \(K\) and \(K'\), compatibly with their Galois groups. In particular, \(E'\) is the maximal abelian extension of \(K'\) unramified over \(U_{k'}\), and \(F_M'\) is the fixed field of the subgroup of \(M\)-th powers in \(\Gal(E'/K')\) for every \(M\).

Since \(U\) and \(A\) are of finite presentation,
there exist a countable algebraically closed subfield
\(k_0\subseteq k\), a variety \(U_0/k_0\) and an
abelian variety \(A_0/k_0(U_0)\) such that
\[
    U\simeq U_0\times_{k_0}k,\qquad
    A\simeq A_0\times_{k_0(U_0)}K.
\]
Indeed, we may take \(k_0\) to be the algebraic
closure in \(k\) of the field generated over \(\Q\)
by the finitely many coefficients needed to define
\(U\) and \(A\). Since \(k_0\) is countable, we may
fix an embedding \(k_0\hookrightarrow\C\). The model of \(U\) over \(k_0\) is normal and integral, since these properties descend under extension of the ground field. Comparing with the complex case of \S\ref{higher-bases} via \(k_0\), we see that the levels \(F_M\) are finite and cofinal.

We apply Lemma~\ref{constant-points} to \(A\) at each finite abelian level and over \(E\) itself. This identifies the groups modulo trace compatibly with pullback.

Applied to the constant abelian variety \(T_K\), Lemma~\ref{constant-points} identifies rational maps to \(T\) modulo constants. Since \(U\) may be singular, we must also check that it identifies the classes of morphisms defined on all of \(U\). We claim that
\[
\operatorname{Mor}_k(U,T)/T(k)\xrightarrow{\ \sim\ }\operatorname{Mor}_{k'}(U_{k'},T_{k'})/T(k').
\]
Indeed, the lemma applied to the constant abelian variety \(T_K\) gives injectivity. Given a morphism \(f':U_{k'}\to T_{k'}\), it also gives \(t'\in T(k')\) such that \(f'-t'\) is generically the base change of a rational map \(f:U\dashrightarrow T\). The closure of the graph of \(f\) in \(U\times_k T\) becomes the graph of \(f'-t'\) after extension of constants. Its projection to \(U\) is therefore an isomorphism by faithfully flat descent~\cite[Tags~081I and~02L4]{Stacks}. Thus \(f\) is defined on all of \(U\).

Let \(Q\in T(E)\) and \(Q'\in T(E')\) be \(n\)-divisions of \(f\) and \(f'\), respectively. Since
\[
[n](Q'-Q)=t'\in T(k')
\]
and \([n]\) is finite, we have \(Q'-Q\in T(k')\). Thus the comparison identifies the subgroups given by all these divisions modulo constants.

Comparing again with the complex case proves the decomposition and assertions \textup{(i)} and \textup{(ii)(b)}. For \textup{(ii)(a)}, if \(T=0\) then \(r=0\) and \(A(E)\) is finitely generated. Otherwise \(A(E)\) contains the nonzero divisible group \(\iota T(k)\), where \(\iota:T_E\to A_E\) is the trace morphism.

Finally, suppose that \(A(E)=A(F_M)\). Every \(\Gal(E/F_M)\)-conjugate of \(\iota\) agrees with \(\iota\) on \(T(k)\), hence everywhere by Zariski density. Thus \(\iota\) is defined over \(F_M\) and by \eqref{points-constants} we have
\[
A(E')=A(E)+\iota T(k')\subseteq A(F_M')\subseteq A(E').
\]
Conversely, if \(A(E')=A(F_M')\), the isomorphism \(\Gal(E'/F_M')\simeq\Gal(E/F_M)\) shows that \(A(E)=A(F_M)\). Comparing with the complex case gives the equivalence in \textup{(iii)}. For every such \(M\) the formula for cyclic levels follows from \(L\cap F_M=L_{\gcd([L:K],M)}\) as in \S\ref{proof:theorem-A}.
\end{proof}

For a constant abelian variety Theorem~\ref{thm:A}\textup{(i)} has a geometric interpretation. At a finite level \(L\) we consider all rational maps from a model of \(L\) to the abelian variety. We may therefore use any smooth projective model of \(L\), even when the original base \(U\) is singular.

\begin{cor}\label{bounded-multiplicity}
Let \(k,U,K\) and \(\Oab\) be as in Theorem~\ref{thm:A}. For every finite abelian level \(L\) let \(Y_L\) be a smooth projective model of \(L/k\). For every fixed abelian variety \(A_0/k\) the ranks
\[
\rk\Hom_k(\operatorname{Alb}(Y_L),A_0)
\]
are uniformly bounded in \(L\). In particular, if \(A_0\) is simple, its multiplicity as an isogeny factor of \(\operatorname{Alb}(Y_L)\) is uniformly bounded. For curves the same assertions hold with \(J_{Y_L}\) in place of \(\operatorname{Alb}(Y_L)\).
\end{cor}

\begin{proof}
Every \(L\)-point of \(A_0\) extends to a morphism \(Y_L\to A_0\). By the universal property of the Albanese variety we have
\[
A_0(L)/A_0(k)\simeq\Hom_k(\operatorname{Alb}(Y_L),A_0).
\]
Since the \(L/k\)-trace of \((A_0)_L\) is \(A_0\) itself~\cite[Theorem~6.4(1)]{Conrad}, the first assertion follows from Theorem~\ref{thm:A}\textup{(i)}.

If \(A_0\) is simple, Poincar\'e complete reducibility gives an isogeny decomposition \(\operatorname{Alb}(Y_L)\sim A_0^{m_L}\times D_L\) with \(\Hom_k(D_L,A_0)=0\). Thus
\[
\rk\Hom_k(\operatorname{Alb}(Y_L),A_0)=m_L\,\rk\End_k(A_0),
\]
and the assertion follows since \(\rk\End_k(A_0)\geq1\).
\end{proof}

%% file: 03-monodromy.tex
\section{From normalized integral monodromy to the Manin map}\label{loops}

To prove Propositions~\ref{polylog} and~\ref{eigenline-lower} we may replace an active character \(\chi\) by any primitive multiple, since this changes neither its order \(N\) nor the order \(m_0\) of \(\LL_\chi|_U\). After a fixed geometric reduction we shall see that a single period evaluation detects a fixed proportion of these multiples. For the factor of zero geometric trace we shall then recover the periods from the Manin map.

\subsection{Normalized relative monodromy}\label{abelian}

We retain the notation of \S\ref{unramified} and put \(\Delta=\ker\rho\). Let \(L=\C(V)\) be a finite level of \(\Omega/K\), with corresponding pointed cover \(\varphi:(V,v)\to(U,u)\). Put \(\Delta_V=G_V\cap\Delta\).

We recall the notion of relative monodromy of a section, studied by Corvaja and Zannier~\cite{CZ} in the case of elliptic schemes. We follow the notation of Dolce and Tropeano~\cite{DTmon} adopting a coordinate-free formulation. A local abelian logarithm of \(P\in A(L)\) is a local holomorphic lift of the corresponding  section $P\colon V\to\mathcal A_V$ through the fibrewise exponential map \(\exp:\Lie(\mathcal A_V)\to\mathcal A_V(\mathbb C)\). The germs at \(v\) of abelian logarithms of \(P\) form a torsor under \(\Lambda\). Fix one such germ \(\ell_P\). For every \(\gamma\in G_V\), the analytic continuation \(\gamma\cdot\ell_P\) is again a logarithm of \(P\) at \(v\), since \(P\) is single-valued. Hence
\[
\gamma\cdot\ell_P=\ell_P+c_P(\gamma)\qquad\bigl(c_P(\gamma)\in\Lambda\bigr).
\]
Since the continuation of periods is described by \(\rho\), we have
\begin{equation}\label{cocycle}
c_P(\gamma\eta)=c_P(\gamma)+\rho(\gamma)c_P(\eta)\qquad(\gamma,\eta\in G_V).
\end{equation}
The simultaneous monodromy of the periods and the logarithm is given by the affine representation
\[
\theta_P:G_V\longrightarrow\Lambda\rtimes\GL(\Lambda),\qquad\gamma\longmapsto(c_P(\gamma),\rho(\gamma)).
\]
Denote its image by \(M_P\) and its Zariski closure over \(\Q\) by \(\mathbf M_P\).

Following Andr\'e~\cite{And}, we distinguish two notions of relative monodromy. The projection onto the second factor induces a surjective homomorphism \(M_P\to\rho(G_V)\), whose kernel consists of the translations arising from loops which leave the periods unchanged. Identifying translations with their vectors, we obtain the \emph{relative integral monodromy group}
\[
M_P^{\rel}=\ker(M_P\to\rho(G_V))=c_P(\Delta_V)\subseteq\Lambda.
\]
Taking the Zariski closures before passing to the kernel gives the \emph{relative algebraic monodromy group}
\[
\mathbf U_P=\ker\bigl(\mathbf M_P\longrightarrow\overline{\rho(G_V)}^{\,\rm Zar}\bigr)\subseteq\Lambda_\Q.
\]
Notice that $\overline{M_P^{\rel}}^{\,\rm Zar}\subseteq\mathbf U_P$, and that equality does not follow formally, since taking kernels need not commute with taking Zariski closures. Both relative monodromy groups are independent of the choice of \(\ell_P\). Indeed, changing the logarithm conjugates the affine representation by a translation, and such a conjugation acts trivially on the group of translations.

For a tuple \(\mathbf P=(P_1,\ldots,P_r)\in A(L)^r\) we put \(c_{\mathbf P}=(c_{P_1},\ldots,c_{P_r})\) and let \(\rho\) act diagonally on \(\Lambda^r\). This defines \(M_{\mathbf P}^{\rel}\subseteq\Lambda^r\) and \(\mathbf U_{\mathbf P}\subseteq\Lambda_\Q^r\) as above. We write \(M^{\rel}_{\mathbf P,V}\) when we wish to specify the cover. The group \(\mathbf U_{\mathbf P}\) is unchanged upon passing to a finite cover, since the Zariski closure of the affine monodromy then has the same identity component and its subgroup of translations is a vector group.

Each \(\alpha\in\Delta_V\) lifts to a closed loop at \(v\) and fixes all periods. Thus \(c_P(\alpha)\) is independent of the choice of logarithm, and we obtain a homomorphism
\[
\ev_\alpha:A(L)\longrightarrow\Lambda,\qquad P\longmapsto c_P(\alpha).
\]
Continuation commutes with pullback. In particular, for every pointed cover \(\psi:(W,w)\to(V,v)\) between finite levels we have
\begin{equation}\label{pull}
\ev_{\psi_*\alpha}(P)=\ev_\alpha(\psi^*P)\qquad(P\in A(L),\ \alpha\in\Delta_W).
\end{equation}

Recall from \S\ref{unramified} that \(G\) acts on the fibre above \(u\) at every finite level of \(\Omega/K\). Although the lift of a loop in \(\Delta\) need not be closed, we can nevertheless evaluate it by passing to a suitable power. Together with \eqref{pull}, this allows us to extend the evaluation to \(A(\Omega)_\Q\). In what follows, we use the same notation for a point of \(A(\Omega)\) and its image in \(A(\Omega)_\Q\), and regard \(\Lambda\) as a subgroup of \(\Lambda_\Q\).

\begin{lem}\label{eval}
For every \(\gamma\in\Delta\) there exists a unique \(\Q\)-linear map \(\Xi_\gamma:A(\Omega)_\Q\to\Lambda_\Q\) satisfying
\begin{equation}\label{Xi}
    \Xi_\gamma(P)=\frac{1}{m}\ev_{\gamma^m}(P)\qquad(P\in A(L))
\end{equation}
for every finite level \(L=\C(V)\) in \(\Omega\) and every \(m\geq1\) such that \(\gamma^m\in G_V\).
\end{lem}

\begin{proof}
Let \(P\in A(\Omega)\). Choose a finite subextension \(L/K\) of \(\Omega/K\) over which \(P\) is defined, and let \(\varphi:V\to U\) be the corresponding pointed cover. Since \(G_V\) has finite index in \(G\), there exists an integer \(m\geq1\) such that \(\gamma^m\in G_V\). As \(\gamma\in\Delta\), we have \(\gamma^m\in\Delta_V\). We may therefore define \(\Xi_\gamma(P)\) by \eqref{Xi}. Since the restriction of \(c_P\) to \(\Delta_V\) is a homomorphism (see \eqref{cocycle}), for every \(k\geq1\) we have
\[
\ev_{\gamma^{km}}(P)=k\ev_{\gamma^m}(P).
\]
Passing to a common multiple of two admissible exponents proves that \eqref{Xi} is independent of \(m\).

Suppose now that \(P\) is defined over two finite levels \(L_1=\C(V_1)\) and \(L_2=\C(V_2)\). Let \(W\) be the pointed cover corresponding to the compositum \(L_1L_2\) and choose \(n\geq1\) such that \(\gamma^n\in G_W\). The closed lift of \(\gamma^n\) on \(W\) projects to its closed lift on each \(V_i\). By \eqref{pull}, both evaluations agree with the evaluation of \(P\) on \(W\). Using \(n\) in \eqref{Xi} on both covers proves independence of the cover of definition.

Finally, any two points of \(A(\Omega)\) are defined on a common finite cover. Evaluating there with the same exponent and using the additivity of \(\ev_{\gamma^m}\) shows that \(\Xi_\gamma\) is additive in \(P\). It therefore extends to a \(\Q\)-linear map on \(A(\Omega)_\Q\), uniquely determined by \eqref{Xi}.
\end{proof}

For \(\gamma\in G_V\), \(\alpha\in\Delta_V\) and \(P\in A(L)\), the cocycle relation \eqref{cocycle} gives
\begin{equation}\label{comm}
\Xi_{\gamma\alpha\gamma^{-1}}(P)=\rho(\gamma)\Xi_\alpha(P),\qquad \Xi_{[\gamma,\alpha]}(P)=(\rho(\gamma)-1)\Xi_\alpha(P).
\end{equation}

We now restrict our attention to \(\Oab\). By \S\ref{unramified}, every \(\beta\in G'\) lifts to a closed loop on every sheet, simultaneously at all finite abelian levels. Thus the elements of \(G'\cap\Delta\) lift to closed loops and fix all periods throughout the abelian tower. Hence, for every \(\beta\in G'\cap\Delta\), we may take \(m=1\) in \eqref{Xi}, obtaining an integral evaluation homomorphism
\[
\Xi_\beta:A(\Oab)\longrightarrow\Lambda.
\]
For later use we record how this evaluation behaves under conjugation. For \(\gamma\in G\) and \(\beta\in G'\cap\Delta\) we have
\begin{equation}\label{eq:conjugate-period}
    \Xi_{\gamma\beta\gamma^{-1}}(P)=\rho(\gamma)\Xi_\beta\bigl(\tau(-\bar\gamma)P\bigr)\qquad(P\in A(\Oab)).
\end{equation}
Indeed, continue a logarithm of \(P\) first along \(\gamma^{-1}\). By \eqref{deck} its variation along \(\beta\) is the evaluation of \(\tau(-\bar\gamma)P\) at \(v\), since \(\beta\) fixes the periods. Continuation back along \(\gamma\) acts on this variation by \(\rho(\gamma)\).

Since \(\Delta\) may be trivial, we would like to go one step further and evaluate every loop in \(G'\). The remaining difficulty is that such loops need not fix the periods, so that the variation of a logarithm may depend on its choice. Indeed, replacing \(\ell_P\) by \(\ell_P+\lambda\), with \(\lambda\in\Lambda\), changes its variation along \(\beta\in G'\) by \((\rho(\beta)-1)\lambda\).

For the rest of this subsection assume that \(A\) has \emph{zero geometric trace}. To remove this ambiguity, we shall normalize the logarithm by requiring it to be invariant under a suitably chosen loop \(\delta\in G'\). To ensure that the required correction is an integral period, we shall replace \(P\) by \([\mu]P\), where \(\mu\geq1\) depends only on \(\delta\).
\begin{lem}\label{reference}\leavevmode
\begin{enumerate}[label=\textup{(\roman*)}]
\item There exists \(\delta\in G'\) such that \(1-\rho(\delta)\) is invertible over \(\Q\).
\item For every such \(\delta\), put \(\mu=\mu(\delta)=|\det(1-\rho(\delta))|\). For every finite abelian level \(L=\C(V)\) and every \(P\in A(L)\), there exists a unique germ \(\ell_P^\delta\) at \(v\) of an abelian logarithm of \([\mu]P\) invariant under analytic continuation along the lift of \(\delta\) starting at \(v\).
\end{enumerate}
\end{lem}

\begin{proof}
(i) By Lemma~\ref{monodromy}, the group \(\mathbf H\) is semisimple and \(\Lambda_\Q^{\mathbf H}=0\). Let \(T\) be a maximal torus of \(\mathbf H_\C\). Recall that the action of \(T\) induces a decomposition
\[
\Lambda_\C=\bigoplus_{\chi}\Lambda_\chi,\qquad
\Lambda_\chi=\{v\in\Lambda_\C:tv=\chi(t)v
\text{ for every }t\in T\},
\]
where the algebraic characters \(\chi:T\to\C^\times\) for which \(\Lambda_\chi\ne0\) are called the weights of \(T\) on \(\Lambda_\C\). We use additive notation for the character group of \(T\), so that the zero weight corresponds to the trivial character. In particular, \(\Lambda_0=\Lambda_\C^T\). By differentiation, we identify these weights with the corresponding weights of the Cartan subalgebra \(\mathfrak t=\operatorname{Lie}(T)\).

We claim that zero is not a weight of \(T\) on \(\Lambda_\C\). Indeed, by Zarhin's theorem in degree one \cite[Theorem~7.1, \S\S0.2.1, 2.1.7 and 2.2.3]{Zar85}, every nontrivial irreducible constituent of \(H^1(\mathcal A_u(\C),\C)\) under a simple factor of \(\mathfrak h=\operatorname{Lie}(\mathbf H_\C)\) is \emph{minuscule}, meaning that its weights form a single orbit under the corresponding Weyl group. The same holds for the dual representation \(\Lambda_\C\), since duality negates the weights. As zero is fixed by the Weyl group, it cannot occur among the weights of a nontrivial minuscule representation.

Consequently, for every simple factor \(\mathfrak s\) of \(\mathfrak h\), a vector fixed by \(T\) has weight zero with respect to the Cartan subalgebra \(\mathfrak t\cap\mathfrak s\) and hence belongs to the trivial isotypic component of \(\Lambda_\C\) as an \(\mathfrak s\)-module. Since \(\mathfrak h\) is the direct sum of its simple factors and \(\mathbf H_\C\) is connected, we obtain $\Lambda_\C^T=\Lambda_\C^{\mathbf H_\C}=0$, proving the claim.

The kernels of the weights of \(T\) on \(\Lambda_\C\) therefore form a finite collection of proper closed subgroups of \(T\). Since \(T\) is irreducible, we may choose \(t\in T\) outside their union. Then
\[
\det(1-t)
=\prod_{\chi}(1-\chi(t))^{\dim\Lambda_\chi}\ne0.
\]
Thus the Zariski open subset
\[
\mathcal U=\{h\in\mathbf H_\C:\det(1-h)\ne0\}
\]
is nonempty. Finally, put \(\Gamma=\rho(G)\cap\mathbf H(\C)\). Since \(\Gamma\) is Zariski dense in \(\mathbf H_\C\) and the commutator map is a morphism of algebraic varieties, the Zariski closure of \([\Gamma,\Gamma]\) contains every commutator in \(\mathbf H_\C\). By semisimplicity,
\[
\overline{[\Gamma,\Gamma]}^{\mathrm{Zar}}
=[\mathbf H_\C,\mathbf H_\C]=\mathbf H_\C.
\]
Hence \([\Gamma,\Gamma]\) meets \(\mathcal U\). Since \([\Gamma,\Gamma]\subseteq\rho(G')\), there exists \(\delta\in G'\) such that \(\det(1-\rho(\delta))\ne0\), as desired. Notice that this also shows that the identity component of the Zariski closure of \(\rho(G')\) is \(\mathbf H\).

(ii) Fix \(\delta\) as in (i) and let \(P\in A(L)\). Since \(V\to U\) is abelian, the lift of \(\delta\) starting at \(v\) is closed. Choose a germ \(\ell_P\) of an abelian logarithm of \(P\) at \(v\). Every germ of an abelian logarithm of \([\mu]P\) at \(v\) is of the form \(\mu\ell_P+\lambda\) for a unique \(\lambda\in\Lambda\). Since
\[
\delta\cdot(\mu\ell_P+\lambda)=\mu\ell_P+\mu c_P(\delta)+\rho(\delta)\lambda,
\]
this germ is invariant under \(\delta\) if and only if
\[
(1-\rho(\delta))\lambda=\mu c_P(\delta).
\]
Since \(\mu(1-\rho(\delta))^{-1}\) has integral entries in any basis of \(\Lambda\), this equation has a unique solution in \(\Lambda\).
\end{proof}

Fix henceforth \(\delta\) as in Lemma~\ref{reference} and put \(\mu=\mu(\delta)\).

\begin{cor}\label{torsion}
The torsion subgroup of \(A(\Oab)\) is finite of order dividing \(\mu\). For every \(Q\in A(\Oab)\) and every \(n\geq1\) prime to \(\mu\) we have \(K([n]Q)=K(Q)\).
\end{cor}

\begin{proof}
Since \(\delta\in G'\), by \eqref{torsion-invariants} we have
\[
    A(\Oab)_{\tor}\simeq(\Lambda_\Q/\Lambda)^{G'}
    \subseteq(1-\rho(\delta))^{-1}\Lambda/\Lambda
    \simeq\Lambda/(1-\rho(\delta))\Lambda.
\]
The last group has order \(\mu\). If \(\sigma\in\Gal(\Oab/K)\) fixes \([n]Q\), the point \(\sigma Q-Q\) is killed by \(n\), hence is zero.
\end{proof}

\begin{defn}\label{normalized}
Let \(L=\C(V)\) be a finite abelian level and let \(P\in A(L)\). We call the unique germ \(\ell_P^\delta\) at \(v\) given by Lemma~\ref{reference}(ii) the \emph{normalized logarithm} of \([\mu]P\). For \(\beta\in G'\) we define the \emph{evaluation homomorphism}
\[
\Xi^\delta_\beta:A(\Oab)\longrightarrow\Lambda,\qquad P\longmapsto\beta\cdot\ell_P^\delta-\ell_P^\delta.
\]
We say that \(\beta\) \emph{detects} \(P\) if \(\Xi^\delta_\beta(P)\ne0\).

For a tuple \(\mathbf P=(P_1,\ldots,P_r)\in A(\Oab)^r\) we take the evaluations componentwise. We call the subgroup
\[
N^\delta_{\mathbf P}=\sum_{\gamma\in G'}\Z\,\Xi^\delta_{\gamma\delta\gamma^{-1}}(\mathbf P)\subseteq\Lambda^r
\]
the \emph{normalized integral monodromy group} of \(\mathbf P\) with respect to \(\delta\).
\end{defn}

Since \(\beta\) lifts to a closed loop at every finite abelian level, continuation along \(\beta\) changes the normalized logarithm by a period. By uniqueness in Lemma~\ref{reference}(ii), the normalized logarithms commute with pullback between pointed abelian levels, so this period is independent of the level over which \(P\) is defined. Moreover, again by uniqueness, we have $\ell_{P+Q}^\delta=\ell_P^\delta+\ell_Q^\delta$. Thus \(\Xi^\delta_\beta\) is well-defined on \(A(\Oab)\) and additive. In particular, \(N^\delta_{\mathbf P}\) is independent of the finite abelian level over which we compute it.

By definition, \(\delta\) itself detects no point. We explain why we have chosen its conjugates in Definition~\ref{normalized}.

\begin{lem}\label{evaluationproperties}
The evaluation homomorphisms satisfy the following properties.
\begin{enumerate}[label=\textup{(\roman*)}]
\item For every \(\beta\in\Delta\cap G'\), we have $\Xi^\delta_\beta=\mu\Xi_\beta$ on $A(\Oab)$.

\item For every \(\alpha,\beta\in G'\), we have the cocycle relation $\Xi^\delta_{\alpha\beta}=\Xi^\delta_\alpha+\rho(\alpha)\Xi^\delta_\beta$.

\item For every \(\gamma\in G'\), we have
\[
\Xi^\delta_{[\gamma,\delta]}=\Xi^\delta_{\gamma\delta\gamma^{-1}}=(1-\rho(\gamma\delta\gamma^{-1}))\Xi^\delta_\gamma.
\]
In particular, the loops \(\gamma\), \(\gamma\delta\gamma^{-1}\) and \([\gamma,\delta]\) detect precisely the same points.
\end{enumerate}
\end{lem}

\begin{proof}
(i) For any choice of a germ \(\ell_P\) of an abelian logarithm of \(P\), the proof of Lemma~\ref{reference}(ii) gives
\begin{equation}\label{normlog}
\ell_P^\delta=\mu\ell_P+\mu(1-\rho(\delta))^{-1}c_P(\delta).
\end{equation}
Since \(\beta\in\Delta\), the last term is fixed by \(\beta\), proving the assertion.

(ii) This is the cocycle relation \eqref{cocycle} applied to the point \([\mu]P\) and the germ \(\ell_P^\delta\).

(iii) By normalization, \(\Xi^\delta_\delta=\Xi^\delta_{\delta^{-1}}=0\). The first equality therefore follows from (ii) and the identity \([\gamma,\delta]=\gamma\delta\gamma^{-1}\delta^{-1}\). Applying (ii) to both sides of \((\gamma\delta\gamma^{-1})\gamma=\gamma\delta\), we obtain
\[
\Xi^\delta_{\gamma\delta\gamma^{-1}}+\rho(\gamma\delta\gamma^{-1})\Xi^\delta_\gamma=\Xi^\delta_\gamma,
\]
which gives the second equality. The last assertion follows since \(1-\rho(\gamma\delta\gamma^{-1})\) is conjugate to \(1-\rho(\delta)\), hence invertible over \(\Q\).
\end{proof}

For \(\mathbf P\in A(\Oab)^r\) we compute \(\mathbf U_{\mathbf P}\) on any finite abelian level over which \(\mathbf P\) is defined. We now compare the two relative monodromy groups with \(N^\delta_{\mathbf P}\).

\begin{prop}\label{density}
Let \(L=\C(V)\) be a finite abelian level and let \(\mathbf P\in A(L)^r\). The following assertions hold.
\begin{enumerate}
\item We have
\[
\mathbf U_{\mathbf P}=\overline{\bigl\{\Xi^\delta_{\gamma\delta\gamma^{-1}}(\mathbf P):\gamma\in G'\bigr\}}^{\,\rm Zar}=N^\delta_{\mathbf P}\otimes_\Z\Q.
\]
In particular, \(P\in A(L)\) is torsion if and only if \(N^\delta_P=0\).
\item We have
\[
\mu^3M^{\rel}_{\mathbf P,V}\subseteq\mu(1-\rho(\delta))^2M^{\rel}_{\mathbf P,V}\subseteq N^\delta_{\mathbf P}\subseteq\mathbf U_{\mathbf P}\cap\Lambda^r,
\]
where \(\rho(\delta)\) acts diagonally.
\item For every \(P\in A(L)\) and every integer \(n\geq1\) prime to \(\mu\) we have
\begin{equation}\label{normalized-divisibility}
P\in nA(L)\quad\Longleftrightarrow\quad N^\delta_P\subseteq n\Lambda.
\end{equation}
\end{enumerate}
\end{prop}

\begin{proof}
(i) Let \(\theta=\theta_{[\mu]\mathbf P}\) be the affine monodromy representation associated with the normalized logarithms. Multiplication of the translation part by \(\mu\) gives \(\mathbf U_{[\mu]\mathbf P}=\mu\mathbf U_{\mathbf P}=\mathbf U_{\mathbf P}\). We first show that the translation part of every \(\theta(\eta)\), \(\eta\in G_V\), belongs to \(\mathbf U_{\mathbf P}\).

Indeed the affine action of \(\mathbf M_{[\mu]\mathbf P}\) on \(\Lambda_\Q^r/\mathbf U_{\mathbf P}\) factors through the Zariski closure of \(\rho(G_V)\), whose identity component is semisimple by Lemma~\ref{monodromy}. Thus the affine action has a fixed point. To see this, write the affine action in homogeneous coordinates and split off the trivial quotient given by the last coordinate, using complete reducibility. Since \(\theta(\delta)=(0,\rho(\delta))\) and \(1-\rho(\delta)\) is invertible also on the quotient, this fixed point is the origin.

The group \(\mathbf M_{[\mu]\mathbf P}\) contains the translation \(t_z\) by every \(z\in\mathbf U_{\mathbf P}\). To obtain conjugating loops in \(G'\), we first take commutators with \(\delta\). Consider the morphism
\[
\Phi:\mathbf M_{[\mu]\mathbf P}\longrightarrow\Lambda_\Q^r,\qquad h\longmapsto[[h,\theta(\delta)],\theta(\delta)](0).
\]
For \(\eta\in G_V\), put \(\gamma=[\eta,\delta]\in G'\). Since \(\theta(\delta)\) fixes the origin, we have
\[
\Phi(\theta(\eta))=\theta([\gamma,\delta])(0)=\Xi^\delta_{\gamma\delta\gamma^{-1}}(\mathbf P).
\]
On the other hand, \([t_z,\theta(\delta)]=t_{(1-\rho(\delta))z}\), whence
\[
\Phi(t_z)=(1-\rho(\delta))^2z\qquad(z\in\mathbf U_{\mathbf P}).
\]
Since \(\theta(G_V)\) is Zariski dense in \(\mathbf M_{[\mu]\mathbf P}\), the Zariski closure of the set in the statement contains
\[
(1-\rho(\delta))^2\mathbf U_{\mathbf P}=\mathbf U_{\mathbf P},
\]
where the equality follows from the invertibility of \(1-\rho(\delta)\) on \(\mathbf U_{\mathbf P}\). This proves the density assertion. Since the rational span of the evaluations is Zariski closed, we obtain \(N^\delta_{\mathbf P}\otimes_\Z\Q=\mathbf U_{\mathbf P}\).

(ii) For \(\eta\in\Delta_V\) we have \(\theta(\eta)=t_{\mu c_{\mathbf P}(\eta)}\), since \(\eta\) fixes the correction term in \eqref{normlog}. Thus the same calculation gives
\[
\Phi(\theta(\eta))=\mu(1-\rho(\delta))^2c_{\mathbf P}(\eta)\in N^\delta_{\mathbf P}.
\]
This proves the middle inclusion. For the first, put \(D=1-\rho(\delta)\) on \(\Lambda\). By \eqref{comm}, \(M^{\rel}_{\mathbf P,V}\) is stable under the diagonal action of \(D\), hence also under that of its adjugate, which is an integral polynomial in \(D\). Thus \(\mu M^{\rel}_{\mathbf P,V}\subseteq D M^{\rel}_{\mathbf P,V}\). Applying this twice gives the assertion. The last inclusion follows from (i).

(iii) One implication follows from additivity. Conversely, suppose that \(N^\delta_P\subseteq n\Lambda\). This time take any \(\eta\in G_V\) and put \(\gamma=[\eta,\delta]\in G'\). Writing \(z_\eta=\eta\cdot\ell_P^\delta-\ell_P^\delta\), the cocycle relation gives
\[
\Xi^\delta_{\gamma\delta\gamma^{-1}}(P)=(1-\rho(\gamma\delta\gamma^{-1}))(1-\rho(\eta\delta\eta^{-1}))z_\eta.
\]
Indeed, by the calculation in Lemma~\ref{evaluationproperties}(iii) the second factor applied to \(z_\eta\) gives \(\Xi^\delta_\gamma(P)\), since \(\eta\) lifts to a closed loop at \(v\). Both factors have determinant \(\pm\mu\). Hence \(z_\eta\in n\Lambda\) for every \(\eta\in G_V\).

It follows that \(\exp(\ell_P^\delta/n)\) is single-valued on \(V\). It is algebraic since its image is a connected component of degree one of the finite \'etale cover of \(n\)-division points of \([\mu]P\). Thus \([\mu]P\in nA(L)\), proving the assertion since \((n,\mu)=1\).

Finally, suppose that \(N^\delta_P=0\). The same argument gives \(z_\eta=0\) for every \(\eta\in G_V\), since both factors are invertible over \(\Q\). Thus \([\mu]P\) is divisible by every positive integer in \(A(L)\). Since \(A_L\) has zero trace, \(A(L)\) is finitely generated by the Lang--N\'eron theorem, so \(P\) is torsion. The converse follows from additivity.
\end{proof}

An immediate consequence of Proposition~\ref{density}(iii) is that divisibility by integers prime to \(\mu\) is independent of the abelian level over which \(P\) is defined. More precisely, since \(N^\delta_P\) is independent of the level, \eqref{normalized-divisibility} gives
\begin{equation}\label{purity}
A(L)\cap nA(L')=nA(L)
\qquad
(K\subseteq L\subseteq L'\subseteq\Omega^{\rm ab},\ (n,\mu)=1).
\end{equation}
Indeed, let \(P\in A(L)\) and suppose that \(P=[n]Q\) for some \(Q\in A(L')\). By additivity, \(N^\delta_P=nN^\delta_Q\subseteq n\Lambda\). Applying Proposition~\ref{density}(iii) over the finite abelian level \(K(P)\), we obtain \(P\in nA(K(P))\subseteq nA(L)\).

For each \(\mathbf P\in A(\Oab)^r\), finitely many conjugates of \(\delta\) suffice in Definition~\ref{normalized}, since \(N^\delta_{\mathbf P}\) is a subgroup of \(\Lambda^r\). If \(A(\Oab)\) is finitely generated, we may choose these conjugates independently of \(r\) and \(\mathbf P\).

\begin{cor}\label{cor:uniform-monodromy}
Suppose that \(A(\Oab)\) is finitely generated. For every \(\delta\) as in Lemma~\ref{reference} there exists a finite set \(W\) of conjugates of \(\delta\) by elements of \(G'\) such that for every \(r\geq1\) and every \(\mathbf P\in A(\Oab)^r\) we have
\[
N^\delta_{\mathbf P}=\sum_{\beta\in W}\Z\,\Xi^\delta_\beta(\mathbf P),\qquad \mathbf U_{\mathbf P}=\sum_{\beta\in W}\Q\,\Xi^\delta_\beta(\mathbf P).
\]
In particular, \(P\in A(\Oab)\) is torsion if and only if \(\Xi^\delta_\beta(P)=0\) for every \(\beta\in W\). Moreover, for every \(K\subseteq L\subseteq\Oab\), every \(P\in A(L)\) and every \(n\geq1\) prime to \(\mu\) we have
\[
P\in nA(L)\quad\Longleftrightarrow\quad\Xi^\delta_\beta(P)\in n\Lambda\quad\text{for every }\beta\in W.
\]
\end{cor}

\begin{proof}
The group \(\Hom_\Z(A(\Oab),\Lambda)\) is finitely generated. Hence so is its subgroup generated by the evaluations \(\Xi^\delta_{\gamma\delta\gamma^{-1}}\) with \(\gamma\in G'\). We can therefore choose finitely many conjugates of \(\delta\) by elements of \(G'\) such that
\[
\sum_{\beta\in W}\Z\,\Xi^\delta_\beta=\sum_{\gamma\in G'}\Z\,\Xi^\delta_{\gamma\delta\gamma^{-1}} \qquad\text{in }\Hom_\Z(A(\Oab),\Lambda),
\]
where \(W\) denotes the set of these conjugates. The same integral relations hold on every tuple. This gives the first equality, and the second follows by Proposition~\ref{density}(i). The torsion and divisibility criteria now follow from Proposition~\ref{density}(i) and (iii), applied over the finite abelian level \(K(P)\), together with \eqref{purity}.
\end{proof}

For later use we record when the relative algebraic monodromy group is the whole space of periods. Here we may again take any finite level of \(\Omega/K\).

\begin{prop}\label{joint}
Let \(L=\C(V)\) be a finite level of \(\Omega/K\). Suppose that \(A\) is geometrically simple and that \(P_1,\ldots,P_r\in A(L)\) are independent over \(\End_{\overline K}(A)\otimes\mathbb Q\) in \(A(\overline K)_\Q\). Then \(\mathbf U_{\mathbf P}=\Lambda_\Q^r\). If, moreover, \(\rho(G)\) is a lattice in the real points of its Zariski closure, then the image of the homomorphism
\[
[G_V,\Delta_V]\longrightarrow\Lambda^r,\qquad \gamma\longmapsto\bigl(\ev_\gamma(P_1),\ldots,\ev_\gamma(P_r)\bigr)
\]
has finite index in \(\Lambda^r\).
\end{prop}

\begin{proof}
Let \(A_{\mathbf P}\) be the identity component of the Zariski closure of \(\Z\mathbf P\) in \(A_L^r\). By Poincar\'e's complete reducibility theorem, every proper abelian subvariety of \(A^r_{\overline K}\) is contained in the kernel of a nonzero homomorphism \(A^r_{\overline K}\to A_{\overline K}\). If \(A_{\mathbf P}\) were proper, such a homomorphism would map \(\mathbf P\) to a torsion point, contradicting the independence of \(P_1,\ldots,P_r\). Thus \(A_{\mathbf P}=A_L^r\). By Andr\'e's theorem \cite[Proposition~1 and the proof of Theorem~3]{And92} we have \(\mathbf U_{\mathbf P}=\Lambda_\Q^r\). Indeed \(\mathcal A_V^r\) has no fixed part after any finite \'etale base change, and no nonzero endomorphism of \(A_{\overline K}^r\) sends \(\mathbf P\) to a torsion point. Thus, putting \(F=\End_{\overline K}(A^r)\otimes_\Z\Q\), the module \(F\mathbf P\) is free of rank one over \(F\). Evaluation at \(\mathbf P\) identifies the space of \(F\)-linear maps in Andr\'e's description of \(\mathbf U_{\mathbf P}\) with \(\Lambda_\Q^r\).

Suppose now that \(\rho(G)\) is a lattice in the real points of its Zariski closure. The same holds for \(\rho(G_V)\), since it has finite index in \(\rho(G)\). Moreover, the multiples of \(\mathbf P\) are Zariski dense in \(\mathcal A_V^r\). Hence, since \(A\) has zero geometric trace, we may apply \cite[Theorem~1.2.1]{And} to the section \(\mathbf P\) of \(\mathcal A_V^r\) and conclude that \(M_{\mathbf P,V}^{\rel}\) has finite index in \(\Lambda^r\). By \eqref{comm}, the image of the above homomorphism is
\[
\sum_{\gamma\in G_V}(\rho(\gamma)-1)M_{\mathbf P,V}^{\rel},
\]
where \(\rho\) acts diagonally. Since \(M_{\mathbf P,V}^{\rel}\) spans \(\Lambda_\Q^r\) over \(\Q\), the annihilator of this subgroup in \((\Lambda_\Q^r)^\vee\) is
\[
\bigl((\Lambda_\Q^r)^\vee\bigr)^{G_V}\subseteq\bigl((\Lambda_\Q^r)^\vee\bigr)^{\mathbf H}=0.
\]
Indeed, by Lemma~\ref{monodromy}, \(\mathbf H\) is the identity component of the Zariski closure of \(\rho(G_V)\) and \(\Lambda_\Q^{\mathbf H}=0\). The last equality therefore follows by complete reducibility. This proves the second assertion.
\end{proof}

\subsection{Detection of primitive multiples by a single period evaluation}\label{prim}

We return to an arbitrary abelian variety \(A/K\). By Proposition~\ref{activeorders}, finite rank modulo trace amounts to bounding the orders of the active characters. Since every primitive multiple of an active character \(\chi\) is active on the same cyclic level \(K_\chi\), we are free to choose any one of them. We shall show that a single point of \(A(K_\chi)\) and a single period evaluation suffice to detect a fixed proportion of these characters, independently of the level.

The two kinds of period evaluations we shall use correspond to the factors of zero geometric trace and the constant factors. We first reduce to these two cases. At the same time we arrange that the abelian varieties under consideration are factors of the Jacobian of a fixed family of curves. This will allow us to represent a point by a divisor on a surface.

Choose a smooth pointed projective curve in \(A^\vee\) generating \(A^\vee\), for instance a smooth ample complete intersection through the origin, or \(A^\vee\) itself in dimension one. The induced homomorphism from its Jacobian \(J\) to \(A^\vee\) is surjective. Dually, restriction gives a homomorphism \(A\to J\) with finite kernel.

By Poincar\'e complete reducibility applied to the image of the geometric trace, there is a finite extension \(K'=\C(B')\) of \(K\) over which
\begin{equation}\label{eq:trace-isogeny}
    J_{K'}\sim A_1\times(A_0)_{K'},
\end{equation}
where \(A_1\) has zero geometric trace and \(A_0\) is defined over \(\C\). Passing to the inverse image of the identity component of the algebraic monodromy group, we may suppose that the Zariski closure of monodromy is connected. By semistable reduction \cite[p.~53]{KKMS}, enlarging \(K'\) if necessary, we may also suppose that the pointed curve admits a regular projective semistable model over \(B'\) with smooth components meeting transversally. Write \(\lambda:B'\to B\) and choose a nonempty proper open subset \(U'\subseteq\lambda^{-1}U\) over which the model is smooth. Both factors have good reduction over \(U'\) since the Jacobian does. We make these choices once, independently of \(\chi\).

Let \(\chi\) be an active character of order \(N\) and put \(m_0=\ord_{\Pic(U)}(\LL_\chi|_U)\). We check that both \(N\) and \(m_0\) decrease by at most a bounded factor. Put \(d=\deg\lambda\) and let \(\chi'=\chi\circ\lambda_*\) on \(H_1(U'(\C),\Z)\). By Lemma~\ref{pullback-trace}(i) and complete reducibility applied to the image of \(A_{K'}\) in \(J_{K'}\) we have an injection
\begin{equation}\label{eq:factor-injection}
    V_A(K_\chi)\hookrightarrow V_{A_1}(K'K_\chi)\oplus V_{A_0}(K'K_\chi).
\end{equation}
The cover of \(U'\) corresponding to \(K'K_\chi\) is a connected component of the pullback of the cover of \(U\) corresponding to \(K_\chi\). Thus \eqref{eq:factor-injection} is equivariant if we let \(H_1(U'(\C),\Z)\) act on the left through \(\lambda_*\). Applying it to a nonzero vector of character \(\chi\) after extension of scalars to \(\C\), we see that \(\chi'\) is active for at least one of the two factors. Moreover
\[
    N/d\leq N'=\ord\chi'=[K'K_\chi:K']\leq N.
\]

Using the same eigenfunction in \eqref{eq:character-divisor} over \(U\) and \(U'\) gives \(D_{\chi'}=(\lambda^*D_\chi)|_{U'}\). In particular \(m'_0=m_0(\chi')\) divides \(m_0\). Conversely, on \(\lambda^{-1}U\) we have
\[
    m'_0\lambda^*D_\chi=\operatorname{div}(h)+T
\]
for some \(h\in(K')^\times\) and some divisor \(T\) supported on \(\lambda^{-1}U\setminus U'\). Taking the norm gives \(dm'_0[D_\chi]=[\lambda_*T]\) in \(\Pic(U)\). This class is torsion and belongs to the fixed finitely generated subgroup spanned by the images of the omitted points. Denoting by \(e_0\) the exponent of its torsion subgroup, we obtain \(m_0\mid e_0dm'_0\).

Thus it suffices to prove both bounds for each nonzero factor in \eqref{eq:trace-isogeny}. Indeed, if \(N'\leq2\), then \(N\leq2d\) and \(1\leq m_0\leq N\). For \(N'\geq3\) the bounds for \(m'_0\), together with \(N/d\leq N'\leq N\) and \(m'_0\leq m_0\leq e_0dm'_0\), give the required bounds for \(m_0\).

Henceforth we omit the primes and work with one nonzero factor of \eqref{eq:trace-isogeny} at a time, writing \(A\) for that factor. Thus \(A=A_1\) in the case of zero geometric trace and \(A=(A_0)_K\) in the constant case. We write \(f:X\to B\) for the semistable family and \(o\) for its section. Notice that \(S=B\setminus U\) is now nonempty. All characters and period evaluations refer to this base.

Let \(L=\C(Y)\) be a finite abelian level and put \(V=q^{-1}U\), where \(q:Y\to B\) is the corresponding cover. Consider first \(A=A_1\) and fix \(\delta\) as in Lemma~\ref{reference}. By Proposition~\ref{density}(i) the evaluations \(\Xi^\delta_\beta\), with \(\beta\) running over the conjugates of \(\delta\) by elements of \(G'\), separate the points of \(V_A(L)=A(L)_\Q\). Since this space is finite-dimensional, finitely many of them suffice at this level. Thus their \(\C\)-linear extensions have trivial common kernel on \(W_L\).

In taking character components we pass from integral periods to complex linear combinations of periods. For \(\lambda\in\Lambda\) denote by \(\lambda(t)\) its analytic continuation near \(u\) and extend this notation by \(\C\)-linearity. A nonzero \(\xi\in\Lambda_\C\) may give the zero germ \(\xi(t)\).

The space \(R\subseteq\Lambda_\C\) of complex linear relations among the germs of periods is \(G\)-stable by analytic continuation. We shall see that \(R\) is \emph{unitary}, i.e.\ \(G\) preserves a positive definite Hermitian form on it. The following lemma allows us to discard the unitary isotypic components without losing any rational period.

\begin{lem}\label{periodcomponents}
Suppose \(A=A_1\) and let \(e\) be the projector onto the sum of the nonunitary isotypic components of \(\Lambda_\C\). Then \(e\) is real and, for some finite Galois extension \(D_0/\Q\), we have
\[
e\in\End_K(A)\otimes_\Z D_0,\qquad \ker e\cap\Lambda_\Q=0.
\]
Moreover, every \(\xi\in e\Lambda_\C\) is determined by the germ of \(\xi(t)\) at \(u\).
\end{lem}

\begin{proof}
By Lemma~\ref{monodromy}, \(\mathbf H\) is semisimple and \(\Lambda_\Q^{\mathbf H}=0\). Since \(\mathbf H\) has finite index in the Zariski closure of \(\rho(G)\), \(\Lambda_\C\) is completely reducible as a \(G\)-module.

We identify each \(f\in\End_K(A)\) with its action \(f_*\) on \(\Lambda\). By \cite[(4.4.7)]{Del}, the centre \(E\) of \(\End_G(\Lambda_\Q)\) is contained in \(\End_K(A)\otimes_\Z\Q\) and is a product of number fields.

Since the commutant and its centre are defined by linear equations over \(\Q\), \(E\otimes_\Q\C\) is the centre of \(\End_G(\Lambda_\C)\). By Schur's lemma its primitive idempotents project onto the isotypic components, each the sum of all irreducible \(G\)-submodules of a given isomorphism type. Thus \(e\in E\otimes_\Q D_0\) for any finite Galois extension \(D_0/\Q\) splitting \(E\). Complex conjugation preserves unitarity and hence fixes \(e\).

Let \(\lambda\in\ker e\cap\Lambda\). By unitarity the \(G\)-orbit of \(\lambda\) is bounded. Since it is contained in \(\Lambda\), it is finite. Thus the connected group \(\mathbf H\) fixes \(\lambda\), so \(\lambda=0\). Clearing denominators gives \(\ker e\cap\Lambda_\Q=0\).

Finally, let \(\langle\cdot,\cdot\rangle\) be the alternating form on \(\Lambda\) given by a polarization of \(\mathcal A\). By the Riemann bilinear relations the \(G\)-invariant Hermitian form \(i\langle\xi,\overline{\eta}\rangle\) is definite on the kernel of \(\xi\mapsto\xi(u)\), hence on \(R\). Thus every irreducible constituent of \(R\) is unitary, whence \(R\subseteq\ker e\) and \(R\cap e\Lambda_\C=0\).
\end{proof}

Let \(\chi\) be active of order \(N\). For \(P\in A(K_\chi)\) and a conjugate \(\beta\) of \(\delta\) by an element of \(G'\) we have
\[
\Xi^\delta_\beta(e_\chi P)=\frac1N\sum_{a\in\Gal(K_\chi/K)}\chi(a)^{-1}\Xi^\delta_\beta(\tau(a)P).
\]
Although each \(\Xi^\delta_\beta(\tau(a)P)\) is an integral period, the left-hand side need not be rational. The injectivity of \(e\) on \(\Lambda_\Q\) alone therefore does not guarantee that the projection of a nonzero \(\Xi^\delta_\beta(e_\chi P)\) is still nonzero. To recover \(N\), however, it suffices to retain one primitive multiple of \(\chi\).

For a constant abelian variety \(A_0\) every loop fixes the periods. Thus the projection \(e\) would be zero, but the variation along a closed lift is already independent of the choice of logarithm. Let \(f_P:Y\to A_0\) correspond to \(P\in A_0(L)\) and let \(\eta\in G\) lift to a closed loop \(\widetilde\eta\) at the chosen point above \(u\). The variation is the ordinary period \(\omega_\eta(P)=(f_P)_*[\widetilde\eta]\in H_1(A_0,\Z)\). We take
\begin{equation}\label{ordinary-period}
\Upsilon(P)=\int_{\widetilde\eta}f_P^*\alpha=\int_{\omega_\eta(P)}\alpha,
\end{equation}
where \(\alpha\) runs over a fixed basis of invariant differentials on \(A_0\). In this case put \(D_0=\Q\).

\begin{defn}\label{period-evaluations}
We call \emph{period evaluations} on \(W_L\) the \(\C\)-linear extensions of the additive maps \(\Upsilon:A(L)\to\C\) given by
\[
\Upsilon(P)=
\begin{cases}
\lambda^\vee\bigl(e\,\Xi^\delta_\beta(P)\bigr) & \text{if } A=A_1,\\
\displaystyle\int_{\widetilde\eta}f_P^*\alpha & \text{if } A=(A_0)_K,
\end{cases}
\]
where \(\lambda^\vee\) runs over the basis dual to a fixed basis \((\lambda_j)\) of \(\Lambda\), \(\beta\) runs over the conjugates of \(\delta\) by elements of \(G'\), and \(\widetilde\eta,\alpha\) vary as in \eqref{ordinary-period}. We say that \(P\in A(K_\chi)\) and a period evaluation \(\Upsilon\) on \(W_{K_\chi}\) \emph{detect} \(\chi\) if
\[
\Upsilon(e_\chi P)\ne0.
\]
We denote by \(\mathcal X_{\rm per}\) the set of characters detected by the periods.
\end{defn}

To study how detection behaves under conjugation of the cover \(Y\to B\), we give an algebraic criterion for the simultaneous vanishing of the period evaluations. On the constant factor the map \(P\mapsto f_{P}^*\) is additive and vanishes on constants. Thus for every \(w\in W_L\) we obtain by \(\C\)-linearity a map
\[
f_{w}^*:H^0(A_0,\Omega^1_{A_0})\longrightarrow H^0(Y,\Omega^1_{Y}).
\]

\begin{lem}\label{period-detection}\leavevmode
\begin{enumerate}
\item For \(w\in W_L\) the period evaluations all vanish on \(w\) if and only if
\[
ew=0\quad\text{for }A=A_1,\qquad f_w^*=0\quad\text{for }A=(A_0)_K,
\]
according to the case under consideration.
\item The period evaluations separate the rational classes in \(V_A(L)\).
\end{enumerate}
\end{lem}

\begin{proof}
(i) For \(A=A_1\) the evaluations \(\Xi^\delta_\beta\) commute with the action of \(\End_K(A)\) by uniqueness of the normalized logarithm. Thus \(\Xi^\delta_\beta(ew)=e\Xi^\delta_\beta(w)\) by \(\C\)-linearity. Since the \(\Xi^\delta_\beta\) have trivial common kernel on \(W_L\), this proves the assertion.

For \(A=(A_0)_K\) every loop in \(V\) based at \(v\) is the lift of its projection to \(U\). Since \(Y\setminus V\) is finite, the classes of these loops generate \(H_1(Y,\Z)\). Thus the vanishing of all the period evaluations says that all the periods of each holomorphic differential \(f_w^*\alpha\) vanish. Such a differential admits a global holomorphic primitive on \(Y\), necessarily constant.

(ii) Let \(w\in V_A(L)\) be killed by all period evaluations. For \(A=A_1\) we have \(\Xi^\delta_\beta(w)\in\ker e\cap\Lambda_\Q=0\) by Lemma~\ref{periodcomponents}, whence \(w=0\). For \(A=(A_0)_K\) choose \(n\ge1\) such that \(nw\) is represented by a point \(P\in A_0(L)\). By (i) we have \(f_P^*=nf_w^*=0\). Since the invariant differentials span every cotangent space of \(A_0\), the differential of \(f_P\) vanishes everywhere. Hence \(f_P\) is constant and \(w=0\).
\end{proof}

Let \(\chi\) be active of order \(N\) and let \(P\in A(K_\chi)\) be such that \(e_\chi P\ne0\). The nonvanishing of \(\Upsilon(P)\) may be due entirely to characters of order smaller than \(N\). We shall therefore apply Lemma~\ref{period-detection}(ii) to the sum of the \(m\chi\)-components of \(P\) with \((m,N)=1\).

\begin{prop}\label{primmode}\leavevmode
\begin{enumerate}
\item Every active character \(\chi\) has a primitive multiple in \(\mathcal X_{\rm per}\). More precisely, given \(P\in A(K_\chi)\) with \(e_\chi P\ne0\), there exists a period evaluation \(\Upsilon\) such that \(P\) and \(\Upsilon\) detect a primitive multiple of \(\chi\).

\item There exists an integer \(c\geq1\), independent of the level, such that if \(P\) and \(\Upsilon\) detect \(\chi\) of order \(N\), then the same \(P\) and \(\Upsilon\) detect \(m\chi\) whenever
\begin{equation}\label{primitive}
(m,N)=1,\qquad m\equiv1\pmod c.
\end{equation}
\end{enumerate}
\end{prop}

\begin{proof}
(i) Let \(\chi\) be active of order \(N\). By Proposition~\ref{activeorders}(ii) there exists \(P\in A(K_\chi)\) with \(e_\chi P\ne0\). Fix any such \(P\). Put
\[
w=\sum_{m\in(\Z/N\Z)^\times}e_{m\chi}P.
\]
Galois conjugation permutes the projectors \(e_{m\chi}\), so \(w\in V_A(K_\chi)\). Since \(e_\chi w=e_\chi P\ne0\), Lemma~\ref{period-detection}(ii) gives a period evaluation \(\Upsilon\) separating \(w\) from \(0\). Thus
\[
0\ne\Upsilon(w)=\sum_{m\in(\Z/N\Z)^\times}\Upsilon(e_{m\chi}P).
\]
It follows that \(\Upsilon(e_{m\chi}P)\ne0\) for some \(m\) prime to \(N\). Since \(K_{m\chi}=K_\chi\), the point \(P\) and the evaluation \(\Upsilon\) detect \(m\chi\).

(ii) Let \(P\) and \(\Upsilon\) detect \(\chi\) of order \(N\). Then
\[
0\ne\Upsilon(e_\chi P)=\frac1N\sum_{a\in\Gal(K_\chi/K)}\chi(a)^{-1}\Upsilon(\tau(a)P).
\]

We wish to conjugate the values of \(\chi\) while fixing these periods. For \(A=A_1\) the matrix of \(e\) in the basis \((\lambda_j)\) has entries in \(D_0\) by Lemma~\ref{periodcomponents}. For \(A=(A_0)_K\) the \(\omega_\eta(P)\) are integral homology classes. Let \(D=D_0\) in the first case and let \(D\) be the field obtained by adjoining to \(\Q\) the periods of our basis of invariant differentials on a basis of \(H_1(A_0,\Z)\) in the second case. Thus all the values \(\Upsilon(\tau(a)P)\) belong to the same finitely generated field \(D\), independently of the level.

Put \(\zeta_n=\exp(2\pi i/n)\). Since \(D\) is finitely generated over \(\Q\), its intersection with \(\bigcup_{n\ge1}\Q(\zeta_n)\) is a number field, hence contained in some \(\Q(\zeta_c)\). If \(m\) satisfies \eqref{primitive}, then \((m,cN)=1\) and the automorphism \(\zeta_{cN}\mapsto\zeta_{cN}^m\) fixes \(\Q(\zeta_c)\), hence also \(D\cap\Q(\zeta_{cN})\). It therefore extends to an automorphism of \(D(\zeta_{cN})\) fixing \(D\). Applying it to the displayed sum gives
\[
0\ne\frac1N\sum_{a\in\Gal(K_\chi/K)}\chi(a)^{-m}\Upsilon(\tau(a)P)=\Upsilon(e_{m\chi}P).
\]
Thus the same \(P\) and \(\Upsilon\) detect \(m\chi\).
\end{proof}

Since every character detected by the periods is active, Proposition~\ref{primmode}(i) gives
\[
\bigl\{\ord\chi:\chi\in\mathcal X_{\rm per}\bigr\}=\bigl\{\ord\chi:\chi\text{ is active}\bigr\}.
\]
Let now \(\chi\) be active of order \(N\) and choose \(P\) and \(\Upsilon\) detecting a primitive multiple \(\chi'\) of \(\chi\). By the Chinese remainder theorem the integers in \eqref{primitive} represent precisely the subgroup \(H\) of \((\Z/N\Z)^\times\) consisting of the classes congruent to \(1\) modulo \(\gcd(c,N)\). Its index is at most \(\varphi(c)\), where \(\varphi\) denotes Euler's function. By Proposition~\ref{primmode}(ii) the same point \(P\) and the same period evaluation \(\Upsilon\) detect \(m\chi'\) for every \(m\in H\), hence at least \(\varphi(N)/\varphi(c)\) distinct primitive multiples of \(\chi\).

Since replacing \(\chi\) by a primitive multiple preserves both \(N\) and \(m_0\), it therefore suffices to prove Propositions~\ref{polylog} and~\ref{eigenline-lower} for \(\chi\in\mathcal X_{\rm per}\).

We shall also need to vary the cover by conjugation. To see which data are preserved we first compute the zeros of the multiplication map \(\LL_\chi^n\to\LL_{n\chi}\) on \(B\).

\begin{defn}\label{local-weights}
For \(s\in S\) let \(\alpha_s\) be a positive meridian about \(s\). We call the unique \(r_s=r_s(\chi)\in[0,1)\) such that
\[
\chi(\alpha_s)=\exp(2\pi i r_s)
\]
the \emph{local weight} of \(\chi\) at \(s\). We say that \(\chi\) is \emph{ramified} if some \(r_s\ne0\) and \emph{unramified} otherwise.
\end{defn}

Consider the degree \(N\) cyclic cover \(q=q_\chi:Y_\chi\to B\) unramified over \(U\) associated with \(\chi\). Fix \(s\in S\) and a point \(y\in Y_\chi\) above \(s\) of ramification index \(d\). Recall that the characters of \(\Gal(K_\chi/K)\) are precisely the multiples of \(\chi\). For every such character \(\psi\), a local generator \(f_\psi\) of \(\LL_\psi\) at \(s\) is a function regular above a neighbourhood of \(s\) satisfying \(\tau(b)f_\psi=\psi(b)f_\psi\) for \(b\in\Pi\). We claim that
\[
\ord_y f_\psi=dr_s(\psi).
\]

Indeed, write \(t=z^d\) in local parameters and put \(a=\ord_y f_\psi\). Since \(f_\psi\) is an eigenfunction and the deck group acts transitively on the fibre, \(f_\psi\) has order \(a\) at every point above \(s\). Thus \(0\leq a<d\), for otherwise \(f_\psi/(q^*t)\) would still be regular above \(s\) and of character \(\psi\), contrary to the choice of \(f_\psi\) as a generator. Continuation around \(\alpha_s\) sends \(z\) to \(\zeta_d z\), where \(\zeta_d=\exp(2\pi i/d)\). Thus by \eqref{deck} we have \(f_\psi(\zeta_d z)=\psi(\alpha_s)f_\psi(z)\). Comparing leading terms gives \(\psi(\alpha_s)=\zeta_d^a\), whence \(a=dr_s(\psi)\). (Compare \cite[(5) and Remark~1.11]{AP12}.)

The multiplication map \(\LL_\chi^n\to\LL_{n\chi}\) sends the local generator \(f_\chi^{\otimes n}\) to \(hf_{n\chi}\) for some \(h\in\OO_{B,s}\). Since \(\OO_B\) acts on \(q_*\OO_{Y_\chi}\) by pullback, this means that \(f_\chi^n=(q^*h)f_{n\chi}\) as functions on \(Y_\chi\). Taking orders at \(y\) and dividing by \(d\), we obtain
\[
nr_s=\frac{n}{d}\ord_y f_\chi=\ord_s h+\frac{1}{d}\ord_y f_{n\chi}=\ord_s h+r_s(n\chi).
\]
Since \(0\leq r_s(n\chi)<1\), the fractional part \(\{nr_s\}\) of \(nr_s\) gives the local weight of \(n\chi\) at \(s\), while its integral part \(k=\lfloor nr_s\rfloor\) gives the order of vanishing of the multiplication map at \(s\). Since \(h/t^k\) is a unit at \(s\), the function \(f_\chi^n/(q^*t)^k\) generates \(\LL_{n\chi}\) at \(s\). As \(t^{-k}\) generates \(\OO_B(k[s])\), this amounts to twisting \(\LL_\chi^n\) by \(k[s]\) near \(s\). Since \(N\chi=0\), we have \(\LL_{N\chi}=\OO_B\) and \(Nr_s\in\Z\) for every \(s\in S\). Recalling that the multiplication map is an isomorphism over \(U\), repeating the above argument at each point of \(S\) and taking degrees for \(n=N\),  we obtain
\begin{equation}\label{eq:weights}
\LL_{n\chi}\simeq\LL_\chi^n\Bigl(\sum_{s\in S}\lfloor nr_s\rfloor[s]\Bigr),\qquad \deg\LL_\chi=-\sum_{s\in S}r_s.
\end{equation}

Notice that for fixed \(N\) the local weights determine \(\LL_\chi^N\) by \eqref{eq:weights}. Any two \(N\)-th roots of this line bundle differ by an \(N\)-torsion point of the Jacobian \(J_B=\Pic^0(B)\). In particular, distinct roots remain distinct under good reduction in characteristic \(p\nmid N\), since reduction is injective on \(J_B[N]\). We may now ask how to produce distinct \(N\)-th roots of this line bundle by varying \(\chi\) while keeping its local weights fixed. The following remark shows how many of these roots we can obtain by taking multiples of \(\chi\).

\begin{rem}\label{unramified-eigenlines}
If \(\chi\) is unramified, all its multiples have the same local weights and give \(N\) distinct roots. Indeed, by \eqref{eq:weights} we have \(\LL_\chi^m\simeq\LL_{m\chi}\), and the latter is trivial only if \(m\chi=0\), since every regular function on \(Y_\chi\) is constant.

If \(\chi\) is ramified, let \(d\) be the least common multiple of the orders of \(\chi(\alpha_s)\) for \(s\in S\), where \(\alpha_s\) is a positive meridian about \(s\). The multiples of \(\chi\) preserving its local weights are precisely \((1+jd)\chi\), with \(0\leq j<N/d\). Since \(dr_s\in\Z\) for every \(s\in S\), \eqref{eq:weights} gives \(\LL_{(1+jd)\chi}\simeq\LL_\chi\otimes\LL_{d\chi}^{\,j}\). As \(d\chi\) is unramified of order \(N/d\), we obtain \(N/d\) distinct roots by the preceding case.
\end{rem}

Thus taking multiples of \(\chi\) need not give any new root, as happens for instance when \(\chi(\alpha_s)\) has order \(N\) for some \(s\in S\). We may still obtain other roots by conjugating the cover itself while fixing each point of \(S\). Indeed, this preserves the local weights since \(Nr_s\) is the order of vanishing of the multiplication map \(\LL_\chi^N\to\OO_B\) at \(s\). We shall see that we can also preserve detection by the periods.

Fix a finitely generated extension \(k_0/D_0\) in \(\C\) over which the marked curve, the family \(f:X\to B\), its section, the isogeny in \eqref{eq:trace-isogeny} and the endomorphisms of the factors are defined. We require that \(S\subseteq B(k_0)\) and fix a point \(b_*\in U(k_0)\), enlarging \(k_0\) if necessary. Further enlargements will always be independent of the cover.

\begin{lem}\label{conjugate-eigenline}
For every \(\chi\in\mathcal X_{\rm per}\) and every \(\sigma\in\operatorname{Aut}(\C/k_0)\) there is a character \(\chi'\in\mathcal X_{\rm per}\) with the same order and local weights as \(\chi\) such that \(\LL_{\chi'}\simeq\sigma\LL_\chi\).
\end{lem}

\begin{proof}
Put \(N=\ord\chi\) and consider the conjugate cover \(\sigma Y_\chi\to B\), which is again cyclic of degree \(N\) and unramified over \(U\). For every deck transformation \(\gamma\) of \(Y_\chi\to B\), denote by \(\sigma\gamma\) the corresponding deck transformation of the conjugate cover. Define a character \(\chi'\) of its deck group by
\[
\chi'(\sigma\gamma)=\sigma(\chi(\gamma)).
\]
Since \(\chi'\) is faithful, it gives a character of \(\Pi\) of order \(N\) with \(Y_{\chi'}\simeq\sigma Y_\chi\) over \(B\). Conjugating the equality \(\gamma f=\chi(\gamma)f\), we obtain \((\sigma\gamma)(\sigma f)=\chi'(\sigma\gamma)\sigma f\). Thus conjugation identifies \(\sigma\LL_\chi\) with \(\LL_{\chi'}\) and carries the multiplication map \(\LL_\chi^N\to\OO_B\) to the corresponding map for \(\chi'\). Since \(\sigma\) fixes each \(s\in S\), the two maps have the same order of vanishing at \(s\), whence \(Nr_s(\chi)=Nr_s(\chi')\).

It remains to show that \(\chi'\) is detected by the periods. Choose \(P\) and \(\Upsilon\) detecting \(\chi\) and put \(w=e_\chi P\). Then \(e_{\chi'}(\sigma P)=\sigma w\). Since \(\sigma\) fixes \(D_0\) and the endomorphisms defining \(e\), we have \(e(\sigma w)=\sigma(ew)\) in the first case, while \(f_{\sigma w}^*=\sigma(f_w^*)\) in the second case by functoriality of pullback. The assertion follows from Lemma~\ref{period-detection}(i).
\end{proof}

\subsection{Recovering the periods from the Manin map}\label{operator-sub}

For \(A_0\) the periods are constant, so the differential of an abelian logarithm is single-valued. For \(A_1\) we use the Gauss--Manin connection in place of ordinary differentiation. In this subsection we work only with \(A=A_1\).

Let \(\mathcal A_1\to U\) be the abelian scheme with generic fibre \(A_1\) and put \(\mathcal K_S=\Omega^1_B(\log S)\). The semistable family \(f:X\to B\) allows us to extend the Hodge sequence of \(\mathcal A_1^\vee\) and the Gauss--Manin connection over \(B\) as
\begin{equation}\label{eq:hodge-sequence}
0\longrightarrow\omega_{A_1}\longrightarrow\mathcal V_{A_1}\xrightarrow{\pi}Q_{A_1}\longrightarrow0,\qquad \nabla:\mathcal V_{A_1}\longrightarrow\mathcal V_{A_1}\otimes\mathcal K_S.
\end{equation}
Over \(U\) the middle term is the first relative de Rham cohomology of \(\mathcal A_1^\vee\) and \(\omega_{A_1}\) is the subbundle of invariant differentials. The quotient \(Q_{A_1}|_U\) identifies with \(\Lie(\mathcal A_1)\), in which the abelian logarithms take values. The periods of \(\mathcal A_1\) admit horizontal lifts to \(\mathcal V_{A_1}\). The connection \(\nabla\) is logarithmic along \(S\) with nilpotent residues, i.e.\ in a local frame at each \(s\in S\) we have \(\nabla=d+M(t)\,\dlog t\), where \(t\) is a local parameter and \(M(t)\) is regular with \(M(0)\) nilpotent. The restriction of \(\pi\nabla\) to \(\omega_{A_1}\) is the Kodaira--Spencer map
\[
\kappa_{A_1}:\omega_{A_1}\longrightarrow Q_{A_1}\otimes\mathcal K_S,
\]
which is \(\OO_B\)-linear by the Leibniz rule.

We obtain \eqref{eq:hodge-sequence} by taking the summand of the Hodge sequence of \(f\) corresponding to \(A_1\) in \eqref{eq:trace-isogeny}. We give the details in \S\ref{app:hodge}.

Use the notation \(\Lambda,\rho,\delta,\mu\) of \S\ref{abelian} for \(A_1\). By duality \(\rho\otimes_\Z\C\) is also the monodromy on \(H^1(\mathcal A_{1,u}^\vee(\C),\C)\).

Let \(e\) and \(D_0\) be as in Lemma~\ref{periodcomponents}. The projector \(e\) commutes with the Gauss--Manin connection, and every integral period is determined by its projection under \(e\).

Let \(L=\C(Y)\) be a finite abelian level. Denote by \(q:Y\to B\) the corresponding cover and put \(V=q^{-1}(U)\). As in \S\ref{abelian}, let \(v\) be the chosen point above \(u\) and write \(G_V=\pi_1(V(\C),v)\), \(\Delta_V=G_V\cap\ker\rho\). Since \(q\) is abelian, every loop in \(G'\) lifts to a closed loop at \(v\). For \(P\in A_1(L)\) choose a local abelian logarithm \(\ell_P\) of \(P\) and a lift \(\widetilde\ell_P\) to \(q^*\mathcal V_{A_1}\). Working with germs of holomorphic sections at \(v\), we may write the \emph{differential algebraic Manin map} \cite[\S2D]{BP} as
\[
\mathfrak M:A_1(L)\longrightarrow
\frac{q^*\mathcal V_{A_1}\otimes\Omega^1_V}
{\nabla(q^*\omega_{A_1})},
\qquad P\longmapsto[\nabla\widetilde\ell_P].
\]
For any other choice \(\ell'_P\) and \(\widetilde\ell'_P\), the difference \(\ell'_P-\ell_P\) is a period and hence admits a horizontal lift \(h\). Thus \(\widetilde\ell'_P-\widetilde\ell_P=h+s\) for some local section \(s\) of \(q^*\omega_{A_1}\), whence \(\nabla\widetilde\ell'_P-\nabla\widetilde\ell_P=\nabla s\). Our aim is to recover from \(\mathfrak M(P)\) the integral periods
\[
\Xi^\delta_\beta(P)=\beta\cdot\ell_P^\delta-\ell_P^\delta\qquad(\beta\in G'),
\]
where \(\ell_P^\delta\) denotes the normalized logarithm of \([\mu]P\) (Definition~\ref{normalized}).

Denote by \(\mathcal E\) the universal vector extension of \(\mathcal A_1\) over \(U\). Thus we have an exact sequence
\[
0\longrightarrow\omega_{A_1}|_U\longrightarrow\mathcal E\longrightarrow\mathcal A_1\longrightarrow0.
\]
Taking Lie algebras gives \eqref{eq:hodge-sequence} over \(U\). Since \(\exp_{\mathcal E}\) restricts to the identity on \(\omega_{A_1}|_U\), each period of \(\mathcal A_1\) admits a unique lift \(h\) to \(\mathcal V_{A_1}|_U\) satisfying \(\exp_{\mathcal E}(h)=0\). These lifts span over \(\C\) the local system of horizontal sections of \(\mathcal V_{A_1}\) \cite[\S4.1]{Ber11}, identifying its fibre at \(u\) with \(\Lambda_\C\).

On \(V\) choose a local algebraic lift \(x\) of \(P\) to \(q^*\mathcal E\). As for the periods, there is a unique lift \(\widetilde\ell_P=\log_{\mathcal E}x\) of \(\ell_P\) satisfying \(\exp_{\mathcal E}(\widetilde\ell_P)=x\). On the generic fibre the canonical differential group structure on the universal vector extension gives an algebraic logarithmic derivative \(\dlog_{\mathcal E}\) with linearization \(\nabla\) \cite[\S2D]{BP}, \cite[\S4.1]{Ber11}. In exponential coordinates it is additive. Differentiating in the scalar parameter at zero on the line through \(\widetilde\ell_P\) therefore gives
\[
\dlog_{\mathcal E}(x)=\nabla\widetilde\ell_P,\qquad
\mathfrak M(P)=[\dlog_{\mathcal E}(x)].
\]

For fixed \(x\), replacing \(\ell_P\) by \(\ell_P+\pi h\), where \(h\) is a period of \(\mathcal E\), adds \(eh\) to \(e\widetilde\ell_P\). By Lemma~\ref{periodcomponents} this variation determines \(h\). We wish to retain it while removing the dependence on \(x\). For fixed \(\ell_P\), replacing \(x\) by \(x+s\), with \(s\) a local section of \(q^*\omega_{A_1}\), adds \(es\) to \(e\widetilde\ell_P\) and \(\nabla(es)\) to \(e\,\dlog_{\mathcal E}(x)\), since \(e\) commutes with \(\nabla\). Put \(\omega=e\omega_{A_1}\) and \(\mathcal V=e\mathcal V_{A_1}\). If we can recover each local section of \(\omega\) from its covariant derivative by a \emph{meromorphic differential operator} \(\mathfrak R\) on \(B\), then after pullback to \(V\) the expression
\[
e\widetilde\ell_P-\mathfrak R\bigl(e\,\dlog_{\mathcal E}(x)\bigr)
\]
is independent of \(x\) and changes by precisely \(eh\) when \(\ell_P\) changes by \(\pi h\). Here a meromorphic differential operator is given in local frames by a matrix of ordinary differential operators with meromorphic coefficients. Since taking character components on \(Y\) amounts to twisting by the eigenlines \(\LL_\psi\) on \(B\), we shall need the construction to be uniform in the twist.

\begin{lem}\label{operator}
For each line bundle \(\calM\) on \(B\) with logarithmic connection along \(S\), denote by \(\nabla_{\calM}\) the tensor product connection on \(\mathcal V\otimes\calM\). There exists a meromorphic differential operator \(\mathfrak R_{\calM}\) satisfying
\[
\mathfrak R_{\calM}:\mathcal V\otimes\mathcal K_S\otimes\calM\dashrightarrow\omega\otimes\calM, \qquad \mathfrak R_{\calM}\nabla_{\calM}s=s\quad(s\in\omega\otimes\calM).
\]
The operators may be chosen compatibly with horizontal inclusions, i.e.\ \(\mathfrak R_{\calM'}\) restricts to \(\mathfrak R_{\calM}\) whenever \(\calM\hookrightarrow\calM'\) preserves the connections. A single effective divisor \(D^*\) on \(B\) bounds the poles of \(\mathfrak R_{\calM}\) and \(\mathfrak D_{\calM}=1-\nabla_{\calM}\mathfrak R_{\calM}\) on regular logarithmic forms, independently of \(\calM\) and its connection.
\end{lem}

\begin{proof}
At the generic point of \(B\) put \(W_0=\omega\) and define inductively
\[
W_{i+1}=\ker\bigl(W_i\xrightarrow{\nabla\bmod W_i}(\mathcal V/W_i)\otimes\Omega^1_{K/\C}\bigr).
\]
The map is \(K\)-linear by the Leibniz rule and for \(i=0\) is the restriction of the Kodaira--Spencer map to \(\omega\). Thus \(\nabla s\) determines \(s\in W_i\) modulo \(W_{i+1}\). If \(W_{i+1}=W_i\ne0\), then \(W_i\) is preserved by \(\nabla\) and \(\omega\) admits a nonzero local horizontal section. Since its projection under \(\pi\) vanishes identically, continuation to \(u\) gives a nonzero \(\xi\in e\Lambda_\C\) with zero period germ, contrary to Lemma~\ref{periodcomponents}. Thus \(W_r=0\) for some \(r\leq\rk\omega\).

For \(i<r\) choose a \(K\)-linear map \(r_i:\mathcal V\otimes\Omega^1_{K/\C}\to W_i\) killing \(W_i\)-valued forms and inducing a left inverse of the injection \(W_i/W_{i+1}\hookrightarrow(\mathcal V/W_i)\otimes\Omega^1_{K/\C}\). Write \(r_i\) also for \(r_i\otimes 1_{\calM}\). Since \(r_i\) kills the term coming from the connection on \(\calM\), we have
\[
r_i\nabla_{\calM}s\equiv s\pmod{W_{i+1}\otimes\calM}\qquad(s\in W_i\otimes\calM).
\]
For a meromorphic form \(\eta\) with values in \(\mathcal V\otimes\calM\) put
\[
\eta_0=\eta,\qquad \eta_{i+1}=\eta_i-\nabla_{\calM}(r_i\eta_i),\qquad
\mathfrak R_{\calM}\eta=\sum_{i=0}^{r-1}r_i\eta_i.
\]
If \(\eta=\nabla_{\calM}s_0\) with \(s_0\in\omega\otimes\calM\), put \(s_{i+1}=s_i-r_i\eta_i\). By induction \(s_i\in W_i\otimes\calM\) and \(\eta_i=\nabla_{\calM}s_i\). Thus \(\mathfrak R_{\calM}\eta=s_0-s_r=s_0\). The recursion commutes with horizontal inclusions since the \(r_i\) are independent of the twist and the inclusions preserve the connections. Let \(E\) be an effective divisor bounding the poles of the \(r_i\) on regular logarithmic forms. Outside its support the recursion preserves regularity. At points of \(S\) logarithmic differentiation preserves pole bounds and elsewhere it increases pole orders by at most one. Since \(\mathfrak D_{\calM}\eta=\eta_r\), we may take \(D^*=r(E+E_{\rm red})\).
\end{proof}

Fix the operators of Lemma~\ref{operator}, omitting the subscript for the trivial twist \((\OO_B,d)\). Since \(q\) is \'etale over \(U\), we may pull \(\mathfrak R\) and \(\mathfrak D\) back to \(V\) and put
\begin{equation}\label{manin-differential}
w_P=e\widetilde\ell_P-\mathfrak R\bigl(e\,\dlog_{\mathcal E}(x)\bigr),\qquad
\Theta_e(P)=\nabla w_P=\mathfrak D\bigl(e\,\dlog_{\mathcal E}(x)\bigr).
\end{equation}
By construction \(w_P\) is independent of \(x\) and changes by \(eh\) when \(\ell_P\) changes by the period \(\pi h\). Since \(eh\) is horizontal, \(\Theta_e(P)\) is single-valued. Its expression in terms of \(\dlog_{\mathcal E}(x)\) gives a meromorphic extension to \(Y\) and, since \(\mathfrak D\) kills \(\nabla\omega\), it depends only on \(\mathfrak M(P)\). The map \(\Theta_e\) is additive and commutes with the deck transformations since \(\mathfrak R\) is defined on \(B\). By functoriality of the logarithm we have \(\Theta_e=\Theta_e\circ e\) after extension of scalars to \(\C\).

It remains to recover the periods \(\Xi^\delta_\beta(P)\) from \(\Theta_e(P)\). Since \(\ell_P^\delta\) is a logarithm of \([\mu]P\), we consider the primitives of \(\mu\Theta_e(P)\) at \(v\), i.e.\ the meromorphic germs \(w_0\) of \(q^*\mathcal V\) satisfying \(\nabla w_0=\mu\Theta_e(P)\). Each differs from \(\mu w_P\) by a horizontal section and hence admits meromorphic continuation along every path in \(V\). As in Lemma~\ref{reference}(ii), we require the primitive to be \emph{\(\delta\)-invariant}, i.e.\ unchanged under analytic continuation along the lift of \(\delta\) starting at \(v\).

\begin{prop}\label{manin-periods}
Let \(P\in A_1(L)\). The following assertions hold.
\begin{enumerate}
\item There exists a unique \(\delta\)-invariant primitive \(w_P^\delta\) of \(\mu\Theta_e(P)\) at \(v\). Its variations are given by
\[
\beta\cdot w_P^\delta-w_P^\delta=e\Xi^\delta_\beta(P)\qquad(\beta\in G').
\]
\item For every primitive \(w_0\) of \(\mu\Theta_e(P)\) at \(v\) we have
\[
\{\eta\cdot w_0-w_0:\eta\in\Delta_V\}=\mu eM^{\rel}_{P,V}.
\]
In particular, \(\Theta_e(P)\) determines \(M^{\rel}_{P,V}\) and \(N^\delta_P\) as subgroups of \(\Lambda\).
\item The kernel of \(\Theta_e\) is \(A_1(L)_{\tor}\) and its \(\C\)-linear extension is injective on \(eA_1(L)_\C\).
\end{enumerate}
\end{prop}

\begin{proof}
Applying \eqref{manin-differential} to the normalized logarithm \(\ell_P^\delta\) of \([\mu]P\) gives a \(\delta\)-invariant primitive \(w_P^\delta\) of \(\mu\Theta_e(P)\) with variations \(e\Xi^\delta_\beta(P)\) for \(\beta\in G'\). Any two primitives differ by a horizontal germ \(a\in e\Lambda_\C\). If both are \(\delta\)-invariant, then \(\rho(\delta)a=a\), whence \(a=0\) by Lemma~\ref{reference}(i). This proves (i).

Since \(\Delta_V\) acts trivially on horizontal sections, the variation along any \(\eta\in\Delta_V\) is independent of the primitive. Computing it for \(w_P^\delta\) we obtain
\[
\eta\cdot w_0-w_0=\eta\cdot w_P^\delta-w_P^\delta=\mu e\,c_P(\eta),
\]
since \(\ell_P^\delta\) is a logarithm of \([\mu]P\). This gives the equality in (ii) as \(M^{\rel}_{P,V}=c_P(\Delta_V)\). By Lemma~\ref{periodcomponents} the projection \(e\) is injective on \(\Lambda\). Thus \(\Theta_e(P)\) determines \(M^{\rel}_{P,V}\) and, by (i) applied to the conjugates of \(\delta\) in Definition~\ref{normalized}, also \(N^\delta_P\). If \(\Theta_e(P)=0\), then \(w_P^\delta=0\) by uniqueness. Thus \(N^\delta_P=0\) and \(P\) is torsion by Proposition~\ref{density}. The converse follows by additivity.

By the same proposition the evaluations \(\Xi^\delta_\beta\) separate the points of \(A_1(L)_\Q\). Since this space is finite-dimensional, finitely many suffice and their \(\C\)-linear extensions still have trivial common kernel. By uniqueness of the normalized logarithm these evaluations commute with \(e\). Let \(z\in eA_1(L)_\C\) satisfy \(\Theta_e(z)=0\). Extending (i) by linearity, we obtain a horizontal germ \(w_z^\delta\) fixed by \(\delta\), hence zero. Thus \(\Xi^\delta_\beta(z)=e\Xi^\delta_\beta(z)=0\) for every \(\beta\in G'\), whence \(z=0\).
\end{proof}

To pass to cohomology we retain the differences of the local lifts together with their logarithmic derivatives. For local lifts \(x_i\) of \(P\) to \(q^*\mathcal E\) put \(h_{ij}=x_j-x_i\) and \(\theta_i=\dlog_{\mathcal E}(x_i)\). Then
\[
\Theta_e(P)=\mathfrak D(e\theta_i),\qquad \theta_j-\theta_i=\nabla h_{ij}.
\]
The equality \(\theta_i=\nabla\widetilde\ell_i\) shows that the algebraic differential \(\theta_i\) is regular wherever \(x_i\) is regular. Thus the pair \((h,\theta)\) defines a class
\[
[(h,\theta)]\in\mathbb H^1\bigl(V,[q^*\omega_{A_1}\xrightarrow{\nabla}q^*\mathcal V_{A_1}\otimes\Omega^1_V]\bigr),
\]
where \(\mathbb H^1\) denotes the first hypercohomology. Here and below two-term complexes are placed in degrees zero and one. The class is independent of the lifts since replacing \(x_i\) by \(x_i+u_i\), with \(u_i\) a local section of \(q^*\omega_{A_1}\), adds to \((h,\theta)\) the coboundary \((\partial u,\nabla u)\), where \((\partial u)_{ij}=u_j-u_i\).

We can see the periods in this class directly. On simply connected open sets choose logarithms \(\widetilde\ell_i\) of \(x_i\). Since \(x_j-x_i=h_{ij}\), there are horizontal periods \(\lambda_{ij}\) such that
\begin{equation}\label{eq:period-class}
\widetilde\ell_j-\widetilde\ell_i=h_{ij}+\lambda_{ij},\qquad \nabla\widetilde\ell_i=\theta_i.
\end{equation}
In the full analytic de Rham complex, obtained by replacing \(q^*\omega_{A_1}\) by \(q^*\mathcal V_{A_1}\) in degree zero, subtracting the coboundary of \((\widetilde\ell_i)\) gives \((-\lambda,0)\). The images of the \(\lambda_{ij}\) under \(\pi\) are precisely the differences of the local abelian logarithms of \(P\).

Suppose now that \(P\) and a period evaluation detect \(\chi\). We claim that the \(e_\chi e\)-component of this class in the full complex is nonzero. Indeed, by the analytic de Rham lemma and \eqref{eq:period-class} its image in the cohomology of the local system is represented, up to sign, by the logarithmic monodromy cocycle. The class is additive in \(P\) and functorial for deck transformations and endomorphisms. Thus applying \(e_\chi e\) to the class amounts to taking the same linear combination of the classes of the corresponding sections.

If the projected class vanished, the cocycle for \(e_\chi eP\) would be a coboundary. Multiplying by \(\mu\) and normalizing each logarithm at \(\delta\) would give a coboundary vanishing at \(\delta\). Since \(1-\rho(\delta)\) is invertible, this coboundary would vanish identically. In particular \(e\Xi^\delta_\beta(e_\chi P)=0\) for every \(\beta\in G'\), contrary to detection.

%% file: 04-frobenius.tex
\section{Bounds on the orders of active characters}\label{sec:frob}

We prove Propositions~\ref{polylog} and~\ref{eigenline-lower}, which give upper and lower bounds for \(m_0=\ord_{\Pic(U)}(\LL_\chi|_U)\) in terms of the order \(N\geq3\) of an active character \(\chi\). Throughout this section we work with one nonzero factor of \eqref{eq:trace-isogeny} at a time, writing \(A\) for that factor and \(g\) for its dimension. Thus \(A=A_1\) in the case of zero geometric trace and \(A=(A_0)_K\) in the constant case. All characters refer to the base of the chosen factor.

Let \(\chi\) be a character of \(\Pi\) of order \(N>1\). When \(\chi\) is detected by the periods, we shall construct on \(B\), after reduction modulo a suitable prime \(p\nmid N\), nonzero cohomology classes with coefficients in the successive eigenlines
\[
    \LL_\chi,\quad\LL_{p\chi},\quad\LL_{p^2\chi},\quad\ldots.
\]
At each step we solve a linear equation whose allowed poles are determined by the local weights. The classes are character components of a single class on \(Y_\chi\). Compatibility with Frobenius will give a solution at every step. We shall show that in every block of \(g+1\) consecutive good steps at least one of the associated differentials is nonzero (Proposition~\ref{frobenius-orbits}).

For the upper bound we shall vary the initial eigenline, keeping the first divisors of allowed poles fixed. For the lower bound we shall keep the initial eigenline fixed and vary the allowed poles. In both arguments we use Proposition~\ref{primmode} to replace \(\chi\) by a primitive multiple without changing either \(N\) or \(m_0\).

\subsection{The Frobenius step on the base}\label{sec:relative-step}\label{steps-on-base}

Let \(q_\chi:Y_\chi\to B\) be the cyclic cover associated with a character \(\chi\) of \(\Pi\) of order \(N>1\). For a prime \(p\nmid N\) recall from \S\ref{prim} the inclusion \(\LL_\chi^p\hookrightarrow\LL_{p\chi}\) given by multiplication. We shall determine when a class with coefficients in \(\LL_\chi\) gives rise by Frobenius to one with coefficients in \(\LL_{p\chi}\).

For a reduced divisor \(D\leq S\) denote by \(\mathcal K_D=\Omega^1_B(\log D)\) the sheaf of logarithmic differentials along \(D\). For both factors we use an exact sequence of vector bundles on \(B\) with a logarithmic connection on the middle term
\[
0\longrightarrow\omega\longrightarrow\mathcal V\xrightarrow{\pi}Q\longrightarrow0,\qquad \nabla:\mathcal V\longrightarrow\mathcal V\otimes\mathcal K_D.
\]
By the Leibniz rule \(\kappa=\pi\nabla|_\omega\) is \(\OO_B\)-linear. For \(A_1\) we take \(D=S\) and the summand of the Hodge sequence \eqref{eq:hodge-sequence} given by the projector \(e\) of Lemma~\ref{periodcomponents}, with the induced Gauss--Manin connection. For \(A_0\) let \(D\) be the reduced branch divisor of \(q_\chi\), possibly empty. We use a constant sequence, i.e.\ an exact sequence of vector spaces tensored with \(\OO_B\), with \(\nabla=d\) and \(\kappa=0\).

Let \(\calM\) be a line bundle on \(B\) with logarithmic connection along \(D\) and denote by \(\nabla_{\calM}\) the tensor product connection on \(\mathcal V\otimes\calM\). The filtration \(0\subseteq\omega\subseteq\mathcal V\) induces a filtration on the full logarithmic de Rham complex of \(\mathcal V\otimes\calM\), placed in degrees zero and one. Its first step \(\operatorname{Fil}^1\) is obtained by restricting \(\nabla_{\calM}\) to \(\omega\otimes\calM\). We call an element of its first hypercohomology a \emph{filtered class} with coefficients in \(\calM\) and write
\[
\varepsilon=[(h,\theta)]\in\mathbb H^1\bigl(B,[\omega\otimes\calM\xrightarrow{\nabla_{\calM}}\mathcal V\otimes\mathcal K_D\otimes\calM]\bigr).
\]
Since \(\operatorname{Fil}^2\) consists of \(\omega\otimes\mathcal K_D\otimes\calM\) in degree one, passing to \(\operatorname{gr}^1=\operatorname{Fil}^1/\operatorname{Fil}^2\) amounts to projecting the second entry to \(Q\). The induced differential is \(\kappa\otimes 1\), since \(\pi\) kills the term coming from the connection on \(\calM\). A \emph{graded class} with coefficients in \(\calM\) is an element
\[
\xi=[(h,t)]\in\R(\calM):=\mathbb H^1\bigl(B,[\omega\otimes\calM\xrightarrow{\kappa\otimes 1}Q\otimes\mathcal K_D\otimes\calM]\bigr).
\]
Since \(\kappa\) is \(\OO_B\)-linear, this definition requires no choice of connection on \(\calM\). The \emph{graded image} of \(\varepsilon\) is the class \(\operatorname{gr}\varepsilon=[(h,\pi\theta)]\).

On an affine covering we represent \(\varepsilon\) by a \v Cech cocycle \(h\) in the first term and local differentials \(\theta_i\) in the second satisfying \(\theta_j-\theta_i=\nabla_{\calM}h_{ij}\). Changing the representative adds a coboundary \((\partial u,\nabla_{\calM}u)\), where \((\partial u)_{ij}=u_j-u_i\). For a graded class we replace \(\nabla_{\calM}\) by \(\kappa\otimes1\).

To compare eigenlines at different abelian levels we shall need a single reduction of the marked curve \((B,S)\). We use the point \(b_*\in U(k_0)\) fixed in \S\ref{prim} to rigidify line bundles. We enlarge \(k_0\) if necessary so that all the fixed algebraic data are defined over it. Let \(\Sigma_0\) be a finite set containing the primes excluded in \S\S\ref{app:reduction}--\ref{app:hodge}. Its choice and all subsequent enlargements are independent of the abelian level.

For \(A_1\) take \(\mu,D_0\) as in Lemmas~\ref{reference} and~\ref{periodcomponents}. Include in \(\Sigma_0\) the primes dividing \(\mu\) or a denominator of \(e\) and take \(D^*\) as in Lemma~\ref{app:operator}. For \(A_0\) put \(D^*=0\) and \(D_0=\Q\).

\begin{defn}\label{admissible-prime}
We call a prime \(p\geq\max(5,g+2)\) \emph{admissible} if \(p\notin\Sigma_0\), \(p>\deg D^*\) and \(p\) splits completely in \(D_0\).
\end{defn}

Fix an admissible prime \(p\nmid N\) and put \(k=\overline{\F}_p\). To lift the marked curve modulo \(p^2\) we shall work over the ring \(W=W(k)\) of \(p\)-typical Witt vectors of \(k\), i.e.\ the complete discrete valuation ring of characteristic zero with uniformizer \(p\) and residue field \(k\). The Frobenius \(a\mapsto a^p\) of \(k\) lifts uniquely to an automorphism of \(W\), called the \emph{Witt Frobenius} \cite[Corollary~1.3.23 and Remark~1.3.24, p.~510]{Ill79}. Put \(F=\operatorname{Frac}W\).

Choose \(k_0\hookrightarrow F\) and \(\C\simeq\overline F\) over \(k_0\) as in Lemma~\ref{simultaneous-reduction}. All cyclic covers of degree prime to \(p\) unramified over \(U\) extend, together with their deck transformations, to the same model of \(B\) over \(W\). We retain the notation on the special fibres and identify roots of unity of order prime to \(p\) with their reductions. The eigenlines extend over \(W\) and retain their local weights upon reduction modulo \(p\).

We shall first pass from a graded class with coefficients in a line bundle \(\calM\) on \(B_k\) to a class in the full logarithmic de Rham complex with coefficients in \(\calM^p\). We give \(\calM^p\) the canonical connection for which \(p\)-th powers of local sections of \(\calM\) are horizontal.

Let \(Z\) be smooth and projective over \(W\) of relative dimension less than \(p\) and \(T\) a relative normal crossings divisor. We use the first two summands of the logarithmic Deligne--Illusie splitting for the lift modulo \(p^2\) \cite[Theorem~2.1 and \S4.2.3]{DI}. With coefficients in a line bundle \(\mathcal L\) on \(Z_k\) the projection formula gives
\[
\mathrm{DI}^{\log}_j:H^{a-j}(Z_k,\Omega^j_{Z_k}(\log T_k)\otimes\mathcal L) \longrightarrow H^a_{\rm dR}(Z_k,\log T_k\,;\,\mathcal L^p) \qquad(j=0,1).
\]
We take \(a=1\) for curves and abelian varieties and \(a=2\) for the surfaces of \S\ref{app:surface}, omitting the superscript when \(T=0\). Pulling back first by Frobenius on \(k\) makes these maps \(p\)-semilinear, i.e.\ additive with scalars acting by \(\lambda\mapsto\lambda^p\).

To combine the two summands for \(A_0\), write the constant sequence as the dual of \(0\to P_k\to V_0\to U_0\to0\) tensored with \(\OO_B\), where \(P_k=H^0(A_{0,k},\Omega^1_{A_{0,k}})\) and \(\dim V_0\leq2g\). Fix a \(p\)-semilinear isomorphism \(J_F:P_k\oplus U_0\to V_0\). We shall specify \(V_0\) and \(J_F\) when we construct the classes arising from a morphism to \(A_0\).

\begin{prop}\label{prop:psi}
For every line bundle \(\calM\) on \(B_k\) the Deligne--Illusie splitting gives a \(p\)-semilinear map
\[
\Psi_{\calM}:\R(\calM)\longrightarrow \mathbb H^1\bigl(B,[\mathcal V\otimes\calM^p \xrightarrow{\nabla_{\calM^p}} \mathcal V\otimes\mathcal K_D\otimes\calM^p]\bigr), \qquad [(h,t)]\longmapsto[(\beta,\gamma)].
\]
The map is functorial in \(\calM\), with a morphism acting on the target by its \(p\)-th tensor power. In families over a \(k\)-algebra \(R\) the construction commutes with change of base and takes \(a\xi\) to \(a^p\Psi_{\calM}(\xi)\) for \(a\in R\).
\end{prop}

\begin{proof}
For \(A_0\) we have \(\kappa=0\). Thus a graded class is a pair
\[
h:U_0\to H^1(B,\calM),\qquad t:P_k\to H^0(B,\mathcal K_D\otimes\calM).
\]
The target identifies with the space of linear maps from \(V_0\) to the first logarithmic de Rham cohomology of \(\calM^p\). For \(v\in P_k\) and \(w\in U_0\) put
\begin{equation}\label{relative-frobenius}
\Psi_{\calM}(h,t)(J_F(v,w))=\mathrm{DI}^{\log}_1(t(v))+\mathrm{DI}^{\log}_0(h(w)).
\end{equation}
This is linear in \(J_F(v,w)\) and \(p\)-semilinear in \((h,t)\).

For \(A_1\) let \(f:X\to B\) be the semistable family of \S\ref{prim}, extended over \(W\) as in \S\ref{app:reduction}, and put \(\Delta=(f^{-1}S)_{\rm red}\). By Lemma~\ref{surface-comparison} we may apply \(\mathrm{DI}^{\log}_1\) for \((X,\Delta)\) with coefficients in \(f^*\calM\) to pass from the graded to the full group for the Hodge sequence of \(f\). Indeed these groups identify with the classes in degree two restricting to zero on the section and on the fibres over \(U\), and the splitting preserves both conditions. We restrict the source to the summand given by \(e\) and project the target onto it.

Functoriality follows from the projection formula. In a family take differentials relative to \(R\) and pull back the graded class and its coefficients by Frobenius on \(R\). The splitting for the relative Frobenius is obtained by base change from \(k\). The composite is absolute Frobenius, so the coefficient line becomes \(\calM^p\) and scalars in \(R\) act by their \(p\)-th powers. In \eqref{relative-frobenius} use the linearization \((P_k\oplus U_0)^{(p)}\simeq V_0\) of \(J_F\).
\end{proof}

To repeat the construction we need a new graded class. If \(\Psi_{\calM}(\xi)=[(\beta,\gamma)]\), projecting \(\gamma\) to \(Q\) does not suffice, since \(\beta\) need not take values in \(\omega\otimes\calM^p\). We shall therefore look for a \emph{filtered lift}, i.e.\ a preimage under the map induced by the inclusion of \(\operatorname{Fil}^1\) in the full complex. We use the same notation for a filtered class and its image.

For a primitive multiple \(\chi_0\) of \(\chi\) put \(\chi_i=p^i\chi_0\) and \(\calM_i=\LL_{\chi_i}\) for \(i\geq0\). Since \(p\nmid N\), all the \(\chi_i\) have the same cyclic cover \(q:Y=Y_\chi\to B\). Put \(D_Y=(q^{-1}D)_{\rm red}\). As \(q^*\dlog t=b\,\dlog z\) for \(t=z^b\), we have \(q^*\mathcal K_D=\Omega_Y^1(\log D_Y)\). For each character \(\psi\) of the cover differentiation on \(Y\) induces a logarithmic connection on \(\LL_\psi\).

For \(\xi_i\in\R(\calM_i)\) the class \(\Psi_{\calM_i}(\xi_i)\) has coefficients in \(\calM_i^p\). To pass to \(\calM_{i+1}\) we use the multiplication map, which by \eqref{eq:weights} takes the form
\begin{equation}\label{step-divisors}
\iota_i:\calM_i^p\hookrightarrow\calM_{i+1}=\calM_i^p(C_i),\qquad C_i=\sum_{s\in S}\lfloor p\,r_s(\chi_i)\rfloor[s].
\end{equation}
Since \(d(f^p)=0\), the inclusion \(\iota_i\) is horizontal for the connection induced by differentiation on \(Y\). By Definition~\ref{local-weights} we have \(r_s(\chi_i)=\{p^i r_s(\chi_0)\}\). Thus the coefficient of \([s]\) in \(C_i\) is the \((i+1)\)-st digit of \(r_s(\chi_0)\) in base \(p\).

More generally, fix \(\xi\in\R(\calM)\) and a representative \((\beta,\gamma)\) of \(\Psi_{\calM}(\xi)\). We shall vary the divisor of allowed poles \(0\leq C\leq(p-1)D\) and put \(c_s=\ord_s C\) for every \(s\in B\). Give \(\calM'=\calM^p(C)\) the logarithmic connection extending the canonical one on \(\calM^p\). Let \(z\) be a local parameter at \(s\) and \(f\) a local frame of \(\calM\). Since \(f^p\) is horizontal, the connection form in the frame \(z^{-c_s}f^p\) is \(-c_s\,\dlog z\), whence the residue \(-c_s\).

The image of \([(\beta,\gamma)]\) with coefficients in \(\calM'\) admits a filtered lift precisely when we can make \(\beta\) take values in \(\omega\otimes\calM'\) by subtracting a coboundary. Equivalently, we have to solve
\begin{equation}\label{eq:lift}
\partial b=\pi\beta\qquad\text{in }Q\otimes\calM^p(C).
\end{equation}
For \(C=C_i\) the digits in \eqref{step-divisors} give precisely the orders of the poles we may allow in a solution. Since changing the representative adds a coboundary to \(\pi\beta\), we may define the \emph{obstruction map} as the composite
\[
\operatorname{ob}_C:\R(\calM) \xrightarrow{\ \xi\mapsto[\pi\beta]\ }H^1(B,Q\otimes\calM^p) \longrightarrow H^1(B,Q\otimes\calM').
\]
The equation admits a solution precisely when \(\pi\beta\) becomes a coboundary in \(Q\otimes\calM'\), i.e.\ when \(\operatorname{ob}_C(\xi)=0\). For fixed \(\beta\) any two solutions differ by a global section of \(Q\otimes\calM'\). Since the quotient of the full complex by \(\operatorname{Fil}^1\) is \(Q\otimes\calM'\) in degree zero, the vanishing of \(H^0(B,Q\otimes\calM')\) also ensures uniqueness of the filtered lift.

\begin{defn}\label{frobenius-step}
Assume \(H^0(B,Q\otimes\calM')=0\). The \emph{Frobenius step} associated with \(C\) is the map
\[
\Phi_C:\ker\operatorname{ob}_C\longrightarrow\R(\calM'),\qquad \xi\longmapsto\operatorname{gr}\varepsilon',
\]
where \(\varepsilon'\) is the unique filtered lift of the image of \(\Psi_{\calM}(\xi)\) under the inclusion \(\calM^p\hookrightarrow\calM'\).
\end{defn}

Explicitly, let \(b\) be the solution of \eqref{eq:lift} in \(Q\otimes\calM'\) and lift it to a cochain \(\widetilde b\) with values in \(\mathcal V\otimes\calM'\). Then \(\varepsilon'=[(h',\theta')]\), where
\begin{equation}\label{eq:step}
h'=\beta-\partial\widetilde b,\qquad \theta'=\gamma-\nabla_{\calM'}\widetilde b,\qquad \Phi_C(\xi)=[(h',\pi\theta')].
\end{equation}
By Proposition~\ref{prop:psi} the obstruction map is \(p\)-semilinear. Its kernel is therefore a subspace of \(\R(\calM)\). Since the filtered lift is unique and taking the graded image is linear, \(\Phi_C\) is also \(p\)-semilinear.

For \(A_0\) the projection \(\pi\) is restriction to \(P_k\). Denoting also by \(\nabla_{\calM'}\) the induced connection on \(Q\otimes\calM'\), we may write \eqref{eq:lift} and \eqref{eq:step} as
\begin{equation}\label{constant-step}
\partial b=\beta|_{P_k},\qquad \operatorname{gr}\varepsilon'=(z,\gamma|_{P_k}-\nabla_{\calM'}b),
\end{equation}
where \(z:U_0\to H^1(B,\calM')\) is induced by \([\beta]\). We may compute \(z\) by restricting \(\beta\) to any complement of \(P_k\) in \(V_0\).

To compare solutions for different divisors \(C\) we shall associate with \(\varepsilon'\) a meromorphic differential on \(B\). For \(A_0\) we can take the second entry in \eqref{constant-step}. For \(A_1\) we use the operator \(\mathfrak D_{\calM'}=1-\nabla_{\calM'}\mathfrak R_{\calM'}\) of Lemma~\ref{app:operator}, which kills the covariant derivatives of sections of \(\omega\otimes\calM'\). Put
\begin{equation}\label{manin-data}
\Theta_C(\xi)=\begin{cases}
\mathfrak D_{\calM'}\theta'_j & \text{for }A_1,\\
\pi\theta'_j & \text{for }A_0.
\end{cases}
\end{equation}
For \(A_1\) the additional poles introduced by the operator are bounded by \(D^*\). Recall that \(D^*=0\) for \(A_0\).

\begin{defn}\label{good-step}
We call the Frobenius step \(\Phi_C\) \emph{good} if \(\ord_s(C+D^*)<p\) for every \(s\in S\).
\end{defn}

We now bound the poles of \(\Theta_C(\xi)\) and show that for \(A_1\) it recovers the filtered lift at every good step.

\begin{lem}\label{detect}
Let \(\xi\) belong to the domain of \(\Phi_C\).
\begin{enumerate}
\item The differential \(\Theta_C(\xi)\) is well defined. In the two cases of \eqref{manin-data} we may fix embeddings
\[
\mathcal V\otimes\mathcal K_S(D^*)\hookrightarrow\calH_B^{\oplus n}, \qquad Q\otimes\mathcal K_D\hookrightarrow\calH_B^{\oplus n},
\]
respectively, for a line bundle \(\calH_B\) of degree bounded independently of \(p\) and the cover. Thus the components of \(\Theta_C(\xi)\) are sections of \(\calH_B\otimes\calM'\).
\item For \(A_1\), if the step is good, then \(\Theta_C(\xi)\) determines the filtered lift \(\varepsilon'\). In particular,
\[
\Phi_C(\xi)\ne0\quad\Longrightarrow\quad\Theta_C(\xi)\ne0.
\]
\end{enumerate}
\end{lem}

\begin{proof}
(i) On overlaps and under a change of representative the local differentials \(\theta'_j\) differ by terms of the form \(\nabla_{\calM'}s\), with \(s\) a local section of \(\omega\otimes\calM'\). These are killed by \(\mathfrak D_{\calM'}\) for \(A_1\) by Lemma~\ref{app:operator} and by \(\pi\) for \(A_0\) since \(\kappa=0\). Thus \(\Theta_C(\xi)\) is well defined.

For \(A_1\) choose \(\calH_B\) sufficiently ample before reduction so that \((\mathcal V\otimes\mathcal K_S(D^*))^\vee\otimes\calH_B\) is generated by \(n\) global sections. Dualizing and tensoring by \(\calH_B\) gives the first embedding. It persists after reduction on enlarging \(\Sigma_0\). For \(A_0\) we may take \(\calH_B=\mathcal K_D\) since \(Q\) is constant and \(D\leq S\). Tensoring the embeddings by \(\calM'\) gives the assertion.

(ii) By linearity in the filtered lift it suffices to show that \(\Theta_C(\xi)=0\) implies \(\varepsilon'=0\). Put \(u_j=\mathfrak R_{\calM'}\theta'_j\). By Lemma~\ref{app:operator} and the vanishing of \(\Theta_C(\xi)\) we have
\[
u_j-u_i=h'_{ij},\qquad \nabla_{\calM'}u_j=\theta'_j.
\]
Suppose that \(u_j\) has a pole of order \(a>0\) at \(s\) with leading coefficient \(w\). Comparing the coefficients of \(z^{-a}\dlog z\) in the second equality gives
\[
(\operatorname{Res}_s\nabla)w=(a+c_s)w,
\]
since the residue of the connection on \(\calM'\) is \(-c_s\). Off \(S\) we take both residues to be zero. By Lemma~\ref{app:operator} we have \(a\leq\ord_s D^*\). Since the step is good and \(p>\deg D^*\), we obtain \(0<a+c_s<p\), contrary to the nilpotence of \(\operatorname{Res}_s\nabla\). Thus the \(u_j\) are regular and \((h',\theta')\) is a filtered coboundary.
\end{proof}

We now return to the eigenlines \(\calM_i=\LL_{\chi_i}\) and the divisors \(C_i\) of \eqref{step-divisors}. To solve \eqref{eq:lift} at every step it will suffice to find a single filtered class on \(Y\). Its \(\chi_{i+1}\)-component will give the filtered lift needed to pass from \(\chi_i\) to \(\chi_{i+1}\).

Recall that \(q^*\mathcal K_D=\Omega_Y^1(\log D_Y)\). Thus for every vector bundle \(\mathcal F\) on \(B\) and every character \(\psi\) of the cover the projection formula gives
\[
\bigl(q_*(q^*\mathcal F\otimes\Omega_Y^1(\log D_Y))\bigr)_\psi=\mathcal F\otimes\mathcal K_D\otimes\LL_\psi.
\]
Since the connection on \(\LL_\psi\) is induced by differentiation on \(Y\), we may identify the \(\psi\)-component of each of the three complexes on \(Y\), after direct image, with the corresponding complex on \(B\) with coefficients in \(\LL_\psi\).

Denote by \(\Psi^Y\) the map of Proposition~\ref{prop:psi} for the pullback sequence on \(Y\), with trivial coefficient line and logarithmic poles along \(D_Y\). For \(A_1\) we use the resolution \(f_Y:X_Y\to Y\) of \(X\times_B Y\) described in \S\ref{app:surface}. Put
\[
H=\{\chi_i:i\geq0\},\qquad e_H=\sum_{\psi\in H}e_\psi,
\]
where \(e_\psi\) is the character projector given by \eqref{eq:character-projector}.

\begin{lem}\label{frobenius-components}
Let \(\varepsilon\) be a filtered class on \(Y\) such that \(e_H\operatorname{gr}\varepsilon\ne0\) and
\[
\Psi^Y(\operatorname{gr}\varepsilon)=\varepsilon
\]
in the first hypercohomology of the full complex. Then the classes \(\xi_i=e_{\chi_i}\operatorname{gr}\varepsilon\in\R(\calM_i)\) are nonzero and
\[
\Phi_{C_i}(\xi_i)=\xi_{i+1}\qquad(i\geq0).
\]
\end{lem}

\begin{proof}
Let \(\lambda_i:q^*\calM_i\to\OO_Y\) be adjoint to the inclusion \(\calM_i\subset q_*\OO_Y\). Pullback followed by \(\lambda_i\) gives the above identification with the \(\chi_i\)-component. Since \(\iota_i\) is given by multiplication of functions on \(Y\), we have
\[
\lambda_i^{\otimes p}=\lambda_{i+1}\circ q^*\iota_i.
\]
Thus, by functoriality of the splitting for \(Y\to B\) and \(X_Y\to X\) (see the proof of Lemma~\ref{surface-comparison}), the image of \(\Psi_{\calM_i}(\xi_i)\) under \(\iota_i\) corresponds to \(\Psi^Y(e_{\chi_i}\operatorname{gr}\varepsilon)\). Now \(\Psi^Y\) commutes with the deck transformations and is \(p\)-semilinear. Hence \(\Psi^Y e_\psi=e_{p\psi}\Psi^Y\), so that
\[
(\iota_i)_*\Psi_{\calM_i}(\xi_i)=e_{\chi_{i+1}}\Psi^Y(\operatorname{gr}\varepsilon)=e_{\chi_{i+1}}\varepsilon.
\]
In particular \(e_{\chi_{i+1}}\varepsilon\) is a filtered lift.

For \(A_1\) we have \(H^0(B,Q\otimes\calM_{i+1})=0\) by Lemma~\ref{hodge-sections}, since \(-|S|\leq\deg\calM_{i+1}\leq0\) by \eqref{eq:weights}. For \(A_0\) the bundle \(Q\) is constant and \(H^0(B,\calM_{i+1})=H^0(Y,\OO_Y)_{\chi_{i+1}}=0\) since \(\chi_{i+1}\) is nontrivial. The lift is therefore unique. Taking its graded image gives \(\Phi_{C_i}(\xi_i)=\xi_{i+1}\).

Since \(p\nmid N\), the characters \(\chi_i\) form a cycle. If one \(\xi_i\) vanished, so would all the others, contrary to \(e_H\operatorname{gr}\varepsilon\ne0\).
\end{proof}

A nonzero class in characteristic zero may vanish upon reduction. We shall divide by a power of \(p\) before reducing. To retain compatibility with Frobenius we do this on the whole orbit \(H\). Indeed, the coefficients of \(e_\psi\) are \(N\)-th roots of unity divided by \(N\), hence belong to \(W\). The Witt Frobenius sends \(e_\psi\) to \(e_{p\psi}\), so \(e_H\) has coefficients in \(\Z_p\) and commutes with crystalline Frobenius.

For \(A_1\) we shall apply crystalline Frobenius to a Chern class in ordinary cohomology. We need its image to remain nonzero after allowing logarithmic poles. Put \(\Delta_Y=(f_Y^{-1}q^{-1}S)_{\rm red}\) and let
\[
j_W:H_X=H^2_{\rm dR}(X_Y/W)\longrightarrow H_{\rm log}=H^2_{\rm dR}(X_Y/W,\log\Delta_Y)
\]
be the map allowing these poles. Write \(j_F,j_k\) for the corresponding maps on the two fibres, also on the graded complexes, and \(\phi\) for crystalline Frobenius on \(H_X\). By Lemma~\ref{integral-cohomology} we may apply \eqref{eq:HW} to \(X_Y\). Thus for \(z\in\operatorname{Fil}^1H_X\) we have \(\phi z\in pH_X\) and \(\overline{\phi z/p}=\mathrm{DI}_1(\operatorname{gr}^1\bar z)\). Since \(j_W\) kills the classes of the boundary components, we shall divide in the image \(j_W(e_H H_X)\).

\begin{lem}\label{primitive-lift}
Let \(z_0\in e_H\operatorname{Fil}^1H_X[1/p]\) satisfy \(\phi z_0=pz_0\) and \(j_F(z_0)\ne0\). There exist \(a\in\Z\) and \(z\in e_H\operatorname{Fil}^1H_X\) with \(j_W(z)=p^a j_F(z_0)\) in \(e_H H_{\rm log}[1/p]\) and
\[
\mathrm{DI}^{\log}_1\bigl(j_k(\operatorname{gr}^1\bar z)\bigr)=j_k(\bar z)\ne0.
\]
\end{lem}

\begin{proof}
For \(R=W,F,k\) the kernel of \(j_R\) is spanned by the Chern classes of the boundary components \(Z\). Indeed, the quotient of the logarithmic by the ordinary complex starts in degree one with \(\bigoplus_Z\OO_Z\) by residues. Its first hypercohomology therefore injects into \(\bigoplus_Z H^0(Z,\OO_Z)=\bigoplus_Z R\). For a local equation \(g_Z=0\) of \(Z\) the forms \(\dlog g_Z\) agree modulo regular forms and represent \(1_Z\). The connecting map sends \(1_Z\) to \(c_1(Z)\) up to sign.

Put \(\mathcal I=j_W(e_H H_X)\). By Lemma~\ref{integral-cohomology} the group \(e_H H_{\rm log}\) is torsion-free, so \(\mathcal I\) is a lattice in \(j_F(e_H H_X[1/p])\). Choose \(a\in\Z\) and \(z\in e_H H_X\) such that
\[
j_W(z)=p^a j_F(z_0)\in\mathcal I\setminus p\mathcal I.
\]
Since each boundary component lifts over \(W\) by \S\ref{app:surface}, reduction maps \(\ker j_W\) onto \(\ker j_k\). If \(j_k(\bar z)=0\), we could lift \(\bar z\) to \(t\in e_H\ker j_W\). By base change for ordinary cohomology we would have \(z-t\in p e_H H_X\), contrary to \(j_W(z)\notin p\mathcal I\).

Over \(F\) the difference \(z-p^az_0\) is a linear combination of boundary classes. These lie in \(\operatorname{Fil}^1\) and satisfy \(\phi c_1(Z)=p\,c_1(Z)\). Thus \(z\in\operatorname{Fil}^1H_X\) by saturation and \(\phi z/p\in e_H H_X\) by \eqref{eq:HW}. Since \(\phi z_0=pz_0\) and the span of the boundary classes is stable under \(\phi\), we have \(j_W(\phi z/p)=j_W(z)\) first over \(F\) and then over \(W\) by torsion-freeness. The ordinary and logarithmic splittings commute with the map allowing poles, as one sees by using the same local lifts of Frobenius preserving the boundary. Reducing the equality and applying \eqref{eq:HW} proves the lemma.
\end{proof}

It remains to construct the filtered class of Lemma~\ref{frobenius-components} when the periods detect \(\chi\).

\begin{prop}\label{frobenius-orbits}
Let \(\chi\in\mathcal X_{\rm per}\) have order \(N>1\) and let \(p\nmid N\) be an admissible prime. For every \(m\) satisfying \eqref{primitive} put \(\chi_i=p^im\chi\), \(\calM_i=\LL_{\chi_i}\) and let \(C_i\) be as in \eqref{step-divisors}. There exist nonzero classes
\[
\xi_i\in\R(\calM_i),\qquad \Phi_{C_i}(\xi_i)=\xi_{i+1}\qquad(i\geq0).
\]
In every block of \(r_0=g+1\) consecutive good steps at least one of the differentials \(\Theta_{C_i}(\xi_i)\) is nonzero. For \(A_1\) we may take \(r_0=1\). For \(A_0\) the constant sequence and the isomorphism \(J_F\) may be chosen independently of \(\chi\) and \(m\).
\end{prop}

\begin{proof}
Choose \(P\in A(K_\chi)\) and a period evaluation \(\Upsilon\) detecting \(\chi\). By Proposition~\ref{primmode}(ii) the same \(P\) and \(\Upsilon\) detect \(m\chi\), so it suffices to take \(m=1\).

Suppose first that \(A=A_1\). By Lemma~\ref{chern-periods} choose a \(D_0\)-linear combination of divisors on \(X_Y\) whose logarithmic Chern class has nonzero \(\chi\)-component. On every character in \(H\) this class belongs to the summand given by \(e\) on \(Y\). By Lemma~\ref{common-descent} we may take the divisors over \(W\), multiplying the class by a common positive integer.

Let \(z_0\in e_H\operatorname{Fil}^1H_X[1/p]\) be the \(e_H\)-projection of the ordinary Chern class. Since \(p\) splits completely in \(D_0\), the coefficients of the divisors lie in \(\Q_p\). Crystalline Frobenius multiplies divisor classes by \(p\) and commutes with \(e_H\). Thus \(\phi z_0=pz_0\) and \(j_F(z_0)\ne0\) since \(e_\chi e_H=e_\chi\).

Take \(z\) as in Lemma~\ref{primitive-lift}. By Lemma~\ref{surface-comparison} its filtered logarithmic image gives a filtered class on \(Y\) over \(W\). This class belongs to the summand given by \(e\). Indeed this holds in the full group over \(F\) since \(j_W(z)=p^aj_F(z_0)\), and on the \(e_H\)-summand the filtered group injects into the torsion-free full group over \(W\) by Lemma~\ref{integral-cohomology}. Let \(\varepsilon\) be the reduction of the filtered class. Projecting the identity of Lemma~\ref{primitive-lift} onto the summand given by \(e\) we obtain
\[
\Psi^Y(\operatorname{gr}\varepsilon)=\varepsilon\ne0
\]
in the full complex. Thus \(e_H\operatorname{gr}\varepsilon=\operatorname{gr}\varepsilon\ne0\). Lemma~\ref{frobenius-components} gives the successive nonzero classes and Lemma~\ref{detect}(ii) gives a nonzero differential at every good step.

Suppose now that \(A=(A_0)_K\). By Lemma~\ref{period-detection}(i) we have \(e_\chi f_P^*\ne0\) on invariant differentials, where \(f_P:Y\to A_0\) is the morphism corresponding to \(P\). By Lemma~\ref{common-descent} we may choose \(f:Y\to A_0\) over \(W\) with the same property.

For \(Z=A_0,Y\) put \(H_Z=H^1_{\rm dR}(Z/W)\), \(P_Z=H^0(Z,\Omega^1_{Z/W})\) and denote by \(\phi_Z\) crystalline Frobenius. We take \(V_0=H'/pH'\), \(U_0=V_0/P_k\) and \(J_F\) as in Lemma~\ref{constant-lattice}, independently of \(\chi\) and \(m\). Writing \(\phi=\phi_{A_0}\), we have by \eqref{finite-generators}
\[
H'=P_{A_0}+\sum_{r=1}^g p^{-1}\phi^rP_{A_0}.
\]
Choose \(a\) maximal with \(e_H f^*(P_{A_0})\subseteq p^aP_Y\) and put \(u_F=p^{-a}e_H f^*\). Since \(u_F\) commutes with Frobenius, \(\phi_Y e_{\chi_j}=e_{\chi_{j+1}}\phi_Y\) and \(\phi_YP_Y\subseteq pH_Y\), we have
\begin{equation}\label{orbit-division}
e_{\chi_{j+r}}u_F\bigl(p^{-1}\phi^r v\bigr)=p^{-1}\phi_Y^r e_{\chi_j}u_F(v)\in H_Y\qquad(v\in P_{A_0},\ r\geq1).
\end{equation}
Summing over the characters in \(H\) gives \(u_F(H')\subseteq H_Y\). Reduction gives a map \(u:V_0\to e_H H^1_{\rm dR}(Y_k/k)\) nonzero on \(P_k\) by the choice of \(a\) and saturation of \(P_Y\). Denote by \(\bar u:U_0\to H^1(Y_k,\OO_{Y_k})\) the induced map on the quotients. By Lemma~\ref{constant-lattice} the map \(J_F\) is induced by \(\phi/p\) on \(P_{A_0}\) and by \(\phi\) on \(H'\). Thus by \eqref{eq:gradedF} and the compatibility of \(u_F\) with Frobenius we have
\begin{equation}\label{chainformula}
u(J_F(v,w))=\mathrm{DI}_Y(u(v),\bar u(w)).
\end{equation}

Choose representatives of \(u\) linearly on \(V_0\), using regular differentials on \(P_k\). Since the function cocycle vanishes on \(P_k\), we obtain a filtered lift \(\varepsilon\) with \(\operatorname{gr}\varepsilon=(\bar u,u|_{P_k})\ne0\) in the \(e_H\)-summand. Allowing logarithmic poles along \(D_Y\) leaves the first entry unchanged and includes the regular differentials in the logarithmic ones. By \eqref{relative-frobenius} and \eqref{chainformula} we have \(\Psi^Y(\operatorname{gr}\varepsilon)=\varepsilon\) in the full complex, so Lemma~\ref{frobenius-components} applies.

Every step is good since \(D^*=0\). Put \(u_j=e_{\chi_j}u\). By \eqref{manin-data} the differential \(\Theta_{C_i}(\xi_i)\) corresponds to \(u_{i+1}|_{P_k}\). If \(u_j|_{P_k}=0\), then \(e_{\chi_j}u_F(P_{A_0})\subseteq pP_Y\), so the right-hand side of \eqref{orbit-division} belongs to \(pH_Y\).

If \(g+1\) consecutive differentials vanished, then \(u_{i+1},\ldots,u_{i+g+1}\) would all vanish on \(P_k\). Taking \(j=i+g+1-r\) in \eqref{orbit-division} for \(1\leq r\leq g\), we see that \(u_{i+g+1}\) vanishes on all the generators of \(V_0\). Thus \(\xi_{i+g+1}=e_{\chi_{i+g+1}}(\bar u,u|_{P_k})=0\), a contradiction.
\end{proof}

\subsection{The upper bound}\label{jac-count}

Let \(\chi\) be an active character of order \(N\geq3\) and put \(m_0=\ord_{\Pic(U)}(\LL_\chi|_U)\). We prove the upper bound \(m_0\ll(\log N)^\alpha\) of Proposition~\ref{polylog}. By Proposition~\ref{primmode}(i) we may suppose that \(\chi\in\mathcal X_{\rm per}\), since replacing \(\chi\) by a primitive multiple changes neither \(N\) nor \(m_0\).

For an admissible prime \(p\nmid N\) we shall vary the initial eigenline \(\calM_0\), keeping the first \(n\) digits in base \(p\) of each local weight fixed, with \(n\) independent of \(N\). This amounts to fixing \(C_0,\ldots,C_{n-1}\), whence by \eqref{step-divisors}
\begin{equation}\label{line-iteration}
\calM_j=\calM_0^{p^j}\Bigl(\sum_{i=0}^{j-1}p^{j-1-i}C_i\Bigr)\qquad(1\leq j\leq n).
\end{equation}
Up to translation this is multiplication by \(p^j\) on the Jacobian. Thus on a curve parametrizing \(\calM_0\) the degree of the pullback of a polarization is multiplied by \(p^{2j}\), whereas the differential of the \(j\)-th step, when defined, is homogeneous of degree \(p^j\) in the initial class \(\xi_0\).

By taking primitive multiples of \(\chi\) and conjugating their eigenlines we shall obtain \(q\) characters in \(\mathcal X_{\rm per}\) whose local weights have the same first \(n\) digits and whose eigenlines remain distinct after reduction. This will give a lower bound for \(q\) in terms of \(m_0\). To bound \(q\) from above we let \(\calM_0\) and \(\xi_0\) vary together. For the classes of Proposition~\ref{frobenius-orbits} at least one differential is nonzero in every block of \(r_0=g+1\) consecutive good steps. If a family contains sufficiently many of these pairs, the comparison will bound, in terms of its degree, the number of successive obstructions which vanish identically on it.

For \(N\) sufficiently large and every \(T\geq(\log N)^2\) we can choose an admissible prime \(p\nmid N\) in \([T,2T]\). Indeed, by the Chebotarev density theorem the number of primes in this interval splitting completely in \(D_0\) is \(\gg T/\log T\), whereas only \(O(\log N)\) primes divide \(N\) and the remaining exclusions are fixed. Here we take \(T=(\log N)^2\) and use the simultaneous reduction of Lemma~\ref{simultaneous-reduction}.

Fix \(s_0\in S\) and write \(J=J_B\). In characteristic zero put, for each character \(\psi\) of \(\Pi\),
\begin{equation}\label{m0}
P_\psi=[\LL_\psi(-(\deg\LL_\psi)[s_0])]\in J(\C),\qquad \Gamma_S=\langle[s]-[s_0]:s\in S\rangle\subseteq J(k_0).
\end{equation}
Restriction to \(U\) identifies \(\Pic(U)\) with \(J(\C)/\Gamma_S\). Thus \(m_0\) is the order of \(P_\chi\) modulo \(\Gamma_S\). We may assume \(J\ne0\), since otherwise \(m_0=1\).

If \(\chi\) is ramified, \(P_\chi\) need not be torsion. We shall therefore compare \(P_\chi\) with its conjugates over \(k_0\). The differences are killed by \(m_0\) since \([m_0]P_\chi\in\Gamma_S\), and Lemma~\ref{conjugate-eigenline} allows us to use the conjugate eigenlines as well.

\begin{lem}\label{fixed-digits}
For every fixed \(n\geq1\) and all sufficiently large \(N\) we can choose \(q\) characters in \(\mathcal X_{\rm per}\) of order \(N\) with the same branch locus as \(\chi\) such that their eigenlines have the same degree and pairwise distinct reductions. The first \(n\) steps are good and the divisors \(C_0,\ldots,C_{n-1}\) are the same for all these characters. We may take
\[
q\gg
\begin{cases}
N/\log N & \text{if \(\chi\) is unramified},\\
m_0^{1/4}/(p^{n|S|}\sqrt{\log N}) & \text{otherwise}.
\end{cases}
\]
In the unramified case the reductions are generators of the same cyclic subgroup of \(J(k)\) of order \(N\).
\end{lem}

\begin{proof}
By Proposition~\ref{primmode}(ii) and the count in \S\ref{prim}, the integers \(m\) satisfying \eqref{primitive} give at least \(\varphi(N)/\varphi(c)\gg N/\log N\) distinct characters \(m\chi\) detected by the periods. Indeed, the \(j\)-th smallest prime divisor of \(N\) is at least \(j+1\), whence \(N/\varphi(N)\leq1+\log_2 N\). These characters have the same cyclic cover as \(\chi\). If \(\chi\) is unramified, all \(C_i=0\) and every step is good. By Remark~\ref{unramified-eigenlines} their eigenlines are the corresponding powers of \(\LL_\chi\), of order \(N\) since \((m,N)=1\). Reduction preserves this order since \(p\nmid N\).

Suppose now that \(\chi\) is ramified. If the \((i+1)\)-st step for \(m\chi\) is not good, then for some \(s\in S\) we have
\[
r_s(p^im\chi)\geq1-\frac{\ord_s D^*}{p}.
\]
Put \(d_s=\ord(\chi(\alpha_s))\). As \(m\) runs through all the residue classes modulo \(N\), the weight on the left takes each value \(a/d_s\), \(0\leq a<d_s\), exactly \(N/d_s\) times, since \(p\nmid N\). At most \(\lfloor d_s\ord_s D^*/p\rfloor\) of these values satisfy the inequality. Thus in the first \(n\) steps we discard at most \(nN\deg D^*/p=o(N/\log N)\) classes of \(m\).

Let \(h\) be the order of \(P_\chi\) modulo \(J(k_0)\). Then \(h\mid m_0\mid N\) and \([h]P_\chi\) has order \(m_0/h\) in \(J(k_0)/\Gamma_S\). Since \(k_0\) is finitely generated over \(\Q\), the group \(J(k_0)\) is finitely generated by the Mordell--Weil theorem \cite[Chapter~I, Theorem~16.7]{MilneAV}. Thus the torsion subgroup of \(J(k_0)/\Gamma_S\) is finite and \(m_0\ll h\).

We claim that some conjugate of \(P_\chi\) differs from it by a point of order at least \(\sqrt h\). Since \([h]\) is finite and \([h]P_\chi\in J(k_0)\), we may choose a finite Galois extension of \(k_0\) over which \(P_\chi\) is defined. For each element \(\sigma\) of its Galois group put \(R_\sigma=\sigma P_\chi-P_\chi\in J[h]\). For every prime \(\ell\mid h\) the point \([h/\ell]P_\chi\) is not rational over \(k_0\). Hence at least half the elements \(\sigma\) move it. For each of them \([h/\ell]R_\sigma\ne0\), so the \(\ell\)-part of \(\ord R_\sigma\) is the full \(\ell\)-part of \(h\). Summing over \(\ell\) we see that the average of \(\log\ord R_\sigma\) is at least \(\frac12\log h\), proving the claim.

Extend such a \(\sigma\) to an automorphism of \(\C\) over \(k_0\). By \eqref{m0} and \eqref{eqn:homoPic} we have \(P_{m\chi}-mP_\chi\in\Gamma_S\), whence
\[
\sigma P_{m\chi}-P_{m\chi}=mR_\sigma.
\]
Each value on the right occurs at most \(N/\ord R_\sigma\) times modulo \(N\), and distinct values remain distinct after reduction since \(p\nmid h\). Thus the remaining \(m\) give \(\gg\sqrt{m_0}/\log N\) distinct differences after reduction. Their number is at most the product of the numbers of distinct reductions of the \(P_{m\chi}\) and of the \(\sigma P_{m\chi}\). One of these two lists therefore gives \(\gg m_0^{1/4}/\sqrt{\log N}\) distinct points of \(J(k)\).

By Lemma~\ref{conjugate-eigenline} the conjugate eigenlines also come from characters detected by the periods, with unchanged order and local weights. Retain one character for each distinct reduction in the chosen list. It remains to fix the degree and the first \(n\) divisors, for which there are at most \((|S|+1)p^{n|S|}\) choices by \eqref{eq:weights} and \eqref{step-divisors}.
\end{proof}

For each of the \(q\) characters of Lemma~\ref{fixed-digits} choose an initial class \(\xi_0\) by Proposition~\ref{frobenius-orbits} with \(m=1\). For \(A_0\) we use the same constant sequence and the same \(J_F\) for all of them. We now work over \(k=\overline{\F}_p\) and include the \(q\) pairs \((\calM_0,\xi_0)\) in a family on which we can impose the vanishing of the successive obstructions.

Identify \(\Pic^a(B)\) with \(J\) by subtracting \(a[s_0]\). Since the degree of \(\calM_0\) and the \(C_i\) are fixed, \eqref{line-iteration} determines the degree of each \(\calM_j\) and gives a morphism \(x_j:J\to J\), a translate of \([p^j]\). Put \(x_0=1_J\). For \(0\leq j\leq n\) let \(\mathcal P_j\) be the universal line bundle of degree \(\deg\calM_j\) on \(B\times J\), rigidified at \(b_*\). We denote by \(\calM_j\) also the family \((1_B\times x_j)^*\mathcal P_j\). Since \(b_*\notin S\), the twists by the \(C_i\) respect the rigidifications, so \eqref{line-iteration} holds for these families.

Let \(\pi_J:B\times J\to J\) be the projection. Denote by \(\mathcal W_j\) the first relative hypercohomology sheaf of the graded complex with coefficients in \(\mathcal P_j\) and put \(\mathcal T_j=R^1\pi_{J*}(Q\otimes\mathcal P_j)\).

\begin{lem}\label{hodgevanish}
Let \(\calM\) vary in \(\Pic^{\deg\calM_j}(B)\), omitting the trivial line bundle if \(D=0\). Then \(H^0(B,Q\otimes\calM)=0\). On this locus \(\mathcal W_j\) and \(\mathcal T_j\) are vector bundles with fibres \(\R(\calM)\) and \(H^1(B,Q\otimes\calM)\), respectively, compatibly with base change. Formation of \(\mathcal T_j\) commutes with base change also at the omitted point.
\end{lem}

\begin{proof}
For \(A_1\) it suffices to work with the full Hodge sequence before applying \(e\). Since \(-|S|\leq\deg\calM\leq0\), Lemma~\ref{hodge-sections} gives the vanishing for \(Q_{A_1}\) and that of the zeroth hypercohomology of the graded complex. A polarization of degree prime to \(p\) identifies \(Q_{A_1}\) with \(\omega_{A_1}^\vee\). Differentiating the pairing of two local sections of the isotropic subbundle \(\omega_{A_1}\) gives the symmetry of \(\kappa_{A_1}\). Thus by Serre duality the second hypercohomology is dual to
\[
H^0(B,(\ker\kappa_{A_1})\otimes\calM^{-1}(-S)).
\]
This group also vanishes by Lemma~\ref{hodge-sections}, since \(-|S|\leq\deg\calM^{-1}(-S)\leq0\).

For \(A_0\) we have \(\kappa=0\) and \(\omega,Q\) are constant. It suffices by duality to show that neither \(\calM\) nor \(\calM^{-1}(-D)\) has a nonzero section. If \(D\ne0\), the weights of the eigenline \(\calM_j\) at the points of \(D\) lie strictly between zero and one and vanish elsewhere. Thus \(-\deg D<\deg\calM=\deg\calM_j<0\) by \eqref{eq:weights}. If \(D=0\), both line bundles are nontrivial of degree zero.

Thus the graded complex and \(Q\), twisted by \(\calM\), have cohomology concentrated in degree one. The assertion on the vector bundles follows by cohomology and base change \cite[Tags~0B91 and~0BDK]{Stacks}. Finally, covering \(B\) by two affine opens expresses \(\mathcal T_j\) as the cokernel of the \v Cech differential, compatibly with base change even at the origin.
\end{proof}

To parametrize the initial classes and test the vanishing of the obstructions, choose a very ample symmetric multiple \(\calH\) of a theta divisor on \(J\) such that \(\mathcal W_0\otimes\calH\) and all the \(\mathcal T_j^\vee\otimes\calH\) are generated on \(J\) by \(r+1\) sections each. We may fix the multiple and \(r\) independently of \(p,\chi\) and \(n\).

Indeed, the degrees, the divisors \(D\) and the ranks in the constant case have only finitely many possibilities. We include the rigidified universal bundles in the spread of \S\ref{app:reduction} and form the same coherent sheaves on the relative Jacobian. After localization their formation commutes with specialization by generic flatness, applied to the cohomology sheaves of the derived direct images and to the kernels and cokernels in presentations of the duals. Since the base of the spread is affine, Serre's theorem gives generators before reduction for a sufficiently large multiple. We work on the whole Jacobian also when \(D=0\).

Let \(w_0,\ldots,w_r\) generate \(\mathcal W_0\otimes\calH\). In the rest of this subsection \(X\) will denote the parameter space \(J\times\PP^r\). Denote by \(\nu:X\to J\) the projection and by \(z_0,\ldots,z_r\) the homogeneous coordinates on \(\PP^r\). Put
\[
\calH_X=\calH\boxtimes\OO_{\PP^r}(1),\qquad \xi_0=\sum_{i=0}^r z_i\nu^*w_i\in H^0(X,\nu^*\mathcal W_0\otimes\calH_X).
\]
Choosing a point of \(X\) representing each initial class up to a nonzero scalar gives a set \(\Sigma\) of \(q\) points with distinct projections to \(J\).

If \(D\ne0\), put \(X^\circ=X\). If \(D=0\), we are in the constant case with \(\chi\) unramified. Then \(x_j=[p^j]\) for every \(j\), so to avoid the trivial line bundle at all steps up to \(n\) we put
\[
X^\circ=X\setminus\nu^{-1}(\ker[p^n]).
\]
Since \(p\nmid N\), Lemma~\ref{fixed-digits} gives \(\Sigma\subset X^\circ\).

Suppose that the first \(j-1\) steps are defined on a reduced locally closed subset of \(X^\circ\). On this subset the \(j\)-th obstruction \(\operatorname{ob}_{C_{j-1}}(\xi_{j-1})\) is a section of
\[
(x_j\circ\nu)^*\mathcal T_j\otimes\calH_X^{p^j}.
\]
On its reduced zero locus the next class \(\xi_j\) and the differential \(\Theta_{C_{j-1}}(\xi_{j-1})\) also vary algebraically, with the same factor \(\calH_X^{p^j}\). Indeed, locally in the parameters we may trivialize \(\calH_X\) and write \(\Psi_{\calM_{j-1}}(\xi_{j-1})=[(\beta,\gamma)]\). By Proposition~\ref{prop:psi} the map \(\Psi_{\calM_{j-1}}\) raises scalars from the parameter space to their \(p\)-th powers. On an affine open of the reduced zero locus, base change for \(\mathcal T_j\) identifies the obstruction with the class of the cocycle \(\pi\beta\) on the product with \(B\). Thus \eqref{eq:lift} has a solution there, unique for the chosen representative by Lemma~\ref{hodgevanish}. Since all differentiations in \eqref{eq:step} and \eqref{manin-data} are along \(B\), the assertion follows by induction on \(j\). In particular, replacing an initial class by a nonzero multiple does not affect the vanishing of the obstructions or differentials. Thus all \(n\) obstructions vanish on \(\Sigma\).

To compare the factors \(p^{2j}\) and \(p^j\) we shall consider the zero divisor of a nonzero component of the differential on the product of \(B\) with a parameter curve.

\begin{lem}\label{degree-lemma}
Let \(x:\Gamma\to J\) be a nonconstant morphism from a smooth projective connected curve and let \(\iota_B:B\to J\) be an Abel map. Let \(\mathcal N\) be a line bundle on \(B\times\Gamma\) of degrees \(\ell,b'\) on \(B,\Gamma\), respectively, with classifying map \([u]x\) up to translation, \(u\geq1\). If \(\mathcal N\) has a nonzero section, then
\begin{equation}\label{heightcomparison}
u^2\deg x^*\calH\leq\ell(\deg\iota_B^*\calH)b'.
\end{equation}
\end{lem}

\begin{proof}
Since \([u]x\) is nonconstant, the zero divisor of the section has positive degree \(\ell\) on the generic fibre over \(\Gamma\). After a finite cover \(\pi:\Gamma'\to\Gamma\) by a smooth connected curve splitting this divisor, its horizontal part is a sum of graphs of morphisms \(f_1,\ldots,f_\ell:\Gamma'\to B\), counted with multiplicities. Intersecting with \(\{P\}\times\Gamma'\) for general \(P\in B\) gives
\[
\sum_{i=1}^\ell\deg f_i\leq(\deg\pi)b',
\]
where a constant map has degree zero. On the other hand, the sum of the points of the divisor gives \([u]x\pi=\sum_i\iota_B f_i\) up to translation. By the theorem of the cube \cite[Chapter~I, Corollaries~5.3 and~5.4]{MilneAV} the function \(y\mapsto\deg y^*\calH\) on morphisms \(\Gamma'\to J\) is nonnegative and quadratic. Thus by Cauchy--Schwarz
\[
u^2(\deg\pi)\deg x^*\calH\leq\ell\sum_i\deg(\iota_B f_i)^*\calH\leq\ell(\deg\iota_B^*\calH)(\deg\pi)b'.\qedhere
\]
\end{proof}

Let \(Z\subseteq X\) be an irreducible closed subvariety and put
\[
Z^\circ=Z\cap X^\circ,\qquad d_Z=\deg_{\calH_X}Z,\qquad q_Z=\#(Z\cap\Sigma).
\]
We shall use the first obstruction which does not vanish identically on \(Z^\circ\) to cover \(Z\cap\Sigma\) by divisors on \(Z\) of controlled total degree. To bound the number of steps before such an obstruction occurs, we use \eqref{heightcomparison} whenever the differential is generically nonzero.

\begin{lem}\label{step-degrees}
Suppose \(q_Z\geq2\) and let \(1\leq j\leq n\). Assume that the first \(j-1\) steps are defined on \(Z^\circ\) and put \(u=p^j\).
\begin{enumerate}
\item If the \(j\)-th obstruction is generically nonzero, then \(Z\cap\Sigma\) is contained in a union of prime divisors on \(Z\) of total degree \(\ll u^2d_Z\).
\item If the \(j\)-th step is defined on \(Z^\circ\) and its differential is generically nonzero, then \(u\ll d_Z\) unless \(D=0\) and \(q_Z\leq d_Z\sqrt{2N}\).
\end{enumerate}
\end{lem}

\begin{proof}
Since the points of \(\Sigma\) have distinct projections, \(\dim\nu(Z)>0\). We shall prove both assertions by restricting to curves in \(Z\). Let \(\Gamma\) be a smooth projective connected curve mapping to \(Z\) with nonconstant projection \(x:\Gamma\to J\). Put \(h=\deg x^*\calH\) and \(b_1=\deg_\Gamma\calH_X\), so that \(1\leq h\leq b_1\). Denote by \(\Gamma^\circ\) the inverse image of \(Z^\circ\).

(i) Pair the obstruction with a generator of \(\mathcal T_j^\vee\otimes\calH\) for which the pairing is generically nonzero. We obtain a section of \(\calH_X^u\otimes(x_j\circ\nu)^*\calH\) on \(Z^\circ\) vanishing on \(Z\cap\Sigma\). Suppose that the pairing remains nonzero on \(\Gamma^\circ\) and let \(\mathfrak d\) be an effective divisor on \(\Gamma\) bounding its poles. Since \(x_j\) is a translate of \([u]\), the number of zeros of the pairing on \(\Gamma^\circ\), counted with multiplicities, is at most
\[
ub_1+u^2h+\deg\mathfrak d.
\]

(ii) Fix a generically nonzero component of the differential. Suppose that it remains nonzero on \(B\times\Gamma^\circ\) and let \(\mathfrak d\) now bound its poles in the parameter. By Lemma~\ref{detect}(i) the chosen component is a nonzero section on \(B\times\Gamma\) of
\[
\calH_B\otimes\calM_j\otimes\calH_X^u\otimes\OO_\Gamma(\mathfrak d),
\]
where we omit pullbacks and take \(\calH_B=\Omega^1_B\) if \(D=0\). This line bundle has bounded degree on \(B\) and degree \(ub_1+\deg\mathfrak d\) on \(\Gamma\) by rigidification at \(b_*\). Its classifying map is a translate of \([u]x\) by \eqref{line-iteration}. Thus \eqref{heightcomparison} gives
\begin{equation}\label{unramified-degree}
u^2h\ll ub_1+\deg\mathfrak d.
\end{equation}

Take first for \(\Gamma\) the normalization of a general complete intersection curve in \(Z\) cut out by \(\calH_X\). Then \(b_1=d_Z\) and \(h>0\), since the inverse image in \(Z\) of a general hyperplane section of \(\nu(Z)\) is a nonzero effective divisor. In either case the chosen section remains nonzero. In (i) the reduced components of the closure in \(Z\) of the zero divisor of the pairing cover \(Z\cap\Sigma\). The general cuts meet them in distinct points of \(Z^\circ\), each lifting to a zero on \(\Gamma^\circ\).

If \(D\ne0\), then \(Z^\circ=Z\) and we may take \(\mathfrak d=0\) in both cases. Thus the total degree in (i) is at most \(ub_1+u^2h\leq2u^2d_Z\), while in (ii) we obtain \(u\ll b_1/h\leq d_Z\) by \eqref{unramified-degree}.

Suppose now that \(D=0\). A solution of \eqref{eq:lift} at the \(i\)-th step may acquire a pole in the parameter where \(\calM_i\) becomes trivial. For (i) it suffices to have \(\deg\mathfrak d\ll u^2h\). In (ii) a bound of this order would leave us with no estimate for \(u\).

For any \(\Gamma\to Z\) with nonconstant projection \(x\) put
\begin{equation}\label{poles}
R_i=([p^i]x)^{-1}(0),\qquad \mathfrak d_0=0,\qquad \mathfrak d_i=p\mathfrak d_{i-1}+R_i\quad(i\geq1),
\end{equation}
taking the scheme-theoretic inverse image. Pulling back a member of \(|\calH|\) through \(0\) not containing \([p^i]x(\Gamma)\) gives \(\deg R_i\leq p^{2i}h\), whence \(\deg\mathfrak d_i\leq2p^{2i}h\).

We claim that whenever the first \(i\) steps are defined on \(Z^\circ\), the class \(\xi_i\) admits locally on \(\Gamma\) a representative with poles in the parameter bounded by \(\mathfrak d_i\). This holds for \(\xi_0\) even above the origin. Indeed, over an affine open of \(J\) the sections of \(\mathcal W_0\) are hypercohomology classes on the product with \(B\), hence admit regular representatives on an affine covering.

Suppose that the assertion holds for \(\xi_{i-1}\). Multiply a representative by a local equation of \(\mathfrak d_{i-1}\) and apply \(\Psi_{\calM_{i-1}}\). By \(p\)-semilinearity the resulting regular pair \((\beta,\gamma)\) represents the image of \(\xi_{i-1}\) multiplied by a local equation of \(p\mathfrak d_{i-1}\). By \eqref{constant-step} the restriction of \(\beta\) to a fixed complement of \(P_k\) in \(V_0\) represents the cohomology entry. For the differential we have to form
\[
\Theta=\gamma|_{P_k}-\nabla_{\calM_i}b,\qquad \partial b=\beta|_{P_k}.
\]
Evaluate at a basis vector of \(P_k\). If \(b\) has a pole of order \(a>0\) in a local parameter \(t\) on \(\Gamma\), then \(\partial(t^ab)=0\bmod t^a\). Thus \(t^ab\bmod t^a\) gives a section of \(\calM_i\) over the thickening \(t^a=0\). On the special fibre it is nonzero, hence nowhere zero since \(\deg\calM_i=0\). It therefore trivializes \(\calM_i\) on the thickening. This means precisely that \([p^i]x=0\bmod t^a\), so \(a\leq\ord_t R_i\). Since differentiation along \(B\) introduces no further poles in the parameter, the poles of \(\Theta\) are bounded by \(R_i\). Dividing by the local equation of \(p\mathfrak d_{i-1}\) gives the claim.

For (i) we return to the general complete intersection curve. By \(p\)-semilinearity the cocycle representing the obstruction is regular after clearing \(p\mathfrak d_{j-1}\). By Lemma~\ref{hodgevanish} it gives a section of the pullback of \(\mathcal T_j\) even above the origin. Thus we may take \(\mathfrak d=p\mathfrak d_{j-1}\), whence \(\deg\mathfrak d\leq2p^{2j-1}h\ll u^2h\). This proves (i).

In (ii) we may take \(\mathfrak d=\mathfrak d_j\) in \eqref{unramified-degree}. If \(x(\Gamma)\) avoids \(\ker[u]\), then \(\mathfrak d_j=0\) since \(\ker[p^i]\subseteq\ker[u]\) for \(i\leq j\).

We choose \(\Gamma\) so that the component of the differential remains nonzero and, if \(\dim\nu(Z)>1\), so that \(x(\Gamma)\) avoids \(\ker[u]\). Put \(\delta_Z=\dim\nu(Z)\) and \(r_Z=\dim Z\). Cut \(\nu(Z)\) by \(\delta_Z-1\) general \(\calH\)-hyperplanes and the inverse image of the resulting curve in \(Z\) by \(r_Z-\delta_Z\) general \(\calH_X\)-hyperplanes. The locus in \(Z^\circ\) where the chosen component is nonzero on \(B\) is open, since \(B\times Z^\circ\to Z^\circ\) is open. On a general fibre of \(Z\to\nu(Z)\) the last cuts therefore avoid its complement. Take for \(\Gamma\) the normalization of a component dominating the curve in \(\nu(Z)\). Since \(\calH_X\otimes\nu^*\calH^{-1}\) is nef, we have
\[
h\leq b_1\leq(\nu^*\calH)^{\delta_Z-1}\calH_X^{r_Z-\delta_Z+1}\cdot Z\leq d_Z.
\]
Thus if \(x(\Gamma)\) avoids \(\ker[u]\), we obtain \(u\ll b_1/h\leq d_Z\).

It remains to consider the case where \(E=\nu(Z)\) is a curve meeting \(\ker[u]\). Put \(d_E=\deg_{\calH}E\leq h\leq d_Z\). By Lemma~\ref{fixed-digits} the \(q_Z\) points of \(\nu(Z\cap\Sigma)\) lie in a cyclic group of order \(N\).

Suppose first that \(E\) is not a translate of an elliptic curve. Then two of the translates \(E-z\), \(z\in E\), are distinct, since otherwise \(E-z\) would be a subgroup. Their intersection contains the stabilizer of \(E\), which therefore has at most \(d_E^2\) points by B\'ezout since translations preserve the degree. For \(w\) outside the stabilizer, each pair of our points with difference \(w\) is determined by its first member, which lies in \(E\cap(E+w)\). Thus there are at most \(d_E^2\) such pairs. For \(w\) in the stabilizer there are at most \(q_Z\). Counting ordered pairs gives
\[
q_Z^2\leq d_E^2(q_Z+N)\leq2Nd_Z^2,
\]
as required.

Suppose now that \(E\) is a translate of an elliptic curve \(E_0\). Since \(E\) meets both \(\ker[u]\) and \(\ker[N]\), its image in \(J/E_0\) is killed by both \(u\) and \(N\), whence \(E=E_0\) as \((u,N)=1\). Put \(e'=\deg(\Gamma\to E)\). Then \(h=e'd_E\) and \(\deg R_i=e'p^{2i}\), since \(E[p^i]\) has length \(p^{2i}\). Thus \(\deg\mathfrak d_j\leq2u^2e'\) by \eqref{poles}, whence by \eqref{unramified-degree}
\[
u^2e'd_E\ll ud_Z+2u^2e'.
\]
We may suppose \(u>d_Z\), whence \(d_E\) is bounded independently of \(p\).

We shall use the trace to show that in this case the differential has no poles in the parameter. Let \(\iota_B:B\to J\) be the Abel map based at \(b_*\). By autoduality \(\iota_B^*:J^\vee\to J\) is an isomorphism \cite[Lemma~6.9 and Remark~6.10(c)]{MilneJac}. Write the inclusion \(E\hookrightarrow J\) as \(\iota_B^*\lambda\) with \(\lambda:E\to J^\vee\). Then \(f=\lambda^\vee\iota_B:B\to E^\vee\) sends \(b_*\) to zero and \(f^*\) is the given inclusion. Since \(f_*\) is the dual of \(f^*\) under the canonical principal polarizations, the restriction to \(E\) of the polarization of \(J\) is given by \(f_*f^*=[\deg f]\). Thus for a theta divisor \(\Theta_B\) on \(J\) we have \(0<\deg f=\deg_E\Theta_B\leq d_E<p\) for \(p\) sufficiently large. In particular \(f\) is tamely ramified.

By rigidification \(\calM_i=f^*\mathcal N_i\), where \(\mathcal N_i\) is the family on \(E^\vee\) classified by \([p^i]x:\Gamma\to E\). For \(i\geq1\) the connection is pulled back as well, since \(\mathcal N_i=\mathcal N_{i-1}^p\). Suppose inductively that \(\xi_{i-1}\) admits a regular representative locally on \(\Gamma\). If \(b\) has a pole of order \(a\) as above, then \(\calM_i\) is trivial on \(t^a=0\). Since \(f^*:E\hookrightarrow J\) is a closed immersion, \(\mathcal N_i\) is also trivial there. Thus \(t^ab\bmod t^a\) is pulled back from \(E^\vee\), since every global function on this thickening of \(B\) comes from the parameter. The same holds for
\[
t^a\Theta\bmod t^a=-\nabla_{\calM_i}(t^ab\bmod t^a).
\]
On the generic fibre \(\Tr_f\Theta=0\), since \(\mathcal N_i\) is nontrivial of degree zero and \(\Omega^1_{E^\vee}\) is trivial. The trace of regular differentials, tensored with \(\mathcal N_i\), commutes with reduction modulo \(t^a\). Indeed, in a tame chart \(y=z^e\) the trace of \(z^l\,dz\), \(l\geq0\), is zero unless \(e\mid l+1\), in which case it is \(y^{(l+1)/e-1}\,dy\). Thus \(t^a\Theta\bmod t^a\) is a pullback with trace zero. Since \(\Tr_f f^*=\deg f\) is invertible, we obtain \(t^a\Theta=0\bmod t^a\). Hence \(\Theta\) is regular, and the cohomology entry is again represented by the restriction of \(\beta\) to the fixed complement. By induction we may take \(\mathfrak d=0\) in \eqref{unramified-degree}, giving \(u\ll d_Z\).
\end{proof}

\begin{proof}[Proof of Proposition~\ref{polylog}]
We shall pass to subvarieties of smaller dimension, keeping \(q_Z/d_Z\) as large as possible. Let \(Z\) be as above with \(q_Z>0\) and suppose that for some integer \(a\geq1\) we have
\[
\frac{q\,d_Z}{q_Z}\leq p^a,\qquad a+r_0\leq n.
\]
Assume \(q_Z\geq2\) and, if \(D=0\), \(q_Z>d_Z\sqrt{2N}\). If the first \(a+r_0\) steps were defined on \(Z^\circ\), Proposition~\ref{frobenius-orbits} applied at a point of \(Z\cap\Sigma\) would give a nonzero differential at some step \(a<j\leq a+r_0\). This differential would be generically nonzero on \(Z^\circ\). Since \(d_Z\leq p^a\), Lemma~\ref{step-degrees}(ii) would give
\[
p^{a+1}\leq p^j\ll d_Z\leq p^a,
\]
a contradiction for \(p\) sufficiently large.

Hence one of the first \(a+r_0\) obstructions does not vanish identically on \(Z^\circ\). Applying Lemma~\ref{step-degrees}(i) to the first such obstruction, we cover \(Z\cap\Sigma\) by divisors of total degree \(\ll p^{2(a+r_0)}d_Z\). Since the sum of their point counts is at least \(q_Z\), a component \(Z'\) with maximal \(q_{Z'}/d_{Z'}\) satisfies
\[
\frac{q\,d_{Z'}}{q_{Z'}}\ll p^{2(a+r_0)}\frac{q\,d_Z}{q_Z}\leq p^{3a+2r_0}.
\]
Thus \(q\,d_{Z'}/q_{Z'}\leq p^{3a+2r_0+1}\) for \(p\) sufficiently large.

For \(Z=X\) we may start with \(a=1\), since \(q_X=q\) and \(d_X\) is bounded independently of \(p\). By the choice of \(r\) the dimension \(R=\dim X\) is independent of \(p,\chi\) and \(n\). We may therefore take
\[
a_0=1,\qquad a_{t+1}=3a_t+2r_0+1,\qquad n=a_R+r_0.
\]
Then \(a_t+r_0\leq n\) for \(t\leq R\) and after \(t\) cuts we have \(q\,d_Z/q_Z\leq p^{a_t}\). Since a zero-dimensional irreducible subvariety contains at most one point of \(\Sigma\), after at most \(R\) cuts either \(q_Z=1\) or \(D=0\) and \(q_Z\leq d_Z\sqrt{2N}\). In either case we obtain
\[
q\leq p^{a_R}\quad\text{if }D\ne0,\qquad q\leq p^{a_R}\sqrt{2N}\quad\text{if }D=0.
\]
For unramified \(\chi\) either bound contradicts \(q\gg N/\log N\) for \(N\) sufficiently large, since \(p\asymp(\log N)^2\). For ramified \(\chi\) we have \(D\ne0\), so Lemma~\ref{fixed-digits} gives
\[
m_0^{1/4}\ll p^{a_R+n|S|}\sqrt{\log N}.
\]
Thus we may take \(\alpha=8(a_R+n|S|)+2\) for the chosen factor. For bounded \(N\) we use \(m_0\mid N\). The reduction of \S\ref{prim} now gives the assertion for the original \(A/K\).
\end{proof}

\subsection{The lower bound}\label{prescribe}\label{vary-divisor}

Let \(\chi\) be an active character of order \(N\geq3\) and put \(m_0=\ord_{\Pic(U)}(\LL_\chi|_U)\). We prove the lower bound \(m_0\gg N^\beta\) of Proposition~\ref{eigenline-lower}. By Proposition~\ref{primmode}(i) we may again assume \(\chi\in\mathcal X_{\rm per}\). It follows from \eqref{eqn:homoPic} that precisely \(N/m_0\) multiples \(m\chi\) give the same eigenline on \(U\), namely those with \(m\equiv1\bmod m_0\).

If the lower bound fails, we shall vary the local weights among these multiples while keeping the initial eigenline fixed on \(B\). At each step the next digits of the weights determine the divisor \(C\) of poles allowed in \eqref{eq:lift}. We shall show that if we can solve \eqref{eq:lift} for the same class and for every \(C\) considered at that step, all the corresponding differentials vanish. 

Fix an integer \(d\geq1\), independent of \(p\) and \(\chi\), such that for every eigenline in Proposition~\ref{frobenius-orbits} we have
\[
\dim\R(\calM_i)\leq h^1(B,\omega\otimes\calM_i)+h^0(B,Q\otimes\mathcal K_D\otimes\calM_i)\leq d.
\]
Indeed, \(-|S|\leq\deg\calM_i\leq0\) by \eqref{eq:weights}. For \(A_1\) the bound follows by semicontinuity on the relative Picard varieties of these finitely many degrees. For \(A_0\) the bundles \(\omega,Q\) are constant of rank at most \(2g\) and \(D\leq S\).

Put \(n=dr_0\), where \(r_0=g+1\). We shall choose \(C_0,\ldots,C_{n-1}\) successively, minimizing at each step the dimension of the space of possible images. If the dimension stays the same, every step under consideration is defined on the preceding space, so the differential vanishes there. We shall then realize the whole chain by a single \(m\) satisfying \eqref{primitive}. For the classes of Proposition~\ref{frobenius-orbits} this forces a strict drop in dimension at least once in every block of \(r_0\) good steps.

We first separate the contribution of a unit. Put \(\D_S=\operatorname{div}_B(\OO(U)^\times)\subseteq\Z^S\). For \(z=\frac1a\operatorname{div}_B h\in\D_S\otimes_\Z\Q\), with \(a\geq1\) and \(h\in\OO(U)^\times\), denote by \(\chi_z\) the character of \(h^{1/a}\). The extension \(K(h^{1/a})/K\) is cyclic and unramified over \(U\). On a common connected projective cover two roots giving the same \(z\) have the same divisor, hence differ by a constant. Thus \(\chi_z\) is well defined, additive in \(z\) and trivial for \(z\in\D_S\).

\begin{lem}\label{unit-character}
We can write \(\chi=\psi_0+\chi_{z_0}\) with \(\ord\psi_0=m_0\) and \(z_0=\frac1N\operatorname{div}_B h\) for some \(h\in\OO(U)^\times\).
\end{lem}

\begin{proof}
By \S\ref{active} there is a unit \(f\) on \(q_\chi^{-1}(U)\) of character \(m_0\chi\). Thus \(f^{N/m_0}\) is invariant under the deck group and hence is the pullback of a unit \(h\) on \(U\). Choose \(w\in\overline K\) with \(w^{m_0}=f\). Then \(w^N=h\), so \(w\) has character \(\chi_{z_0}\) for \(z_0=\frac1N\operatorname{div}_B h\).

Put \(\psi_0=\chi-\chi_{z_0}\). Since \(w^{m_0}=f\), we have \(m_0\psi_0=0\). On the other hand, \(w\) trivializes \(\LL_{\chi_{z_0}}|_U\), whence \(\LL_{\psi_0}|_U\simeq\LL_\chi|_U\) by \eqref{eqn:homoPic}. Thus \(m_0\mid\ord\psi_0\).
\end{proof}

Suppose that the lower bound fails for the chosen factor. Then for each \(j\geq1\) we can take \(N>j\) and \(m_0<N^{1/j}\). We thus obtain a sequence of characters detected by the periods with
\[
N\longrightarrow\infty,\qquad m_0=N^{o(1)}.
\]
For \(m\equiv1\bmod m_0\), Lemma~\ref{unit-character} gives \(m\chi=\psi_0+\chi_{mz_0}\), where \(\ord\psi_0=N^{o(1)}\).

More generally, we shall write \(m\chi=\psi+\chi_z\) with \(\psi\) independent of \(m\) and of order \(N^{o(1)}\). Continuation around \(\alpha_s\) gives \(r_s(m\chi)=\{r_s(\psi)+z_s\}\).

We now determine how the eigenline on \(B\) varies with \(z\). On a common abelian cover let \(f\) be a root representing \(z\). Multiplication by \(f\) identifies \(\LL_\psi\) with \(\LL_{\psi+\chi_z}\) over \(U\). At a point above \(s\) the order of the image of a local generator, divided by the ramification index, is \(r_s(\psi)+z_s\). As in \S\ref{prim}, its integral part gives the order at \(s\) of this meromorphic map. Thus
\[
\LL_{\psi+\chi_z}\simeq\LL_\psi\Bigl(\sum_{s\in S}\lfloor r_s(\psi)+z_s\rfloor[s]\Bigr).
\]
To keep \(\LL_{m\chi}\) fixed on \(B\) it suffices to fix these integral parts.

For each \(N\) we shall approximate real multiples of a single principal divisor \(v\) by such \(z\), closely enough to prescribe the first \(n\) digits of the weights. Where \(v_s=0\) we require \(z_s=0\), since a small negative perturbation of an integer changes its integral part. We use the maximum norm for vectors and matrices and denote by \(c\) the integer of Proposition~\ref{primmode}(ii).

\begin{lem}\label{approx}
There is an \(\eta>0\) such that, after passing to a subsequence, for all sufficiently large \(N\) we can choose an admissible prime \(p\nmid N\), an integer \(c_1\geq1\), a character \(\psi\) and \(0\ne v\in\D_S\) with
\[
p\asymp N^\eta,\qquad cm_0\mid c_1,\qquad c_1\psi=0,\qquad c_1,\|v\|\leq p^{o(1)}.
\]
For every \(t\in\mathbb R\) there exist an integer \(m\) prime to \(N\), congruent to \(1\bmod c_1\), and \(z\in\D_S\otimes_\Z\Q\) such that
\[
m\chi=\psi+\chi_z,\qquad \|z-tv\|<p^{-n-2},\qquad z_s=0\quad\text{if }v_s=0.
\]
\end{lem}

\begin{proof}
Expressing \(z_0\) in a fixed basis of \(\D_S\) gives a representation
\[
\chi=\psi+\chi_{My},\qquad y\in\Q^r,\qquad \ord\psi,\|M\|\leq N^{o(1)},
\]
where the columns \(M_1,\ldots,M_r\) of \(M\) belong to \(\D_S\). Among all such representations on infinite subsequences choose one with \(r\) minimal. Since \(\ord\chi=N\), we have \(r>0\) and \(M\ne0\) for \(N\) sufficiently large.

To apply the discrepancy estimate of Dimitrov and Habegger we first show that for some \(\epsilon>0\) and all sufficiently large \(N\) we have
\[
\delta_y=\min\{\|a\|:0\ne a\in\Z^r,\ a\cdot y\in\Z\}\geq N^\epsilon.
\]
Otherwise, passing to a further subsequence, we would have \(a\cdot y=h\in\Z\) with \(\|a\|=N^{o(1)}\) and, after reordering the columns, \(a_r\ne0\). Eliminating \(y_r\) gives
\[
My=\frac{h}{a_r}M_r+\sum_{j<r}\frac{y_j}{a_r}(a_rM_j-a_jM_r).
\]
The first term gives a character of order dividing \(|a_r|\). Absorbing it into \(\psi\) gives a representation with \(r-1\) columns and the same bounds, contrary to minimality.

Put \(c_1=cm_0\ord\psi\) and let \(\ell\) be the order of \(y\bmod\Z^r\). Since \(\ell My\in\D_S\), we have \(N\mid c_1\ell\). Thus an integer \(m\) prime to \(\ell\) and congruent to \(1\bmod c_1\) is prime to \(N\) and satisfies \(m\psi=\psi\). By the Chinese remainder theorem the classes of these integers modulo \(\ell\) form the kernel \(H\) of reduction from \((\Z/\ell\Z)^\times\) to \((\Z/\gcd(c_1,\ell)\Z)^\times\). Its index and conductor are at most \(c_1\).

Apply \cite[Proposition~3.3(i)]{DH} to the point \((\exp(2\pi i y_j))_{j=1}^r\) of order \(\ell\) and the subgroup \(H\). For every half-open box in \([0,1)^r\) with sides parallel to the axes, the proportion of the points \(my\bmod\Z^r\), \(m\in H\), lying in the box differs from its volume by
\[
\ll_r c_1^{3/2}\delta_y^{-1/3}\leq N^{-\epsilon/3+o(1)},
\]
where we have absorbed the logarithmic factors in \(\delta_y^{1/6}\).

Choose \(\eta>0\) with \(\eta r(n+3)<\epsilon/3\) and take an admissible prime \(p\nmid N\) in \([N^\eta,2N^\eta]\) as in \S\ref{jac-count}. To ensure that \(z_s=0\) whenever \(v_s=0\), choose \(u=(1,b,\ldots,b^{r-1})^{\rm t}\) so that \(v=Mu\) is nonzero in every nonzero row of \(M\). Each such row excludes at most \(r-1\) integers \(b\), so we may take \(1\leq b\leq(r-1)|S|+1\). Thus \(v\ne0\) and \(c_1,\|v\|\leq p^{o(1)}\).

Given \(t\in\mathbb R\), take a box of side \(p^{-n-3}/2\) in the unit cube with one vertex at the representative of \(tu\bmod\Z^r\). Its volume is \(\asymp N^{-\eta r(n+3)}\), greater than the discrepancy. Hence it contains one of the points \(my\bmod\Z^r\). Taking a representative \(m\equiv1\bmod c_1\), we obtain \(w\in\Z^r\) with \(\|my-w-tu\|<p^{-n-3}\).

Put \(z=M(my-w)\). Since \(m\psi=\psi\) and \(Mw\in\D_S\), we have \(m\chi=\psi+\chi_z\). Moreover \(\|z-tv\|\leq r\|M\|p^{-n-3}<p^{-n-2}\), and \(v_s=0\) forces the corresponding row of \(M\) to vanish, whence \(z_s=0\).
\end{proof}

Even when the integral parts of \(r_s(\psi)+z_s\) are fixed, the first digits of the weights and hence \(C\) in \eqref{step-divisors} may vary. To compare two solutions of \eqref{eq:lift} for the same class and different divisors \(C\), we allow the larger bound at each point. If the solutions coincide, the common solution satisfies the smaller bounds.

For instance, take \(B=\PP^1\) with coordinate \(x\) and \(S=\{0,\infty\}\). Consider \(x^t\) for \(t\in\Q\cap(0,1)\). The weights at \(0,\infty\) are \(t,1-t\), so \(\calM=\OO(-[\infty])\) and
\[
C(j)=j[0]+(p-1-j)[\infty]\qquad\text{for }\frac jp<t<\frac{j+1}p.
\]
For \(p=7\) the five shaded intervals meet the middle half of \((0,1)\). We indicate the coefficients of \(C(j)\) below each interval.
\[
\begin{tikzpicture}[x=1.56cm,y=1cm,font=\small]
  \definecolor{middle}{RGB}{0,111,111}
  \fill[linkblue!9] (1,-.54) rectangle (6,0);
  \foreach \j in {2,...,5} \draw[white,line width=1pt] (\j,-.54)--(\j,0);
  \draw[black!80] (0,0)--(7,0);
  \foreach \j in {0,...,7} \draw[black!70] (\j,.065)--(\j,-.075);
  \foreach \j/\h in {0/6,1/5,2/4,3/3,4/2,5/1,6/0}
    \node at (\j+.5,-.27) {\((\j,\h)\)};
  \node[above] at (0,0) {\(0\)};
  \node[above] at (7,0) {\(1\)};
  \draw[middle,line width=1pt] (1.75,.21)--(5.25,.21);
  \foreach \x/\a in {1.75/1,5.25/3}{
    \draw[middle,densely dotted] (\x,0)--(\x,.21);
    \draw[middle,fill=white,line width=.7pt] (\x,.21) circle (1.5pt);
    \node[middle,above] at (\x,.22) {\(\a/4\)};
  }
\end{tikzpicture}
\]
The coefficientwise maximum of two adjacent pairs has sum \(7\), so the corresponding twist of \(\calM^7\) has degree zero. The minimum of the five pairs is \((1,1)\), giving degree \(-5\).

Henceforth we take \(N\) sufficiently large in the subsequence of Lemma~\ref{approx}. Fix \(p,c_1,\psi,v\) as in that lemma and put \(r_s=r_s(\psi)\). Before choosing \(m\) we replace \(z_s\) by \(tv_s\) and consider the functions
\[
w_{i,s}(t)=\{p^i(r_s+tv_s)\}\qquad(0\leq i\leq n).
\]
For \(v_s\ne0\) the integral part of \(p^i(r_s+tv_s)\) changes only at points of the form \((a-p^ir_s)/(p^iv_s)\) with \(a\in\Z\). Since \(c_1r_s\in\Z\), all these points are multiples of \(1/(Rp^i)\) for
\[
R=c_1\operatorname{lcm}_{v_s\ne0}|v_s|=p^{o(1)}.
\]
In particular \(p\nmid R\).

Start with \((0,1/R)\) at level zero. Subdivide each retained interval into \(p\) equal open intervals, its children. To keep the steps good we retain precisely the children meeting the open middle half of the parent. We keep each of them whole for the next subdivision. Thus the retained children are consecutive and every interval of level \(i\) has length \(1/(Rp^i)\).

On an interval of level \(i\) put
\begin{equation}\label{lifted-lines}
l_{i,s}=\lfloor p^i(r_s+tv_s)\rfloor,\qquad \calM_i=\LL_{p^i\psi}\Bigl(\sum_{s\in S}(l_{i,s}-\lfloor p^ir_s\rfloor)[s]\Bigr).
\end{equation}
These are independent of \(t\) in the interval by the choice of \(R\). Since \(r_s(p^i\psi)=\{p^ir_s\}\), \eqref{eq:weights} gives on passing to a child
\begin{equation}\label{eq:child}
\calM_{i+1}=\calM_i^p(C),\qquad C=\sum_{s\in S}(l_{i+1,s}-pl_{i,s})[s]=\sum_{s\in S}\lfloor p\,w_{i,s}(t)\rfloor[s].
\end{equation}
We now verify that these choices are realized by multiples of \(\chi\) and compute the degrees needed to compare solutions of \eqref{eq:lift}. We take minima and maxima of divisors coefficientwise.

\begin{lem}\label{realize}\leavevmode
\begin{enumerate}
\item For each chain of \(n\) retained subdivisions we can choose \(m\) as in Lemma~\ref{approx} so that at every step the eigenlines and inclusions in \eqref{eq:child} are those of \eqref{step-divisors} with \(\chi_0=m\chi\), also after reduction. The branch locus is
\begin{equation}\label{branch-marks}
\{s:v_s\ne0\}\cup\{s:v_s=0,\ r_s\ne0\}.
\end{equation}
\item All retained steps up to level \(n\) are good. If \(C_*\) is the minimum of the divisors of the retained children of an interval of level \(i<n\), then \(\deg\calM_i^p(C_*)\leq-p/(2R)\).
\item For two adjacent retained children of the same interval of level \(i<n\), with common endpoint \(t_0\) and divisors \(C_-,C_+\), put \(\calM^+=\calM_i^p(\max(C_-,C_+))\). Then
\begin{equation}\label{divisor-max}
\deg\calM^+=-\sum_{s\in S}w_{i+1,s}(t_0).
\end{equation}
\end{enumerate}
\end{lem}

\begin{proof}
(i) Take for \(t\) the midpoint of the last interval and choose \(m,z\) by Lemma~\ref{approx}. If \(v_s\ne0\), then
\[
|z_s/v_s-t|<p^{-n-2}<1/(2Rp^n),
\]
so \(z_s/v_s\) belongs to this interval and hence to every preceding one. If \(v_s=0\), then \(z_s=0\). Thus replacing \(tv_s\) by \(z_s\) leaves all the integral parts in \eqref{lifted-lines} unchanged and gives the same divisors \(C\) in \eqref{eq:child}. Moreover \(r_s+z_s\) is nonintegral whenever \(v_s\ne0\), proving \eqref{branch-marks}.

Let \(f\) be a root representing \(z\). By the formula for the twist, multiplication by \(f^{p^i}\) identifies \(\calM_i\) with \(\LL_{p^im\chi}\), since
\[
\lfloor r_s(p^i\psi)+p^iz_s\rfloor=l_{i,s}-\lfloor p^ir_s\rfloor.
\]
Using successive \(p\)-th powers of the same \(f\) ensures compatibility with the inclusions in \eqref{eq:child}.

Since \(p\nmid Nc_1\), the covers associated with \(m\chi\) and \(\psi\) have degree prime to \(p\). Extend their eigenlines over \(W\) as in Lemma~\ref{simultaneous-reduction} and rigidify at \(b_*\). The classes of \(\calM_0\) and \(\LL_{m\chi}\) agree over \(\overline F\), hence over \(W\) by separatedness of the relative Picard scheme. Taking the \(p\)-th power of the resulting rigidified isomorphism and twisting by \(C\) at each step identifies the successive inclusions, also after reduction. The identifications on the targets are horizontal since the connections extend the canonical ones on the \(p\)-th powers.

(ii) On the parent interval the function \(w_{i,s}\) is affine. If \(v_s\ne0\), its values fill an interval of length \(|v_s|/R\), so \(w_{i,s}\leq1-1/(4R)\) on the middle half. If \(v_s=0\), we have \(w_{i,s}\leq1-1/c_1\). The digit \(\lfloor p\,w_{i,s}(t)\rfloor\) is constant on each child, so for a retained child we may compute it in the middle half of the parent. Since \(p/(4R)>\deg D^*\) for \(p\) sufficiently large, all retained steps are good.

Since \(v\ne0\) is principal, we can choose \(s\) with \(v_s>0\). The endpoints of the middle half lie in the first and last retained children, respectively, since \(p\) is odd. Thus the coefficient of \([s]\) in the last divisor exceeds that in the first by at least \(pv_s/(2R)-1\). By (i) the last target is the eigenline of a ramified character, hence has degree at most \(-1\) by \eqref{eq:weights}. Hence \(\deg\calM_i^p(C_*)\leq-1-(p/(2R)-1)=-p/(2R)\).

(iii) Since \(\sum_s v_s=0\), by \eqref{eq:weights} and \eqref{lifted-lines} we have \(\deg\calM_i=-\sum_s w_{i,s}(t)\) throughout the parent. At \(t_0\) each \(\lfloor p\,w_{i,s}(t)\rfloor\) takes the larger of its two one-sided limits. Thus
\[
\deg\calM^+=-\sum_s\bigl(p\,w_{i,s}(t_0)-\lfloor p\,w_{i,s}(t_0)\rfloor\bigr)=-\sum_s w_{i+1,s}(t_0).\qedhere
\]
\end{proof}

We now work over \(k=\overline{\F}_p\). As in Proposition~\ref{frobenius-orbits} we use the summand given by \(e\) for \(A_1\) and a fixed constant sequence and map \(J_F\) for \(A_0\). Every partial chain extends to one of length \(n\). Thus by Lemma~\ref{realize}(i) each \(\calM_i\) is an eigenline as in \eqref{step-divisors} and \(0\leq C\leq(p-1)D\) for every retained child. In particular \(H^0(B,Q\otimes\calM_i)=0\) by Lemma~\ref{hodge-sections} for \(A_1\) and by constancy of \(Q\) and the negative degree of \(\calM_i\) for \(A_0\). Hence for a fixed representative the solution of \eqref{eq:lift}, when it exists, is unique. We compare these solutions as the child varies.

\begin{lem}\label{units}
Let \(\xi\in\R(\calM_i)\) for a retained interval of level \(i<n\). If \(\Phi_C\) is defined at \(\xi\) for every retained child, then \(\Theta_C(\xi)=0\) for each of them.
\end{lem}

\begin{proof}
Fix a representative \((\beta,\gamma)\) of \(\Psi_{\calM_i}(\xi)\). We claim that all the solutions \(b\) of \eqref{eq:lift} coincide as meromorphic cochains. Since the retained children are consecutive, it suffices to compare two adjacent ones.

Let \(b_-,b_+\) be the solutions on the left and right of their common endpoint \(t_0\), respectively. In the notation of Lemma~\ref{realize}(iii), since \(\partial b_-=\partial b_+=\pi\beta\), we have
\[
b_0=b_+-b_-\in H^0(B,Q\otimes\calM^+).
\]
By \eqref{divisor-max} we have \(-|S|<\deg\calM^+\leq0\). Thus \(b_0=0\) for \(A_1\) by Lemma~\ref{hodge-sections}, and for \(A_0\) by constancy of \(Q\) unless \(\calM^+\) is trivial.

In this last case trivialize \(\calM^+\), so that \(b_0\) is constant. We shall recover \(b_0\) from the residues of \(\Theta_\pm=\Theta_{C_\pm}(\xi)\). By \eqref{divisor-max} all \(p^{i+1}(r_s+t_0v_s)\) are integral. If \(v_s=0\), this gives \(r_s=0\) since \(p\nmid c_1\). Thus by \eqref{branch-marks} we have \(D=D_++D_-\), where \(D_+=\sum_{v_s>0}[s]\) and \(D_-=\sum_{v_s<0}[s]\).

At \(t_0\) the digit increases by one on \(D_+\) and decreases by one on \(D_-\). Thus the left and right targets inside \(\calM^+=\OO_B\) are \(\OO_B(-D_+)\) and \(\OO_B(-D_-)\), respectively. Tensoring by \(\mathcal K_D\) shows that \(\Theta_-\) can have poles only on \(D_-\) and \(\Theta_+\) only on \(D_+\).

Both inclusions in \(\calM^+\) are horizontal. Thus by \eqref{constant-step} and \eqref{manin-data} we have \(\Theta_+-\Theta_-=-\nabla_{\calM^+}b_0\). Put \(\lambda=p^{i+1}t_0\). Since \(t_0\) is an interior subdivision point, \(\lambda=(ap+j)/R\) for some integer \(a\) and \(1\leq j<p\), so \(\lambda\ne0\) in \(k\). At \(s\in D\) the residue of the connection on \(\calM^+\) is the negative of the larger digit, namely
\[
-\bigl(p^{i+1}(r_s+t_0v_s)-pl_{i,s}\bigr)=-\lambda v_s\quad\text{in }k,
\]
since \(c_1r_s\in\Z\) and \(p\nmid c_1\). As \(\Theta_-\) is regular on \(D_+\), the residue theorem applied to \(\Theta_+\) gives
\[
0=\sum_{s\in D_+}\operatorname{Res}_s\Theta_+=\lambda\Bigl(\sum_{s\in D_+}v_s\Bigr)b_0.
\]
Hence \(b_0=0\) since \(0<\sum_{s\in D_+}v_s\leq |S|\|v\|<p\).

The common solution takes values in \(Q\otimes\calM_i^p(C_*)\), where \(C_*\) is the minimum in Lemma~\ref{realize}(ii). Since \(\calM_i^p(C_*)\) is contained in every target, we still have \(H^0(B,Q\otimes\calM_i^p(C_*))=0\). Thus \(\Phi_{C_*}\) is defined at \(\xi\). Lift the common solution locally to \(\mathcal V\otimes\calM_i^p(C_*)\) and use the same lift in \eqref{eq:step} for every child. The inclusions are horizontal, so by \eqref{manin-data} and, for \(A_1\), Lemma~\ref{app:operator}, each \(\Theta_C(\xi)\) is the image of \(\Theta_{C_*}(\xi)\). By Lemma~\ref{detect}(i) the components of the latter belong to
\[
H^0(B,\calH_B\otimes\calM_i^p(C_*))=0,
\]
since \(\deg\calH_B\) is bounded and \(\deg\calM_i^p(C_*)\leq-p/(2R)\).
\end{proof}

\begin{proof}[Proof of Proposition~\ref{eigenline-lower}]
Start with \((0,1/R)\) and put \(W_0=\R(\calM_0)\). Having chosen an interval of level \(i<n\) and a subspace \(W_i\subseteq\R(\calM_i)\), choose a retained child with divisor \(C_i\) for which
\[
W_{i+1}=\Phi_{C_i}\bigl(W_i\cap\ker\operatorname{ob}_{C_i}\bigr)
\]
has the least possible dimension. For every retained child with divisor \(C\) we then have
\[
\dim W_{i+1}\leq\dim\Phi_C(W_i\cap\ker\operatorname{ob}_C)\leq\dim(W_i\cap\ker\operatorname{ob}_C)\leq\dim W_i,
\]
since \(\Phi_C\) is \(p\)-semilinear and \(k\) is perfect. Thus if \(\dim W_{i+1}=\dim W_i\), every retained step is defined on \(W_i\), whence \(\Theta_{C_i}\) vanishes on \(W_i\) by Lemma~\ref{units}.

Having chosen all \(n\) steps, take a single \(m\) realizing them by Lemma~\ref{realize}(i). Since \(c\mid c_1\), it satisfies \eqref{primitive}. The identifications of Lemma~\ref{realize}(i) respect the steps and the differentials by Proposition~\ref{prop:psi} and \eqref{eq:step}--\eqref{manin-data}. Thus Proposition~\ref{frobenius-orbits} gives nonzero classes \(\xi_i\in\R(\calM_i)\) with \(\Phi_{C_i}(\xi_i)=\xi_{i+1}\) for \(0\leq i<n\). As \(\xi_i\in\ker\operatorname{ob}_{C_i}\) for \(i<n\), we have \(\xi_i\in W_i\) for all \(i\) by induction.

All the steps are good by Lemma~\ref{realize}(ii). Thus in every block of \(r_0\) steps we have \(\Theta_{C_i}(\xi_i)\ne0\) for some \(i\), whence \(\dim W_{i+1}<\dim W_i\). Since \(n=dr_0\) and \(\dim W_0\leq d\), we obtain \(W_n=0\), contrary to \(\xi_n\ne0\).

This proves the lower bound for each nonzero factor of \eqref{eq:trace-isogeny}. The reduction of \S\ref{prim} gives the assertion for the original \(A/K\).
\end{proof}

This completes the proof of the two bounds used in \S\ref{proof:theorem-A} and hence of Theorem~\ref{thm:A}.

%% file: 05-mordell.tex
\section{Mordell's conjecture over the abelian tower}\label{sec:mordell}

Let \(k,U,K\) and \(\Oab\) be as in Theorem~\ref{thm:A}. Let \(X/K\) be a non-isotrivial smooth projective geometrically connected curve of genus \(g_X\geq2\) and put \(J=J_X\). In view of Grauert's theorem, to prove Theorem~\ref{thm:B} it suffices to show that all the points of \(X(\Oab)\) are defined over a single finite abelian level.

For an abelian variety of zero geometric trace, Theorem~\ref{thm:A}\textup{(iii)} gives precisely this conclusion. The Jacobian \(J\) need not have zero geometric trace. We shall therefore pass to a quotient of positive dimension with this property and use the canonical bundle \(\omega_X\) to map \(X\) to this quotient without choosing a \(K\)-rational point.

\begin{lem}\label{lem:trace-quotient}
The following assertions hold.
\begin{enumerate}
\item There exists a quotient \(q:J\to D\) over \(K\) such that
\[
\dim D>0,\qquad \Tr_{\overline K/k}(D_{\overline K})=0.
\]
\item For every such quotient, the map
\[
f:X\longrightarrow D,\qquad x\longmapsto q\bigl([\OO_X((2g_X-2)x)\otimes\omega_X^{-1}]\bigr)
\]
is a nonconstant \(K\)-morphism.
\end{enumerate}
\end{lem}

\begin{proof}
(i) As in the proof of Lemma~\ref{trace-differences}, every Galois conjugate of the geometric trace morphism factors through it. Thus its image descends to an abelian subvariety of \(J\) over \(K\). The quotient \(q:J\to D\) by this abelian subvariety has zero geometric trace~\cite[Theorems~6.4 and~6.12]{Conrad}.

Suppose that \(D=0\). Since the trace morphism is a closed immersion, \(J_{\overline K}\simeq J'_{\overline K}\) for some abelian variety \(J'/k\). Transporting the canonical principal polarization of \(J\) to \(J'_{\overline K}\) gives a homomorphism \(J'_{\overline K}\to(J'^\vee)_{\overline K}\). By Chow's theorem~\cite[Theorem~3.19]{Conrad} this homomorphism is defined over \(k\).

Choose a finite extension \(L/K\) over which the isomorphism \(J_{\overline K}\simeq J'_{\overline K}\) is defined. After shrinking a model of \(L\) over \(k\), we obtain a smooth projective family of curves with generic fibre \(X_L\) whose canonically polarized Jacobian is constant. Let \(X_b\) be the fibre at a \(k\)-point \(b\) of this model. Then \(X_{\overline K}\) and \((X_b)_{\overline K}\) have isomorphic canonically polarized Jacobians. By Torelli's theorem~\cite[Corollary~12.2]{MilneJac}, the two curves are isomorphic, contrary to the non-isotriviality of \(X\).

(ii) Denote by \(\Delta_X\) the diagonal in \(X\times_K X\) and by \(\operatorname{pr}_2\) the second projection. The line bundle
\[
\OO_{X\times_K X}((2g_X-2)\Delta_X)\otimes\operatorname{pr}_2^*\omega_X^{-1}
\]
on \(X\times_K X\) over the first factor induces a \(K\)-morphism \(X\to J=\Pic^0_{X/K}\). Composing with \(q\) gives \(f\). For \(x,y\in X(\overline K)\) we have
\[
f(x)-f(y)=[2g_X-2]q([x-y]).
\]
The classes \([x-y]\) generate \(J(\overline K)\). Since both \(q\) and multiplication by \(2g_X-2\) are surjective, the differences \(f(x)-f(y)\) generate \(D(\overline K)\). Thus \(f\) is nonconstant.
\end{proof}

We now show how a bound on the sizes of the fibres allows us to pass from a common finite level for the images to one for the points themselves. Recall from \S\ref{constants} that the fixed field \(F_N\) of the subgroup of \(N\)-th powers in \(\Gamma=\Gal(\Oab/K)\) is finite over \(K\).

\begin{lem}\label{lem:bounded-fibres}
Let \(f:X\to D\) be a nonconstant \(K\)-morphism to an abelian variety. If \(f(X(\Oab))\subseteq D(F)\) for some finite abelian level \(F\), then \(X(\Oab)=X(F_N)\) for some \(N\geq1\).
\end{lem}

\begin{proof}
Fix a very ample line bundle \(\mathcal H\) on \(D\) and put \(d=\deg f^*\mathcal H\). Every geometric fibre of \(f\) contains at most \(d\) points. Indeed, let \(y\) be a geometric point of \(f(X)\). In the embedding given by \(\mathcal H\), choose a hyperplane through \(y\) not containing \(f(X)\). Its pullback is an effective divisor of degree \(d\) containing the fibre over \(y\).

By cofinality of the levels \(F_M\), choose \(M\geq1\) such that \(F\subseteq F_M\). Let \(P\in X(\Oab)\) and \(\sigma\in\Gamma\). Since \(\sigma^M\) fixes \(f(P)\), it permutes the points of \(X(\Oab)\) in the fibre over \(f(P)\). Hence
\[
\sigma^{M d!}P=P.
\]
Thus \(\Gamma^{M d!}\) fixes every point of \(X(\Oab)\), and the assertion follows with \(N=M d!\).
\end{proof}

\begin{proof}[Proof of Theorem~\ref{thm:B}]
Take \(q:J\to D\) and \(f:X\to D\) as in Lemma~\ref{lem:trace-quotient}. Since \(D\) has zero geometric trace, its \(\Oab/k\)-trace is zero. Thus \(r=0\) for \(D\) and Theorem~\ref{thm:A}\textup{(iii)} gives
\[
f(X(\Oab))\subseteq D(\Oab)=D(F_M)
\]
for some \(M\geq1\). By Lemma~\ref{lem:bounded-fibres}, \(X(\Oab)=X(F_N)\) for some \(N\geq1\). The field \(F_N\) is a finitely generated extension of \(k\) and \(X_{F_N}\) is still non-isotrivial of genus \(g_X\geq2\). Hence \(X(F_N)\) is finite by Grauert's theorem~\cite[Einleitung, Satz, p.~132]{Grauert}.
\end{proof}

%% file: 06-applications.tex
\section{Applications and examples}\label{examples}

In \S\ref{kummer-towers} we give two applications of Theorem~\ref{thm:A} to the stabilization of Mordell--Weil
groups in towers of function fields. We first prove that for every abelian variety over \(\C(B)\) the whole group
of points stabilizes in any tower obtained by adjoining roots of a fixed function. In particular, for a fixed non-isotrivial elliptic curve \(E/\C(t)\) the ranks of \(E(\C(t^{1/n}))\) are bounded independently of \(n\). This answers a question of Silverman~\cite{Sil00} recalled by Ulmer~\cite[\S6]{UlmerRat}, who also gave a heuristic
for boundedness in characteristic zero~\cite[\S9.7]{Ulmer}.

Ulmer's conjecture on rational curves~\cite[\S6]{UlmerRat}
would imply boundedness of the ranks of \(E\) in every tower of rational function fields. In Proposition~\ref{ulmer-towers} we prove that the Mordell--Weil groups themselves stabilize whenever the
genera of the Galois closures of the levels over \(\C(t)\) are bounded. In particular, this holds if every level
of the rational tower is Galois over \(\C(t)\).

We then show that both hypotheses on the covers in Theorem~\ref{thm:A} are essential. In \S\ref{branch} we retain the abelian hypothesis and allow the branch locus to vary. We obtain \(m\) independent points on
the Legendre curve by allowing an abelian cover to ramify at \(m\) arbitrarily chosen places of good
reduction.

In \S\ref{unrestricted} we keep the open curve fixed and drop the abelian hypothesis. We construct a quadratic
pullback of the Legendre curve whose rank tends to infinity along a tower of finite Galois covers of \(2\)-power degree, all \'etale over its full locus of good reduction. This gives a negative answer to a question of Corvaja and Zannier~\cite[\S1.1]{CZ}. Over the same tower a non-isotrivial curve of genus two acquires infinitely many points, so the abelian hypothesis is also essential in Theorem~\ref{thm:B}.

Finally, in \S\ref{global-fields} we consider the analogue of Theorem~\ref{thm:A}\textup{(i)} over global fields. For elliptic curves this analogue holds over \(\Q\) but fails already over a quadratic number field. Returning to Kummer towers, we give an example in which
the rank is zero at every level over \(\C\) and tends to infinity over \(\overline{\F}_5\).

\subsection{Kummer towers and Ulmer's question}\label{kummer-towers}

Let \(B\) be a smooth projective connected complex curve,
\(K=\C(B)\) and \(A/K\) an abelian variety. Fix a finite set
\(S\subseteq B(\C)\) and put \(U=B\setminus S\).
By Theorem~\ref{thm:A}\textup{(iii)}, if
\(r=\rk\Hom_\C(J_B,T^{\ab})=0\), all the points of
\(A(\Oab)\) are defined over a single finite abelian level.
When \(r>0\), the group of points may grow at every step
even in a tower of cyclic \'etale covers of \(B\).

Take \(B=\C/\Z[i]\) and \(A=B_K\), so that \(r=2\).
For \(\alpha=2+i\) the isogenies \([\alpha^m]:B\to B\)
form a tower of cyclic \'etale covers of degrees \(5^m\).
Indeed, since \(\alpha\) and \(\bar\alpha\) are coprime
and \(\alpha\bar\alpha=5\), the class of \(\alpha^{-m}\)
has order \(5^m\) and generates \(\ker[\alpha^m]\).
At every level the group of points modulo constants
identifies with \(\End_\C(B)=\Z[i]\), and pullback to
the next level is multiplication by \(\alpha\). Thus
the rank modulo constants remains equal to two, while
each group of points has index five in the next.

In a tower obtained by adjoining roots of a fixed function,
the entire group stabilizes even when \(r>0\). Indeed, if
the function is nonconstant, the image of a meridian about
one of its zeros generates a subgroup of bounded index in
the Galois group at every level, and a fixed power of this
meridian fixes all the points in the tower.

\begin{cor}\label{roots}
For every abelian variety \(A/K\) and every
\(u_0\in K^\times\) there exists an integer \(M_0\geq1\)
such that
\[
    A\bigl(K(u_0^{1/n})\bigr)
    =A\bigl(K(u_0^{1/\gcd(n,M_0)})\bigr)
    \qquad(n\geq1).
\]
\end{cor}

\begin{proof}
We may assume that \(u_0\) is nonconstant. Enlarge \(S\)
to contain its zeros and poles and take \(\Oab\) with
respect to the resulting open curve. Then
\(K(u_0^{1/n})\subseteq\Oab\) for every \(n\geq1\).
Choose a zero \(a\) of \(u_0\) of order \(d\) and let
\(\ell_a\) be a positive meridian about \(a\).
As observed after \eqref{etale-part}, there exists an
integer \(M\geq1\) such that
\(\sigma=\tau(M\overline{\ell_a})\) fixes \(A(\Oab)\)
pointwise.

Put \(M_0=Md\). For \(n\geq1\) let \(w=u_0^{1/n}\) and
\(h=\gcd(n,M_0)\). Analytic continuation about \(a\) gives
\[
    \sigma(w)=\exp(2\pi i M_0/n)w.
\]
Thus \(\sigma\) has order \(n/h\) on \(K(w)\) and fixes
\(w^{n/h}\). Since \([K(w):K(w^{n/h})]\leq n/h\), its
fixed field is precisely \(K(w^{n/h})=K(u_0^{1/h})\).
Hence every point of \(A(K(w))\) is defined over
\(K(u_0^{1/h})\).
\end{proof}

Let \(E/\C(t)\) be a non-isotrivial elliptic curve.
Taking \(u_0=t\) in Corollary~\ref{roots} bounds the
ranks of \(E(\C(t^{1/n}))\) independently of \(n\).
Does the rank remain bounded in every tower of rational
function fields? As Ulmer~\cite[\S6]{UlmerRat} observes,
this would follow from his conjecture on rational curves.
We prove stabilization under a hypothesis on the genera
of the Galois closures.

\begin{prop}\label{ulmer-towers}
Let \(E/\C(t)\) be a non-isotrivial elliptic curve and let
\[
    \C(t)=K_0\subseteq K_1\subseteq K_2\subseteq\cdots
\]
be a tower of finite extensions of \(K_0\). For each
\(i\geq1\), let \(N_i\) be the Galois closure of \(K_i/K_0\).
If the genera of the \(N_i\) are bounded, then
\[
    E(K_i)=E(K_m)\qquad(i\geq m)
\]
for some \(m\geq1\). In particular, this holds if each
\(K_i\) is a rational function field and \(K_i/K_0\)
is Galois.
\end{prop}

\begin{proof}
Take the Galois closures in a fixed algebraic closure of
\(K_0\), so that \(N_i\subseteq N_{i+1}\) for every \(i\).
If the degrees \([N_i:K_0]\) are bounded, the fields
\(K_i\) themselves stabilize. We may therefore suppose
that these degrees are unbounded.

Let \(X_i\) be the smooth projective connected curve with
function field \(N_i\) and put \(g_i=g(X_i)\).
We shall find an index \(j\) and a nonempty open subset
\(U\subseteq X_j\) with abelian fundamental group over
which all the covers \(X_i\to X_j\), \(i\geq j\), are
\'etale.

For \(i>j\) the Riemann--Hurwitz formula gives
\[
    2g_i-2\geq[N_i:N_j](2g_j-2).
\]
Since \([N_i:N_j]\) tends to infinity with \(i\) for fixed
\(j\), the boundedness of the genera implies that
\(g_j\leq1\) for every \(j\). Moreover, once the genus
is one it remains one. Choose \(j\) such that
\([N_j:K_0]>6\) and \(g_i=g_j=g\) for every \(i\geq j\).

For \(i\geq j\), let \(D_i\subseteq X_j\) be the branch
locus of the Galois cover \(X_i\to X_j\) and put
\(n_i=[N_i:N_j]\). Writing \(e_b\) for the ramification
index above \(b\in D_i\), we obtain by Riemann--Hurwitz
\[
    \frac{|D_i|}{2}
    \leq\sum_{b\in D_i}\left(1-\frac{1}{e_b}\right)
    =(2-2g)\left(1-\frac{1}{n_i}\right).
\]
Thus \(D_i\) is empty if \(g=1\) and has at most three
points if \(g=0\).

Suppose that \(g=0\) and \(|D_i|=3\).
The set \(D_i\) is stable under \(\Gal(N_j/K_0)\),
since every automorphism of \(N_j\) over \(K_0\)
extends to an automorphism of \(N_i\) over \(K_0\).
The action on \(D_i\) is faithful, since an automorphism
of \(\PP^1\) fixing three points is the identity.
Thus \([N_j:K_0]\leq6\), contrary to our choice of \(j\).

Since the \(D_i\) are nested, the open curve
\(U=X_j\setminus\bigcup_{i\geq j}D_i\) is either a
projective curve of genus one or a projective line with
at most two points removed. In either case
\(\pi_1(U(\C))\) is abelian. Thus every \(N_i/N_j\),
\(i\geq j\), is abelian and unramified over \(U\).
Denote by \(\Oab\) the maximal abelian extension of
\(N_j\) unramified over \(U\). Then
\(K_i\subseteq N_i\subseteq\Oab\) for every \(i\geq j\).
Since \(E\) remains non-isotrivial over \(N_j\), it has
zero geometric trace.
By Theorem~\ref{thm:A}\textup{(ii)(a)}, the group
\(E(\Oab)\) is finitely generated. The increasing sequence
of its subgroups \(E(K_i)\) therefore stabilizes.
\end{proof}

\subsection{Unbounded rank for abelian covers with varying branch locus}\label{branch}

In the case of curves, Theorem~\ref{thm:A}\textup{(i)}
bounds the ranks modulo trace uniformly over all finite abelian covers of \(B\) unramified outside a fixed finite set \(S\), with no restriction on the ramification indices above \(S\). We show that the ranks may be unbounded even in an abelian tower if we drop the assumption that all its levels are unramified over a common nonempty open subset of \(B\). In our example, each successive level introduces a new branch point, while all ramification indices remain at most two.

Consider the Legendre curve
\[
E_0:\ y^2=x(x-1)(x-t),\qquad U_0=\PP^1_t\setminus\{0,1,\infty\}.
\]
By Shioda's theorem (see \cite[Theorem~2.5]{CZ}), \(E_0\) has rank zero over every finite extension of \(\C(t)\) unramified over \(U_0\). If we allow ramification in \(U_0\), we can construct a tower of abelian covers in which each new branch value gives a new independent point.

Choose distinct points \(b_1,b_2,\ldots\in U_0(\C)\) and fix square roots \(v_i=\sqrt{b_i-t}\) and \(c_i=\sqrt{b_i(b_i-1)}\) for \(i\geq1\). For \(m\geq1\) put
\[
L_m=\C(t)(v_1,\ldots,v_m),\qquad U_m=U_0\setminus\{b_1,\ldots,b_m\}.
\]
The valuations at the \(b_i\) show that the \(b_i-t\) are independent modulo squares in \(\C(t)^\times\). Thus \(\Gal(L_m/\C(t))\simeq(\Z/2\Z)^m\) and the branch locus in \(U_0\) is precisely \(\{b_1,\ldots,b_m\}\).

\begin{prop}\label{prop:legendre-branch}
For every \(m\geq1\) the points
\[
P_i=(b_i,c_iv_i)\in E_0(L_m)\qquad(1\leq i\leq m)
\]
are independent. In particular, \(\rk E_0(L_m)\geq m\).
\end{prop}

\begin{proof}
Each \(P_i\) has infinite order. Indeed, since \(c_i\ne0\), the field of definition of \(P_i\) is \(\C(t)(v_i)\), which ramifies at \(b_i\). As \(E_0\) has good reduction at \(b_i\), the field of definition of every torsion point is unramified there.

Suppose that \(\sum_{j=1}^m n_jP_j=0\) with \(n_j\in\Z\). For each \(i\) a meridian about \(b_i\) induces the automorphism \(\sigma_i\) of \(L_m/\C(t)\) changing the sign of \(v_i\) alone. Thus \(\sigma_i\) sends \(P_i\) to \(-P_i\) and fixes the other \(P_j\). Applying \(1-\sigma_i\) to the relation gives \(2n_iP_i=0\), whence \(n_i=0\).
\end{proof}

Thus \(E_0\) has infinite rank over the multiquadratic extension \(\bigcup_{m\geq1}L_m\). The points \(P_1,\ldots,P_m\) give \(m\) distinct active characters of order two. For a fixed open curve \(U\), the group \(H_1(U(\C),\Z)\) has only finitely many characters of order two. Here \(U_m\) varies with \(m\), and the meridians about \(b_1,\ldots,b_m\) give \(m\) independent classes in \(H_1(U_m(\C),\Z)\).

We can also detect each \(P_i\) separately by a loop fixing the periods. Let \(V\to U_m\) be the cover corresponding to \(L_m\) and use the notation of \S\ref{abelian}. Since \(E_0\) has nonconstant \(j\)-invariant, \(\End_{\overline{\C(t)}}(E_0)=\Z\). The monodromy of the periods over \(U_0\) has image of finite index in \(\mathrm{SL}_2(\Z)\) (see the computation in~\cite{Tr}). This image is unchanged over \(U_m\), since \(\pi_1(U_m)\to\pi_1(U_0)\) is surjective.

Applying Proposition~\ref{joint} to \(\mathbf P=(P_1,\ldots,P_m)\), we conclude that the image of
\[
[G_V,\Delta_V]\longrightarrow\Lambda^m,\qquad \beta\longmapsto\bigl(\ev_\beta(P_1),\ldots,\ev_\beta(P_m)\bigr)
\]
has finite index in \(\Lambda^m\), and so does the relative integral monodromy group \(M^{\rel}_{\mathbf P,V}\) containing it. For each \(i\) the image contains a nonzero vector supported on the \(i\)-th factor. Since \([G_V,\Delta_V]\subseteq G'\cap\Delta\), any loop mapping to this vector detects \(P_i\) alone by Lemma~\ref{evaluationproperties}\textup{(i)}.

\subsection{Unbounded rank in the maximal unramified extension}\label{unrestricted}
We now keep the open curve \(U\) fixed and drop the assumption that the covers are abelian. We shall show
that the rank bound in Theorem~\ref{thm:A}\textup{(i)}
may fail even for a tower of finite \'etale Galois covers of \(U\) of \(2\)-power degree. This answers in the negative the question of Corvaja and Zannier~\cite[\S1.1]{CZ} recalled in the introduction.

 We shall construct two pullbacks \(E,E'\) of the Legendre curve such that \(\rk E'(\Omega)=0\), while the \(2\)-power torsion of \(E'\) gives rise to a subgroup of infinite rank in \(E(\Omega)\).

Over \(K=\C(z)\) put \(\lambda=(2z+1)/(1-z^2)\) and \(s=\lambda/(1+z)^2\). Consider the elliptic curves
\[
E:\ y^2=x(x-1)(x-\lambda),\qquad E':\ v^2=x(x-1)(x-s).
\]
With \(U_0\) as in \S\ref{branch}, their common locus of good reduction is
\[
U=\lambda^{-1}(U_0)=s^{-1}(U_0)=\PP^1_z\setminus\{-2,-1,-1/2,0,1,\infty\},
\]
since their \(j\)-invariants have poles at all six omitted points. We take \(\Omega\) and \(\Oab\) with respect to \(U\).

The quadratic map \(t=\lambda(z)\) satisfies \((tz+1)^2=t^2-t+1\), so its two branch values are the roots of \(t^2-t+1\), both in \(U_0\). The map \(s:U\to U_0\) is finite \'etale. Indeed, \(s\) has a triple zero at \(\infty\) and a triple pole at \(-1\), while
\[
s-1=\frac{z^3(z+2)}{(1-z)(1+z)^3}
\]
has a triple zero at \(0\). Since \(s\) has degree four, these three points account for all its ramification by Riemann--Hurwitz.

Every finite \'etale cover of \(U\) is therefore \'etale over \(U_0\) via \(s\). By Shioda's theorem, recalled in \S\ref{branch}, we have \(\rk E'(\Omega)=0\).

Let \(Q\) be a point of order \(2^r\) on \(E'\), with \(r\geq2\). We seek a point of \(E\) with the same abscissa as \(Q\). Consider the fibre product \(C\subseteq E'\times E\) of the two abscissa maps to \(\PP^1\). On the affine part of \(C\) where \(v\ne0\) we have
\[
\left(\frac{y}{v}\right)^2=f,\qquad f=\frac{x-\lambda}{x-s}\in K(E')^\times.
\]
To adjoin a square root of \(f(Q)\) without introducing ramification over \(U\), it suffices to show that \(Q\) avoids the zeros and poles of \(f\) in every fibre.

\begin{lem}\label{lem:legendre-fibre}
In every geometric fibre of \(E'\) over \(U\) the two points with abscissa \(\lambda\) have order six. The curve \(C\) is geometrically integral and its normalization \(\widetilde C\) is a double cover of \(E'\) branched precisely at the two points with abscissa \(\lambda\). In particular, \(\widetilde C\) has genus two.
\end{lem}

\begin{proof}
Let \(P_0\) be a point with abscissa \(\lambda\) in any geometric fibre of \(E'\) over \(U\) and put \(R_0=(s,0)\). Since \(\lambda\), \(\lambda-1\) and \(\lambda-s=sz(z+2)\) are units on \(U\), we have \(P_0\notin E'[2]\). The duplication and addition formulas give
\[
x([2]P_0)=\frac{(\lambda^2-s)^2}{4\lambda(\lambda-1)(\lambda-s)}=\frac{1}{1-z^2}=\frac{s(\lambda-1)}{\lambda-s}=x(P_0+R_0).
\]
As \(P_0\ne R_0\), we have \([2]P_0\ne P_0+R_0\). Hence \([2]P_0=-(P_0+R_0)\), so \([3]P_0=R_0\) and \(P_0\) has order six.

In the geometric generic fibre we have
\[
\operatorname{div}(f)=[P_0]+[-P_0]-2[R_0].
\]
Since \(f\) has simple zeros, it is not a square in \(\overline K(E')\). Thus the generic fibre of \(C_{\overline K}\to E'_{\overline K}\) is integral. The projection \(C\to E'\) is finite flat of degree two, being the base change of the abscissa map on \(E\). It follows that \(C\) is geometrically integral. The double cover \(\widetilde C\to E'\) is branched precisely at the two simple zeros of \(f\), and the genus follows from Riemann--Hurwitz.
\end{proof}

For \(n\geq2\) put
\[
\mathcal Q_n=E'[2^n]\setminus E'[2],\qquad K_n=K(E'[2^n])\bigl(\sqrt{f(Q)}:Q\in\mathcal Q_n\bigr).
\]
Choose a square root of \(f(Q)\) for each \(Q\in E'[2^\infty]\setminus E'[2]\). For \(Q\in\mathcal Q_n\) we then have
\[
P_Q=\bigl(x(Q),v(Q)\sqrt{f(Q)}\bigr)\in E(K_n).
\]

\begin{prop}\label{prop:legendre-unrestricted}
The \(K_n\) form a nested tower of finite Galois extensions of \(K\) of \(2\)-power degree, unramified over \(U\). We have
\[
\rk E(K_n)\longrightarrow\infty,\qquad \rk E'(K_n)=0\quad(n\geq2).
\]
In particular, \(\rk E(\Oab)<\infty\) and \(\rk E(\Omega)=\infty\).
\end{prop}

\begin{proof}
The inclusions \(\mathcal Q_n\subseteq\mathcal Q_{n+1}\) give \(K_n\subseteq K_{n+1}\). Each \(K_n/K\) is Galois since conjugation permutes the \(f(Q)\) and both square roots of each \(f(Q)\) belong to \(K_n\). As \(E'[2]\) is rational over \(K\), the Galois group of \(K(E'[2^n])/K\) lies in the kernel of reduction modulo two in \(\GL_2(\Z/2^n\Z)\). This kernel has order \(2^{4(n-1)}\). Since we then adjoin only square roots, \([K_n:K]\) is a power of two.

Since \(E'[2^n]\) is finite \'etale over \(U\), the torsion field \(K(E'[2^n])\) is unramified over \(U\). On the corresponding cover distinct \(2^n\)-torsion sections are disjoint. Thus each \(Q\in\mathcal Q_n\) has order divisible by four in every fibre. It avoids the origin and \((s,0)\), and by Lemma~\ref{lem:legendre-fibre} also the two points with abscissa \(\lambda\). Hence \(f(Q)\) is a unit above \(U\) and adjoining its square root introduces no ramification there. It follows that \(K_n\subseteq\Omega\) and \(\rk E'(K_n)=0\).

Let \(H\subseteq E(\overline K)\) be the subgroup generated by all the \(P_Q\). If \(H\) had finite rank, so would \(E'[2^\infty]\times H\). Its intersection with \(C\) contains infinitely many pairs \((Q,P_Q)\) with distinct first coordinates and is therefore Zariski dense in \(C\). By the finite-rank Mordell--Lang theorem~\cite[p.~143 and \S3.3]{McQ}, \(C\) would be a translate of an elliptic curve, whereas its normalization has genus two by Lemma~\ref{lem:legendre-fibre}.

Thus \(H\) has infinite rank. Since every finite subset of \(H\) is contained in some \(E(K_n)\), we obtain \(\rk E(K_n)\to\infty\). Finally, \(E\) is non-isotrivial, so it has zero geometric trace and \(E(\Oab)\) is finitely generated by Theorem~\ref{thm:A}\textup{(ii)(a)}.
\end{proof}

The same pairs show that the conclusion of Theorem~\ref{thm:B} also fails over this tower.

\begin{cor}\label{cor:genus-two}
The curve \(\widetilde C\) is non-isotrivial and \(\#\widetilde C(K_n)\geq 2(4^n-4)\) for every \(n\geq2\). In particular,
\[
\#\widetilde C(\Oab)<\infty,\qquad \#\widetilde C(\Omega)=\infty.
\]
\end{cor}

\begin{proof}
The projection \(\widetilde C\to E\) induces a surjection \(J_{\widetilde C}\to E\). If \(\widetilde C\) were isotrivial, its Jacobian would become constant over \(\overline K\), contradicting the vanishing of the geometric trace of \(E\).

For each \(Q\in\mathcal Q_n\) the fibre of \(\widetilde C\to E'\) above \(Q\) consists of two \(K_n\)-points, since \(f(Q)\) is a nonzero square in \(K_n\). They map to \((Q,P_Q)\) and \((Q,-P_Q)\) on \(C\). These fibres are disjoint and \(\#\mathcal Q_n=4^n-4\), giving the asserted bound. The finiteness of \(\widetilde C(\Oab)\) follows from Theorem~\ref{thm:B}.
\end{proof}

\subsection{Comparison with global fields}\label{global-fields}

We now consider the analogue of Theorem~\ref{thm:A}\textup{(i)} over a global field \(K\), i.e.\ a number field or the function field of a curve over a finite field. For a finite set \(S\) of non-archimedean places of \(K\), let \(\Oab_{K,S}\) be the maximal abelian extension of \(K\) in a fixed separable closure, unramified at all non-archimedean places outside \(S\). Given an abelian variety \(A/K\), we ask whether
\[
\sup_{\substack{K\subseteq L\subseteq\Oab_{K,S}\\ [L:K]<\infty}}\rk A(L)=\rk A(\Oab_{K,S})<\infty.
\]
The equality holds since any finite set of points is defined over a common finite level. To prove the bound for all \(S\), it suffices to consider those containing the places of bad reduction of \(A\).

\paragraph{Number fields.}
For \(K=\Q\) put \(m=\prod_{p\in S}p\). By the Kronecker--Weber theorem and the conductor criterion for ramification,
\[
\Oab_{\Q,S}=\bigcup_{r\geq1}\Q(\zeta_{m^r}),
\]
where \(\zeta_d\) denotes a primitive \(d\)-th root of unity. Using Rohrlich's nonvanishing theorem~\cite[Theorem~1]{Rohrlich88}, Kato~\cite[Theorem~14.4]{Kato04} proved that \(A(\Oab_{\Q,S})\) is finitely generated whenever \(A\) is a quotient over \(\Q\) of the modular Jacobian \(J_1(N)\) for some \(N\). By the modularity theorem~\cite[Theorem~A]{BCDT01}, this applies to every elliptic curve over \(\Q\). No restriction on the reduction at the primes in \(S\) is required.

The rank bound can fail already over a quadratic field, even for an elliptic curve defined over \(\Q\). Take \(E=X_0(11)\), with the cusp at infinity as origin, and \(K=\Q(\sqrt{-2})\). Let \(K_n^+\) and \(K_n^-\) be the layers of degree \(3^n\) over \(K\) in its cyclotomic and anticyclotomic \(\Z_3\)-extensions, respectively. Both are cyclic over \(K\) and unramified outside the places above \(3\).

Since \(K\subseteq\Q(\zeta_8)\), all the \(K_n^+\) are contained in \(\Oab_{\Q,\{2,3\}}\). By Kato's theorem \(E(\Oab_{\Q,\{2,3\}})\) is finitely generated, so the increasing sequence of subgroups \(E(K_n^+)\) stabilizes.

In the anticyclotomic tower we have
\[
\rk E(K_n^-)=3^n+O(1)\qquad(n\to\infty).
\]
Indeed, the conductor of \(E\) is \(11\), which is prime to \(3\) and to the discriminant \(-8\) of \(K\). Since \(-2\equiv3^2\pmod{11}\), the prime \(11\) splits in \(K\), so the Heegner hypothesis holds. The two local root numbers above \(11\) are equal. All other finite places contribute \(1\) and the complex place contributes \(-1\), so the root number of \(E/K\) is \(-1\). The formula now follows from the result recalled by Darmon and Tian~\cite[Theorem~1.3 and pp.~1061--1062]{DarmonTian10}. Heegner points of increasing conductor give the lower bound and Kolyvagin's method gives the upper bound. In particular, \(\rk E(\Oab_{K,S})=\infty\) for \(S\) the set of places of \(K\) above \(3\).

Over \(\Q\) we expect the conclusion of Kato's theorem to hold for every abelian variety.

\begin{conj}\label{conj:ab_nf}
For every abelian variety \(A/\Q\) and every finite set \(S\) of primes, \(A(\Oab_{\Q,S})\) is finitely generated.
\end{conj}

\paragraph{Global function fields.}
We shall obtain unbounded rank over a rational function field without extending the field of constants. For a field \(k\) of characteristic different from two, consider the elliptic curve
\[
\mathcal E_k/k(z)\colon\qquad y^2=x(x+1)(x+z^2).
\]
Its \(j\)-invariant is nonconstant, so it has zero geometric trace. Take \(k=\F_{25}\), \(F=k(z)\) and \(K=F(\sqrt{z+2})\), so that \(K\) is itself a rational function field over \(k\).

We shall use Heegner points on Drinfeld modular curves. The discriminant \(16z^4(z^2-1)^2\) shows that the only possible finite places of bad reduction of \(\mathcal E_k/F\) are \(z=0,1,-1\). They all split in \(K/F\), since every element of \(\F_5^\times\) is a square in \(k\). The place at infinity ramifies in \(K/F\) and \(\mathcal E_k\) has split multiplicative reduction there. Indeed, putting \(x=z^2X\) and \(y=z^3Y\) gives at infinity the nodal cubic \(Y^2=X^2(X+1)\) with tangents \(Y=\pm X\). Thus \((\mathcal E_k,K)\) satisfies the Heegner hypothesis.

Take \(\mathfrak p=(z-2)\subset k[z]\), a prime of good reduction, and let \(\OO_K\) be the integral closure of \(k[z]\) in \(K\). For \(n\geq1\) let \(H_n\) be the ring class field of the order \(k[z]+\mathfrak p^n\OO_K\). The \(H_n\) form a tower of abelian extensions of \(K\) unramified outside the places above \(\mathfrak p\). The unique place of \(K\) above infinity has degree one and splits completely in \(H_n\), so the constant field of \(H_n\) is \(k\). By Breuer and Im~\cite[\S\S2.1--2.3 and Proposition~4.1]{BreuerIm08}, the Heegner points defined over the \(H_n\) generate a group of infinite rank. Since the \(H_n\) are nested,
\[
\rk\mathcal E_k(H_n)\longrightarrow\infty\qquad(n\to\infty).
\]
In particular, \(\rk\mathcal E_k(\Oab_{K,S})=\infty\) for \(S\) the set of places of \(K\) above \(z=2\).

\paragraph{The role of the characteristic.}
We can compare the ranks over \(\C\) and \(\overline{\F}_5\) using the same equation and the same covers. Let \(k=\C\) or \(\overline{\F}_5\) and choose compatible roots \(u_n\) with \(u_n^{3^n}=z\). In both cases \(k(u_n)/k(z)\) is cyclic of degree \(3^n\) and tamely ramified only at \(0\) and \(\infty\). Notice that over \(\F_{25}\) these covers are not Galois for \(n\geq2\), since \(\F_{25}\) contains no primitive ninth root of unity.

As in the anticyclotomic example, an involution acts by inversion on the Galois group. Indeed, \(z\mapsto z^{-1}\) lifts to \(u_n\mapsto u_n^{-1}\) and preserves the equation of \(\mathcal E_k\) under \((x,y)\mapsto(x/z^2,y/z^3)\).

For every \(n\geq1\) we have
\[
\rk\mathcal E_{\C}\bigl(\C(u_n)\bigr)=0,\qquad \rk\mathcal E_{\overline{\F}_5}\bigl(\overline{\F}_5(u_n)\bigr)=2\cdot3^n-2.
\]
Indeed, put \(d=2\cdot3^n\), so that \(t=z^2=u_n^d\). Ulmer's formula~\cite[Theorem~12.1(1)]{UlmerLeg14} gives the first equality. For the second, successive cubing gives \(5^{3^{n-1}}\equiv-1\pmod d\). For every finite subfield \(\F_q\) of \(\overline{\F}_5\) containing the \(d\)-th roots of unity we have \(q\equiv1\pmod d\). Hence by~\cite[Theorem~12.1(3)]{UlmerLeg14}
\[
\rk\mathcal E_{\F_q}\bigl(\F_q(u_n)\bigr)=\sum_{\substack{e\mid d\\e>2}}\varphi(e)=d-2.
\]
The second equality follows since every finite set of points over \(\overline{\F}_5(u_n)\) is defined over one such \(\F_q(u_n)\).

Thus the rank bound can fail in positive characteristic even over an algebraically closed field of constants and for a tower of tame cyclic covers.

Two features of \(\C(B)\) enter the proof of Theorem~\ref{thm:A}. For a character \(\chi\) of sufficiently large order \(N\) we can choose the residue characteristic \(p\nmid N\) with \(p\asymp(\log N)^2\) in \S\ref{jac-count} and \(p\asymp N^\eta\) for a suitable \(\eta>0\) in \S\ref{prescribe}. After reduction we still have a base curve on which to follow the successive Frobenius images of the classes attached to sections (Proposition~\ref{frobenius-orbits}). Over a global function field the characteristic is fixed, whereas reduction at a finite place of a number field leaves no base curve.

%% file: appendix-a.tex
\section{Semistable models and logarithmic cohomology}\label{app:frobeniusformulas}

We explain how to choose the reduction in \S\ref{sec:relative-step} independently of the abelian level. For \(A_1\) we compare the classes on the base with those on a smooth projective surface. For \(A_0\) we determine how many iterates of Frobenius on invariant differentials suffice in Proposition~\ref{frobenius-orbits}.

\subsection{Simultaneous reduction of the cyclic covers}\label{app:reduction}

We retain the semistable family \(f:X\to B\) of \S\ref{prim}. The section \(o\) given by the marked point avoids the nodes. Indeed, at a node we have \(xy=t\), with \(t\) a local parameter on \(B\), and the orders of \(x\) and \(y\) along \(o\) add up to one.

Let \(J\) be the Jacobian of the generic fibre of \(f\). To represent points of \(A_1\) by divisors we fix an isogeny \(\varphi:J\to A_1\times(A_0)_K\) as in \eqref{eq:trace-isogeny}. Choose an isogeny \(\nu\) in the opposite direction such that \(\varphi\nu=[d]\) for some \(d\geq1\). Denoting by \(\iota_1\) and \(\operatorname{pr}_1\) the inclusion and projection of the first factor, put
\[
i=\nu\iota_1:A_1\longrightarrow J,\qquad r=\frac1d\operatorname{pr}_1\varphi\in\Hom_K(J,A_1)\otimes_\Z\Q.
\]
Then \(i\) has finite kernel and \(ri=1\). Thus \(ir\) projects onto \(A_1\) up to isogeny. For the projector \(e\) of Lemma~\ref{periodcomponents} the corresponding projector on \(J\) is \(ier\).

For either factor let \(b_*\) and \(k_0\) be as in \S\ref{sec:relative-step}, enlarging \(k_0\) to include the preceding data. For a prime \(p\) put \(k=\overline{\F}_p\), \(W=W(k)\) and \(F=\operatorname{Frac}W\).

\begin{lem}\label{simultaneous-reduction}
Outside a finite set of primes depending only on the fixed data we may choose \(k_0\hookrightarrow F\) and \(\C\simeq\overline F\) over \(k_0\) so that the fixed data extend over \(W\). Every cyclic cover of degree prime to \(p\) unramified over \(U\) extends to a cover of the same smooth projective model of \(B\) by a smooth projective curve over \(W\), with the same deck group, eigenline multiplication maps and local weights.
\end{lem}

\begin{proof}
Spread the fixed data over a smooth finitely generated \(\Z\)-algebra with fraction field \(k_0\), localizing as necessary. Include the disjoint sections given by the marks and \(b_*\). For \(A_0\) include the abelian variety and a polarization. For \(A_1\) include \(f,o\), both factors in \eqref{eq:trace-isogeny}, the isogenies \(\varphi,\nu\), the projectors and the polarizations. Invert \(d\), the degrees of the isogenies and polarizations and the denominators of the projectors. Enlarging \(k_0\) we may assume that the components and nodes of the marked fibres are split. Since all further localizations in this appendix involve only these fixed models, we may make them before choosing a closed point of the spread.

By constructibility the spread has a closed point over some finite field of characteristic \(p\) for every sufficiently large \(p\). Lift \'etale coordinates at this point to algebraically independent elements of its Witt ring, possible since each residue class is uncountable. Hensel's lemma gives a lift of the point and algebraic independence makes the resulting ring map injective. Extend \(k_0\hookrightarrow F\) to \(\C\simeq\overline F\) by equality of transcendence degrees.

With this choice fixed let \(q:Y\to B\) be a cyclic cover of degree \(N\) prime to \(p\), and let \(\chi\) be a faithful character of its group. Rigidify \(\LL_\chi\) by evaluation at a point over \(b_*\). By \eqref{eq:weights} we have to extend an \(N\)-th root of \(\OO_B(-\sum_s Nr_s(\chi)[s])\), rigidified by its canonical frame at \(b_*\). The scheme of such roots is a torsor under \(J_B[N]\), hence finite \'etale over \(W\). Since \(W\) is strictly henselian, the chosen root extends. The normalized cover has algebra
\[
\bigoplus_{j=0}^{N-1}\LL_\chi^j\Bigl(\sum_{s\in S}\lfloor jr_s(\chi)\rfloor[s]\Bigr).
\]
Indeed, extracting roots of units \'etale locally gives the same charts \(t=z^b\) as in characteristic zero, with \(b\) the inertia order. This gives a smooth projective model with the same deck action. The special fibre is connected by smooth proper base change. Since the root scheme is finite \'etale, the cover descends to the Witt ring of a finite extension of the residue field chosen above. This extension may depend on the cover.

In these charts the inertia group acts on \(z\) by \(b\)-th roots of unity. Reduction preserves these roots and the exponents of \(z\). This proves the assertion on the weights and, by \eqref{eq:weights}, on multiplication. The projectors \(e_\psi\) are defined over \(W\), so taking character components commutes with reduction.
\end{proof}

The choice of reduction is now fixed. The divisors and morphisms arising from points over \(K_\chi\) need only be defined over \(\overline F\). For Proposition~\ref{frobenius-orbits} it suffices to realize their action on cohomology up to a positive integer multiple.

\begin{lem}\label{common-descent}
Let \(Z\) be smooth and projective over \(W\). For every divisor \(E\) on \(Z_{\overline F}\) there exist a divisor \(E_0\) on \(Z\) and an integer \(d\geq1\) such that \(c_1(E_0)=d\,c_1(E)\) in \(H^2_{\rm dR}(Z_{\overline F}/\overline F)\). For an abelian scheme \(A_0\) over \(W\) and a morphism \(f:Z_{\overline F}\to A_{0,\overline F}\) there exist a morphism \(f_0:Z\to A_0\) over \(W\) and an integer \(d\geq1\) such that \(f_0^*=d\,f^*\) on \(H^1_{\rm dR}\) over \(\overline F\).
\end{lem}

\begin{proof}
Choose a finite Galois extension of \(F\) of degree \(d\) over which \(E\) or \(f\) is defined. For a prime \(l\ne p\), smooth proper base change and strict henselianity of \(W\) give trivial Galois action on the \(l\)-adic cohomology of the geometric generic fibres, also with Tate twists. Thus all conjugates give the same Chern class or pullback. By comparison over \(\overline F\simeq\C\) they agree on rational singular cohomology, hence also on de Rham cohomology.

Sum the conjugates, using the group law on \(A_0\) in the second case. The sum descends to \(F\) and gives the required multiple, since addition on \(A_0\) pulls a class in degree one back to the sum of its two pullbacks. Take the closure of the divisor on the regular scheme \(Z\), or extend the morphism by the N\'eron mapping property \cite[\S1.2, Definition~1 and Proposition~8]{BLR}.
\end{proof}

\subsection{The Hodge sequence and the differential operators}\label{app:hodge}

We return to characteristic zero and put \(\Delta=(f^{-1}S)_{\rm red}\). The sequence of logarithmic differentials
\[
0\longrightarrow f^*\mathcal K_S\longrightarrow\Omega_X^1(\log\Delta) \longrightarrow\omega_{X/B}\longrightarrow0
\]
identifies the relative logarithmic differentials with the dualizing sheaf. At a node the latter is generated by \(\dlog x=-\dlog y\). Denote by \(\mathcal V_f\) the first relative hypercohomology of \([\OO_X\xrightarrow{d_f}\omega_{X/B}]\). Its Hodge sequence has subbundle \(\omega_f=f_*\omega_{X/B}\) and quotient \(Q_f=R^1f_*\OO_X\). Indeed these two bundles commute with base change by duality for nodal curves. The maps induced by \(d_f\) on the direct images vanish in degree zero by connectedness and in degree one by degeneration on the generic fibre and local freeness.

The Gauss--Manin connection on \(\mathcal V_f\) is logarithmic along \(S\) with nilpotent residues \cite[(2.19)--(2.21) and (4.24)]{St}. In a local frame at a mark it has the form \(d+M(t)\,\dlog t\), with \(M(t)\) regular and \(M(0)\) nilpotent. This last property persists after reduction. In characteristic zero a horizontal algebraic morphism between such bundles over \(U\) extends over \(B\). Indeed, the leading coefficient of a pole of order \(a>0\) would be an eigenvector of the nilpotent residue on the Hom bundle with eigenvalue \(a\). A morphism preserving the Hodge subbundles on \(U\) preserves them everywhere by saturation.

Over \(U\) the Abel map based at \(o\) identifies the first relative de Rham cohomology of \(f\) with that of \(J^\vee\). Thus \(a\in\End_K^0(J)\) acts by \((a^\vee)^*\). This action is horizontal and preserves the Hodge subbundle, hence extends over \(B\) by the preceding argument. Applying \(ir\) gives \eqref{eq:hodge-sequence}. The complementary summand, belonging to \(A_0\), is constant. By functoriality the connection on \(\mathcal V_{A_1}\) commutes with \(\End_K(A_1)\), hence with \(e\).

Write \(a:\mathcal A_1^\vee\to U\) for the structure map. By de Rham comparison the lattice \(R^1a_*\Z(1)\), where \(\Z(1)=2\pi i\Z\), consists of horizontal sections. By the exponential sequence its projection to \(R^1a_*\OO=\Lie(\mathcal A_1)\) is the period lattice of \(\mathcal A_1\). Thus a horizontal germ at \(u\) corresponds to a vector \(\xi\in\Lambda_\C\) and projects to the period germ \(\xi(t)\) of \S\ref{prim}.

Recall from Lemma~\ref{reference}(i) that \(1-\rho(\delta)\) is invertible for some \(\delta\in G'\). In particular \(\Lambda_\C\) contains no \(G\)-stable line since \(G'\) acts trivially on any such line. We use this observation to prove the two vanishings needed for uniqueness of the filtered lift and for the variation of graded classes in families.

\begin{lem}\label{hodge-sections}
In characteristic zero, for every line bundle \(\calM\) of degree at most zero on \(B\) we have
\begin{equation}\label{eq:vanish}
H^0(B,Q_{A_1}\otimes\calM)=0,\qquad H^0(B,(\ker\kappa_{A_1})\otimes\calM)=0.
\end{equation}
After localizing the spread, the same assertion holds on every geometric fibre.
\end{lem}

\begin{proof}
In either characteristic it suffices to treat degree zero. Indeed, put \(d=-\deg\calM\). Since \(Q_{A_1}\) and \(\ker\kappa_{A_1}\) are torsion-free, the inclusion \(\calM\hookrightarrow\calM(d[b_*])\) induces injections on both spaces of sections in \eqref{eq:vanish}.

Suppose first that we are in characteristic zero. The Higgs field on \(\omega_{A_1}\oplus Q_{A_1}\) is \(\kappa_{A_1}\) on the first summand and zero on the second. Thus a nonzero section in either space gives a nonzero morphism of Higgs bundles from \((\calM^{-1},0)\). Since the residues are nilpotent, the local monodromy is unipotent and the parabolic weights are zero. By Simpson's correspondence \cite{Sim}, cf.~\cite[Theorem~1.1]{VZ}, this gives a nonzero morphism from a rank-one local system to the local system of periods. Its image at \(u\) is a \(G\)-stable line in \(\Lambda_\C\), a contradiction.

We now let \(\calM\) vary in the relative Picard variety \(\Pic^0\), using the universal line bundle rigidified at \(b_*\). For the second vanishing we use the zeroth hypercohomology of the complex defined by \(\kappa_{A_1}\otimes1_{\calM}\) on each fibre. By semicontinuity the two nonvanishing loci are closed in \(\Pic^0\). Their images in the spread are closed by properness and miss the generic point. Removing these images proves the assertion.
\end{proof}

To eliminate the dependence on the representative of a filtered class in \S\ref{sec:relative-step} we shall use the operators of \S\ref{operator-sub} after reduction.

\begin{lem}\label{app:operator}
After excluding finitely many primes depending only on the fixed data, the construction of Lemma~\ref{operator} applies also after reduction, with the same pole bound \(D^*\). It is compatible with horizontal inclusions and commutes with base change in families.
\end{lem}

\begin{proof}
In the spread of \S\ref{app:reduction} include the \(W_i\), the maps \(r_i\), their identities and the divisor \(E\) chosen in the proof of Lemma~\ref{operator}. After localization these identities hold at the generic point of every fibre and \(E\) still bounds the poles of the \(r_i\). Since \(r_i\) kills \(W_i\)-valued forms, the same recursion works for every line bundle with logarithmic connection along \(S\) in characteristic \(p\), without having to lift it to \(W\). The bound \(D^*\) and compatibility with horizontal inclusions follow as in Lemma~\ref{operator}. The construction commutes with base change in families since all differentiations are along \(B\).
\end{proof}

\subsection{Logarithmic cohomology of the surface}\label{app:surface}

Let \(q:Y\to B\) be a cyclic cover as in Lemma~\ref{simultaneous-reduction} and put \(S_Y=(q^{-1}S)_{\rm red}\). To compare the constructions on \(B\) and \(Y\) we first realize the pullback of the Hodge sequence of \(f\) by a semistable family over \(Y\).

Let \(f_Y:X_Y\to Y\) be the minimal resolution of \(X\times_B Y\) over \(W\) and put \(\Delta_Y=(f_Y^{-1}S_Y)_{\rm red}\). At a node the equation is \(xy=z^b\). Its standard resolution inserts a chain of \(b-1\) rational curves and gives a smooth projective surface over \(W\) with relative normal crossings boundary. Explicitly, the successive charts have
\[
z=uv,\qquad x=u^jv^{j-1},\qquad y=u^{b-j}v^{b-j+1}\qquad(1\leq j\leq b).
\]
They are obtained by successively blowing up the reduced singular locus, and the deck action lifts. The family is again semistable. The original components are smooth by the choice of \(f\) in \S\ref{prim} and split over \(W\), as are the nodes. Thus each component of the special boundary lifts to a smooth component of \(\Delta_Y\) over \(W\) with geometrically connected fibres.

The relative logarithmic cohomology of \(f_Y\), with filtration and connection, is the pullback of that of \(f\). Indeed, relative logarithmic differentials pull back isomorphically in the charts. Inserting the chains preserves \(H^1(\OO)\) on each fibre by the normalization sequence, hence also the Hodge bundles by base change and duality. The assertion follows from the Hodge sequence and functoriality of the connecting map for the filtration by base differentials.

To compare cohomology on the base and on the surface we use the notation \(f:X\to B\), \(o\), \(S\), \(U\) and \(\Delta\) for either family. With coefficients pulled back from a line bundle \(\calM\) on the base consider the full logarithmic de Rham complex on \(X\), its first filtered subcomplex and its first graded piece. The filtration is by degree of forms. For the first two complexes we give \(\calM\) a logarithmic connection. On \(B\) take the corresponding complexes of \S\ref{sec:relative-step} for \((\omega_f,\mathcal V_f,Q_f)\).

\begin{lem}\label{surface-comparison}
For each of the three complexes the first hypercohomology on \(B\) identifies with the classes in degree two on \(X\) restricting to zero on the section and on every fibre over \(U\). These identifications over \(W\), \(F\) and \(k\) commute with pullback and with the maps of complexes. Over a \(k\)-algebra \(R\) we test the restrictions on the section and on \(X_b\times_k\operatorname{Spec}R\) for \(b\in U(k)\). On the special fibre \(\mathrm{DI}^{\log}_1\) carries the subgroup for the graded complex into that for the full complex with coefficients in \(\calM^p\).
\end{lem}

\begin{proof}
Write \(\Omega_f^\bullet=[\OO_X\to\omega_{X/B}]\) and omit the coefficients. For the full complex the filtration by the number of base differentials gives
\[
0\longrightarrow f^*\mathcal K_S\otimes\Omega_f^\bullet[-1]\longrightarrow \Omega_X^\bullet(\log\Delta)\longrightarrow\Omega_f^\bullet\longrightarrow0.
\]
For \(\operatorname{Fil}^1\) restrict the quotient to \(\Omega_f^{\geq1}\), and for \(\operatorname{gr}^1\) retain only absolute degree one. After applying the derived direct image there are two columns, according as the number of base differentials is zero or one. The pullback of the corresponding complex of the base splits off by \(o^*f^*=1\), removing relative degree zero in both columns.

The remaining columns start in relative degree one. In that degree the connecting maps give respectively
\[
[\mathcal V_f\to\mathcal V_f\otimes\mathcal K_S],\qquad [\omega_f\to\mathcal V_f\otimes\mathcal K_S],\qquad [\omega_f\to Q_f\otimes\mathcal K_S],
\]
tensored with \(\calM\). These maps are the Gauss--Manin connection with coefficients, its restriction and the Kodaira--Spencer map. Truncating both columns through relative degree one gives the indicated complex shifted by \([-1]\). The quotient has columns starting in total degrees two and three. Thus its first hypercohomology vanishes and its second injects into \(H^0(B,R^1f_*\omega_{X/B}\otimes\calM)\simeq H^0(B,\calM)\) by relative duality. For \(\alpha\in\ker o^*\) denote by \(s_\alpha\) its image in \(H^0(B,\calM)\). By compatibility with base change we have \(s_\alpha(b)=\Tr_{X_b}(\alpha|_{X_b})\) for every \(b\in U\). Since the trace is an isomorphism and a section of \(\calM\) is determined by its values over \(U\), the long exact sequence gives the desired identification, functorially.

For the graded complex the group on the surface is \(H^1(X,\Omega_X^1(\log\Delta)\otimes f^*\calM)\). By \cite[Lemma~3.14]{Zhang23} the splitting commutes with pullback by lifted morphisms of pairs. We may tensor the comparison with the coefficient line on the Frobenius twist. This applies to \(X_Y\to X\), to the section and to each fibre over \(U_k\), since its base point lifts over \(W\). Thus \(\mathrm{DI}^{\log}_1\) preserves both vanishing conditions.

The fibre test over \(R\) follows in the same way. Indeed, locally on \(U\) we may embed the coefficient line into a free module on \(U\times\operatorname{Spec}R\). For functions the assertion follows by expanding in a \(k\)-basis of \(R\).
\end{proof}

For \(f_Y\) with trivial coefficients both restrictions vanish on every nontrivial character component. Indeed \(H^1(Y,\mathcal K_{S_Y})=0\) by duality since \(S_Y\ne\varnothing\), and in relative degree two the global sections are constant by the trace isomorphism. Thus on these components we may pass directly from the surface to the base.

We now relate the periods of a point to the Chern class of a divisor. Work over \(\C\) with \(q=q_\chi\) and recall from \S\ref{app:reduction} that \(i:A_1\to J\) admits a retraction \(r\) up to isogeny.

\begin{lem}\label{chern-periods}
Suppose that \(P\in A_1(K_\chi)\) and \(\Upsilon\) detect \(\chi\) of order \(N>1\). There is a \(D_0\)-linear combination of divisors on \(X_Y\) whose Chern class, after allowing logarithmic poles along \(\Delta_Y\), has nonzero \(\chi\)-component. On every nontrivial character component it belongs to the summand given by \(ier\) in Lemma~\ref{surface-comparison}.
\end{lem}

\begin{proof}
Put \(V=q^{-1}U\), \(T=f_Y^{-1}V\) and write \(f_V:T\to V\) for the smooth family. For every nontrivial character \(\psi\), logarithmic de Rham comparison \cite[(3.1.7)--(3.1.8)]{Del} and Leray give
\[
H^2_{\rm dR}(X_Y/\C,\log\Delta_Y)_\psi\simeq H^2(T,\C)_\psi\simeq H^1(V,R^1f_{V*}\C)_\psi.
\]
Indeed, since \(S\ne\varnothing\), the curve \(V\) has the homotopy type of a graph. The only other term in degree two is \(H^0(V,R^2f_{V*}\C)=\C\), on which the deck group acts trivially. The composite is the restriction of the identification in Lemma~\ref{surface-comparison} to \(V\), since there the filtration by base differentials gives the Gauss--Manin connection.

The section \(o\) allows us to represent \(i(P)\) by a divisor of degree zero on the generic fibre. Extend it to \(X_Y\). We claim that its Chern class corresponds, up to sign, to the cocycle of periods of \(i(P)\).

On a sufficiently fine analytic covering of \(T\) choose logarithms of the transition functions of the corresponding line bundle. They form a \(1\)-cochain \(c\) whose coboundary \(\partial c\) represents the Chern class. Cover \(V\) by discs \(V_j\) and put \(T_j=f_V^{-1}V_j\). Since \(T_j\) retracts onto a fibre and the divisor has degree zero there, the Chern class vanishes on \(T_j\). Thus, after a common refinement, we may choose a \(\Z(1)\)-valued \(1\)-cochain \(b_j\) on \(T_j\) with \(\partial b_j=(\partial c)|_{T_j}\). By the exponential sequence the additive cocycle \(a_j=c|_{T_j}-b_j\) represents a logarithm of the Picard section. On overlaps we have
\[
a_j-a_i=b_i-b_j.
\]
The classes of \(a_j-a_i\) on the fibres give the periods of \(i(P)\). Since the \(b_j\) are local primitives of \(\partial c\), the classes of \(b_j-b_i\) represent, up to sign, the image of the Chern class under the Leray edge map.

Apply this construction by \(D_0\)-linearity to \(i(eP)\). By functoriality the period class is fixed by \(ier\) and the construction commutes with the deck action \eqref{deck}. Since \(ri=1\), applying \(r\) to the \(\chi\)-component of the period class gives the period class of \(e_\chi eP\), which is nonzero by the argument following \eqref{eq:period-class} in \S\ref{operator-sub}.
\end{proof}

\subsection{Integral cohomology and crystalline Frobenius}\label{app:integral}

To divide by a power of \(p\) before reduction we shall use the following comparison. Let \(Z\) be smooth and projective over \(W\) of relative dimension at most \(p-2\), and put \(H^a=H^a_{\rm dR}(Z/W)\). Suppose that \(Z\) descends to the Witt ring of a finite field and that the Hodge groups \(H^b(Z,\Omega^j_{Z/W})\) are free over \(W\).

The Hodge to de Rham spectral sequence degenerates over \(W\), since it does so over \(F\) and its first page is free. Thus \(H^a\) is free, its Hodge filtration is saturated and both commute with reduction. Denote by \(\phi\) crystalline Frobenius under the crystalline to de Rham comparison. By Huyghe and Wach \cite[(4.1)--(4.3) and Theorem~4.1(2)]{HW}, applied before extension of scalars, we have for \(j=0,1\)
\begin{equation}\label{eq:HW}
\phi(\operatorname{Fil}^jH^a)\subseteq p^jH^a,\qquad \overline{p^{-j}\phi z}=\mathrm{DI}_j(\operatorname{gr}^j\bar z) \qquad(z\in\operatorname{Fil}^jH^a).
\end{equation}
Here \(\operatorname{gr}^j\bar z\) is the image of \(\bar z\) modulo \(\operatorname{Fil}^{j+1}\). We apply this comparison before allowing logarithmic poles.

The models of \(A_0\), \(Y\) and \(X_Y\) descend to Witt rings of finite fields by \S\S\ref{app:reduction} and~\ref{app:surface}, and \(p\geq\max(5,g+2)\). For \(A_0\) and \(Y\) freeness follows from the exterior algebra description for abelian schemes and duality for curves. It remains to treat the surface \(f_Y:X_Y\to Y\), where we shall also need to control torsion after allowing logarithmic poles along \(\Delta_Y\). Put \(H_{\rm log}=H^2_{\rm dR}(X_Y/W,\log\Delta_Y)\).

\begin{lem}\label{integral-cohomology}
The groups \(H^b(X_Y,\Omega^a_{X_Y/W})\) are free over \(W\) and commute with reduction. On every nontrivial character component \(H_{\rm log}\) is torsion-free and the map from filtered to full logarithmic cohomology in degree two is injective over \(W\) and \(k\).
\end{lem}

\begin{proof}
Since we inverted the degrees of the isogenies in \S\ref{app:reduction}, the Hodge sequence of \(f_Y\) is the sum of the pullback of \eqref{eq:hodge-sequence} and a constant sequence belonging to \(A_0\). As \(p\nmid N\), we have \(q^*\mathcal K_S=\Omega_Y^1(\log S_Y)\). Thus the Kodaira--Spencer map on the first summand is \(q^*\kappa_{A_1}\) and its kernel is \(q^*\ker\kappa_{A_1}\) by flatness of \(q\).

On either geometric fibre we have \(q_*\OO_Y=\bigoplus_\psi\LL_\psi\), with \(-|S|\leq\deg\LL_\psi\leq0\) by \eqref{eq:weights} and Lemma~\ref{simultaneous-reduction}. Thus for \(\mathcal F=Q_{A_1}\) or \(\ker\kappa_{A_1}\) the projection formula and Lemma~\ref{hodge-sections} give
\[
H^0(Y,q^*\mathcal F)=\bigoplus_\psi H^0(B,\mathcal F\otimes\LL_\psi)=0.
\]

Leray gives \(h^1(X_Y,\OO)=g(Y)+\dim A_0\) on both fibres. By the sequence of logarithmic differentials in \S\ref{app:hodge} a regular one-form on \(X_Y\) gives a section of the kernel of the Kodaira--Spencer map. If this section is zero, the form comes from \(Y\), where its regularity follows by pullback along \(o\). Hence \(h^0(X_Y,\Omega^1)\leq g(Y)+\dim A_0\). Equality follows from Hodge symmetry on the generic fibre and semicontinuity. Serre duality and constancy of the Euler characteristics of \(\Omega^a\) give constancy of all the Hodge numbers. The first assertion follows by cohomology and base change.

By Lemma~\ref{surface-comparison} it suffices to prove the two remaining assertions for the complexes on \(Y\) associated with the Hodge sequence of \(f_Y\). On the variable part a horizontal section maps to zero in the Hodge quotient, hence lies in the kernel of the Kodaira--Spencer map and is zero. On the constant part every global section is horizontal. Thus all horizontal sections over \(k\) lift to \(W\), and the exact sequence for multiplication by \(p\) gives torsion-freeness in degree one.

Finally the quotient of the full complex by its first filtered piece is the Hodge quotient in degree zero. Its global sections come from the constant part over \(k\) and over \(W\), by the preceding vanishings and Nakayama's lemma. Each lifts to a horizontal section. The resulting long exact sequence gives injectivity on the filtered group.
\end{proof}

We turn to the constant factor. For \(Z=A_0,Y\) put \(H_Z=H^1_{\rm dR}(Z/W)\), \(P_Z=H^0(Z,\Omega^1_{Z/W})\) and denote by \(\phi_Z\) crystalline Frobenius on \(H_Z\). By \eqref{eq:HW} reducing \(\phi_Z/p\) on \(P_Z\) and \(\phi_Z\) on lifts from \(H_Z/P_Z\) gives the \(p\)-semilinear isomorphism
\begin{equation}\label{eq:gradedF}
\mathrm{DI}_Z:P_Z/pP_Z\oplus H^1(Z_k,\OO_{Z_k})\xrightarrow{\sim}H_Z/pH_Z,\qquad (v,w)\longmapsto\mathrm{DI}_1(v)+\mathrm{DI}_0(w).
\end{equation}

To bound the number of consecutive vanishing differentials we use only the part of \(H_{A_0}\) generated by the divided Frobenius of invariant differentials and its successive images. Put
\[
\phi=\phi_{A_0},\qquad P'=p^{-1}\phi P_{A_0},\qquad H'=\sum_{j\geq0}\phi^jP'.
\]

\begin{lem}\label{constant-lattice}
We have
\begin{equation}\label{finite-generators}
H'=P_{A_0}+\sum_{r=1}^g p^{-1}\phi^rP_{A_0}.
\end{equation}
In particular \(P_k=P_{A_0}/pP_{A_0}\) is a subspace of \(V_0=H'/pH'\). Putting \(U_0=V_0/P_k\) we obtain a \(p\)-semilinear isomorphism
\[
J_F:P_k\oplus U_0\longrightarrow V_0,\qquad (v,w)\longmapsto p^{-1}\phi(\widetilde v)+\phi(\widetilde w)\bmod pH',
\]
where we lift \(v\) to \(P_{A_0}\) and \(w\) to \(H'\).
\end{lem}

\begin{proof}
By \eqref{eq:gradedF} and Nakayama's lemma \(H_{A_0}=P'+\phi H_{A_0}\). Thus \(\phi\) is surjective on \(H_{A_0}/H'\), hence bijective since the kernels of its powers stabilize in this finite \(W\)-module. As \(\phi P_{A_0}=pP'\), we obtain \(P_{A_0}\subseteq H'\). This inclusion is saturated since \(P_{A_0}\) is saturated in \(H_{A_0}\).

Starting with \(P_k\) in \(V_0\), adjoin successively the images of \(P',\phi P',\ldots\). At the first equality the subspace contains the image of \(P'\) and is stable under \(\phi\), since \(\phi P_{A_0}\subseteq pH'\). It is therefore \(V_0\). As \(\dim P_k=g\) and \(\dim V_0\leq2g\), at most \(g\) strict inclusions are possible. Nakayama's lemma gives \eqref{finite-generators}.

Finally \(\phi P_{A_0}=pP'\) gives independence of both lifts, and \(H'=P'+\phi H'\) gives surjectivity of \(J_F\). The dimensions agree.
\end{proof}